\documentclass[11pt,a4paper,reqno]{amsart}
\usepackage[T1]{fontenc}
\usepackage{lmodern,amssymb,mathtools,enumitem,needspace}
\usepackage[expansion=false]{microtype}
\usepackage[textwidth=6.6in,textheight=9.4in]{geometry}
\usepackage[hidelinks]{hyperref}
\numberwithin{equation}{section}
\newcounter{farfieldhyp}
\renewcommand{\thefarfieldhyp}{\ensuremath{\mathrm{H}_{\arabic{farfieldhyp}}}}
\newtheorem{Theorem}{Theorem}[section]
\newtheorem{Lemma}[Theorem]{Lemma}
\newtheorem{Corollary}[Theorem]{Corollary}
\newtheorem{Proposition}[Theorem]{Proposition}
\theoremstyle{definition}

\newtheorem{remark}[Theorem]{Remark}

\makeatletter
\def\@settitle{%
  \begin{center}%
    \Large
    \baselineskip=18pt\lineskiplimit=2pt\lineskip=2pt
    \@title
  \end{center}%
}
\makeatother

\providecommand{\norm}[1]{\left\Vert#1\right\Vert}
\newcommand{\R}{{\mathbb R}}
\allowdisplaybreaks[4]
\newcommand{\dotu}{\dot u}
\newcommand{\Nboot}{\ensuremath{N_{\mathrm{th}}}}
\newcommand{\eps}{\varepsilon}
\newcommand{\dd}{\,\mathrm{d}}
\newcommand{\intx}{\int_{\R^3}}

\newcommand{\di}{\operatorname{div}}
\newcommand{\br}{\bar\rho}
\newcommand{\pp}{p_\infty}
\newcommand{\Bcal}{\mathcal B}
\newcommand{\J}{\mathfrak J}
\newcommand{\Ical}{\mathcal I}
\newcommand{\dx}{\,\mathrm dx}
\newcommand{\dt}{\,\mathrm dt}
\newcommand{\ds}{\,\mathrm ds}

\newcommand{\pnorm}[2]{\lVert#1\rVert_{#2}}
\newcommand{\rr}{{\rho_\infty}}
\newcommand{\bt}{{\theta_\infty}}
\title[Large solutions of the full compressible Navier-Stokes equations]
{The 3D full compressible Navier-Stokes equations with vacuum: Nishida-Smoller type large solutions and long-time behavior}
\author{Meiyun Dai}
\address{Meiyun Dai \newline School of Mathematics and Statistics, Fuzhou University, Fuzhou, 350108, China}
\email{dai109026@163.com}
\author{Zhigang Wu}
\address{Zhigang Wu \newline School of Mathematics and Statistics, Guangxi Normal University, Guilin, Guangxi 541004, China}
\email{mazgwu@126.com}
\author{Saiguo Xu}
\address{Saiguo Xu \newline School of Mathematics and Statistics, Guangxi Normal University, Guilin, Guangxi 541004, China}
\email{xsgsxx@126.com}
\author{Yinghui Zhang*}
\address{Yinghui Zhang \newline School of Mathematics and Statistics, Guangxi Normal University, Guilin, Guangxi 541004, China}
\email{yinghuizhang@mailbox.gxnu.edu.cn}

\subjclass[2020]{{76N06, 76N10}}

\keywords{Full compressible Navier-Stokes equations, large initial energy,
global strong solutions, vacuum, positive far-field density, large-time behavior}
\date{}
\begin{document}
\begin{abstract}
We investigate the Cauchy problem for the three-dimensional (3D) full compressible Navier-Stokes equations with vacuum. 
 When the adiabatic exponent $\gamma$ approaches one and the far-field density $\rho_\infty$ is either vacuum or sufficiently close to vacuum, we establish the global existence and uniqueness of strong solutions with vacuum and arbitrarily large initial total energy or relative energy.
 Moreover, we demonstrate that the large-time behavior differs significantly between the two far-field regimes.
For vacuum at infinity, we obtain algebraic decay estimates
uniform in $\gamma-1$ and the initial energy. Notably, even with infinite initial mass, the kinetic energy and density-weighted temperature decay exponentially for the initial density in weak $L^{3/2}$ space, where the exponent $3/2$ is optimal; for finite initial mass, the exponential decay occurs on a thermal time scale of order $(\gamma-1)^{-1}$.
For a positive far-field state, we prove that the solution converges to its equilibrium, with algebraic decay for integrable initial perturbations, and with sharp rates for the velocity and its gradient when the initial total momentum is nonzero. 
Furthermore, if the initial vacuum set has positive measure, its volume decays at an exact exponential rate determined by the far-field pressure and the viscosities. Remarkably, the presence of a single initial vacuum point is shown to force the density gradient to grow at least exponentially, contrasting with the decay of velocity and temperature gradients.
This is the first result on global existence and large-time behavior of large-energy strong solutions with vacuum to the 3D full compressible Navier–Stokes equations, covering both vacuum and nonvacuum far-field states, which generalizes the result of Nishida and Smoller for the 1D isentropic Euler equations (Comm. Pure Appl. Math., 1973), as well as prior works on small-energy, isentropic, or 1D non-isentropic systems.
\end{abstract}

\maketitle
\section{Introduction}\label{sec:intro}

How much internal energy can a viscous, heat-conducting gas store
while its motion remains globally regular? For an ideal gas, the
internal energy per unit volume is $\frac{P}{\gamma-1}$. Thus a gas at
low pressure can have large internal energy when the adiabatic
exponent $\gamma$ is close to $1$. We study this question for the
three-dimensional full compressible Navier--Stokes equations
\begin{equation}\label{eq:pde}
\begin{cases}
 \rho_t+\di (\rho u)=0,\\
 \rho\dot u+\nabla P
 =\mu\Delta u+(\mu+\lambda)\nabla\di u,\\
 c_v\rho\dot\theta+P\di u
 =\kappa\Delta\theta+Q.
\end{cases}
\quad (t,x)\in(0,\infty)\times\R^3.
\end{equation}
Here $\rho$, $u$ and $\theta$ denote the density, velocity
and absolute temperature, respectively, and
$\dot f=D_t f=(\partial_t+u\cdot\nabla)f$ denotes the material derivative.
For a polytropic ideal gas,
\(\displaystyle
 P=R\rho\theta,\  c_v=\frac{R}{\gamma-1},
\)
where $R>0$ is the gas constant and $\gamma>1$ is the
adiabatic exponent. The viscosity coefficients $\mu,\lambda$
and the heat conductivity coefficient $\kappa$ satisfy
\begin{equation}\label{eq:phys}
 \mu>0,\qquad 2\mu+3\lambda\geq0,\qquad \kappa>0.
\end{equation}
The viscous stress tensor and the viscous heating rate
are given by
\[
 \mathbb S=2\mu D(u)+\lambda(\di u)\mathrm{Id},
 \qquad Q=Q(\nabla u)=\mathbb S:\nabla u
 =2\mu|D(u)|^2+\lambda(\di u)^2,
\]
where $D(u)=\frac{1}{2}(\nabla u+(\nabla u)^{\mathrm T})$
is the deformation tensor and $\mathrm{Id}$ is the identity matrix.
We assume throughout that $0<\eps=\gamma-1\le1$.

We prescribe the initial data
\begin{equation}\label{eq:initial-trace}
(\rho,u,\theta)(0,x)=(\rho_0,u_0,\theta_0)(x),
\qquad x\in\mathbb{R}^3,
\end{equation}
and impose the far-field condition
\begin{equation}\label{eq:far-field}
(\rho,u,\theta)(t,x)\longrightarrow(\rr,0,\bt)
\qquad\text{as }|x|\longrightarrow\infty,\quad t\geq0.
\end{equation}

We consider vacuum at infinity, $(\rr,\bt)=(0,0)$, and a positive
far-field state, $\rr,\bt>0$. In both cases the initial density
and temperature may vanish on open sets.

\subsection{Background and related results}
For vacuum at infinity, let $E_0$ and $K_0$ denote the
initial total and kinetic energies, respectively.
Then $\|P_0\|_1=\eps(E_0-K_0)$. This identity
suggests measuring the pressure and the kinetic energy separately.
At a positive far-field state the total energy is infinite. We
measure the energy relative to $(\rr,0,\bt)$ and estimate the
pressure fluctuation $P-R\rr\bt$ in $L^2$.

The use of $\gamma\to 1^+$ (i.e., $\epsilon\to 0^+$) to treat large data goes back to Nishida
and Smoller \cite{NS1973}, who proved global existence for the
one-dimensional isentropic Euler equations under a smallness
condition on the product of $\gamma-1$ and the total variation of
the initial data. Related one-dimensional results were obtained by
Liu, Yang, Zhao and Zou \cite{LYZZ2014} for the full compressible
Navier-Stokes equations with temperature-dependent transport
coefficients, and by Tan, Yang, Zhao and Zou \cite{TYZZ2013} for the
compressible Navier-Stokes-Poisson system. For the
3D isentropic Navier-Stokes equations, Huang, Li and
Xin \cite{HLX2012} proved global existence of classical solutions
with small initial energy, allowing large oscillations and vacuum.
Hong, Hou, Peng and Zhu \cite{HHPZ2024} subsequently obtained
large-data results of Nishida-Smoller type, both for vacuum at
infinity and for a sufficiently small positive far-field density.
Under slip boundary conditions, the corresponding results were proved
by Xie, Xu and Zhang \cite{XieXuZhang2026} in exterior domains and by
Xu and Zhang \cite{SXuYZhang2026} in bounded domains. Extending these
results to the full system requires additional control of the
temperature, which enters both the pressure law and the energy
balance.

For vacuum at infinity, viscous heating transfers kinetic energy
to the internal energy of the gas. The total energy inequality
alone therefore gives no bound on the time integral of the
viscous dissipation. Moreover, $\rho_0\theta_0\in L^1(\R^3)$
is consistent with infinite mass since $\theta_0$ tends to zero
at infinity.
Wen and Zhu \cite{WZ2017} obtained global strong solutions under a
smallness condition on the initial mass or a largeness condition on
the viscosity and heat conductivity. Under a finite-mass assumption,
Liang \cite{Liang2021} proved global existence and exponential decay
for small initial total energy. Lai, Xu and Zhang \cite{LaiXuZhang2022}
relaxed the regularity and compatibility requirements on the initial
temperature in the local theory, and proved exponential decay of
higher-order derivatives for global solutions. Global existence
without finite initial mass has also been obtained under
scaling-invariant smallness conditions. Based on the scaling analysis
of Lei and Xin \cite{LeiXin2019} for the isentropic system, Li
\cite{JLi2020} established global strong solutions for the full
system under the restriction $2\mu>\lambda$. This restriction was
removed by Wen \cite{Wen2025} for both the isentropic and the full
systems. Xu and Zhong \cite{XuZhong2026} obtained a smallness condition
that incorporates the physical coefficients and dispenses with
initial compatibility conditions. For stability of large solutions
with vacuum and for spherically symmetric weak solutions with large
data away from vacuum, see \cite{XuZhang2025} and \cite{CHZ2024},
respectively.

For a positive far-field state, $P-R\rr\bt$ may change sign and
need not belong to $L^1$. The usual thermal contribution to the relative energy,
\[
  \rho_0\left(\frac{\theta_0}{\bt}-1-\log\frac{\theta_0}{\bt}\right),
\]
is singular where $\rho_0>0$ and $\theta_0=0$.
Matsumura and Nishida \cite{MN1980} proved global existence and
uniqueness of smooth solutions for small perturbations of a constant
equilibrium with positive density and temperature. Hoff
\cite{Hoff1997} constructed global weak solutions for discontinuous
data with density and temperature bounded away from zero. Huang and
Li \cite{HL2018} allowed large oscillations and vacuum under a
smallness assumption on the initial relative energy. Related
small-energy results were obtained by Li, L\"u and Wang
\cite{LLWBounded} in bounded domains and by Li, Li and L\"u
\cite{LLLExterior} in exterior domains, with slip boundary conditions
for the velocity and homogeneous Neumann conditions for the
temperature. Both works allow the initial density and temperature to
vanish.

For global smooth solutions with integrable initial perturbations,
He, Huang and Wang \cite{HHW2020} proved $H^1$ decay of order
$(1+t)^{-\frac{3}{4}}$ under assumptions including positive lower
bounds on the initial density and temperature, uniform upper bounds
on both quantities and a uniform H\"older bound on the density.
Gao, Wei and Yao \cite{GWY2021} obtained the $L^2$ decay rate
$(1+t)^{-\frac{5}{4}}$ for first derivatives and also considered
initial perturbations in negative Sobolev spaces. If vacuum is
present initially, it persists along particle paths. The density
then stays at least $\rr$ away from equilibrium in $L^\infty$.
Can the velocity and temperature gradients still decay at the
same rate?

The main purpose of this paper is to establish a
Nishida--Smoller-type global existence result for the
three-dimensional full compressible Navier--Stokes equations
in $\R^3$ and to investigate the large-time behavior of
solutions in both far-field regimes.

We prove global existence and uniqueness of strong solutions
with vacuum and large initial energy. For fixed transport
coefficients, the initial total energy for vacuum at infinity
and the initial relative energy for a positive far-field state
can both be of order $\eps^{-\frac{1}{4}}$ as $\eps\rightarrow0^+$.
For vacuum at infinity, the initial total energy can even
reach the order $\eps^{-\frac{1}{2}}$, and the initial velocity
may have arbitrarily large amplitude. For a positive far-field
state, the initial temperature may vanish on an arbitrarily
large ball, yet becomes uniformly positive in finite time.

We further investigate the large-time behavior of these
solutions, which differs substantially between the two
far-field regimes. For vacuum at infinity, we establish
algebraic decay of the velocity gradient, pressure and
density-weighted temperature in $L^2$, uniformly in $\eps$
and the initial energy, without assuming finite initial mass.
Moreover, exponential decay of the kinetic energy and the
density-weighted temperature holds even for infinite mass,
provided that $\rho_0\in L^{\frac{3}{2},\infty}$. We show
that the exponent $\frac{3}{2}$ is sharp in the Lebesgue
scale and identify two distinct time scales associated
with viscosity and heat conduction.

At a positive far-field state, the density converges to
$\rr$ in $L^p$ for every $2\le p<\infty$, whereas a single
initial vacuum point forces its gradient to grow at least
exponentially in $L^q$. This growth occurs despite the decay
of both the velocity and temperature gradients and requires
no prescribed rate of convergence to equilibrium. We also
determine the exact exponential asymptotics of the volume
of the vacuum set when it has positive initial measure.
For integrable initial perturbations, we obtain algebraic
decay rates consistent with those of the heat equation
and prove their optimality for the velocity and its
gradient when the initial total momentum is nonzero.

\smallskip
\noindent\textit{Notation and initial data.}
All spatial integrals and function spaces are over $\R^3$ unless
otherwise specified. We write
\[
\int f=\int_{\mathbb R^3}f\dx,\qquad
\|f\|_p=\|f\|_{L^p(\mathbb R^3)},\qquad 1\leq p\leq\infty.
\]

For an intersection of two normed spaces, we use the sum norm
$\|f\|_{X\cap Y}=\|f\|_X+\|f\|_Y$. We write $H^k=W^{k,2}$ and,
for a time interval $I$, set
\(\displaystyle
\|f\|_{L_I^pL_x^q}
=\bigl\|\,\|f(t)\|_q\,\bigr\|_{L^p(I)}.
\)

For integers $k\ge1$ and $1\le p\le\infty$, we use
the homogeneous Sobolev spaces
\[
 D^{k,p}=\{v\in L^1_{\mathrm{loc}}(\R^3):\nabla^k v\in L^p\},
 \qquad D^k=D^{k,2},\qquad
 D_0^1=\{v\in L^6(\R^3):\nabla v\in L^2\}.
\]

We equip $\dot H^1=D_0^1$ with the norm $\|\nabla\cdot\|_2$
and write $\dot H^{-1}=(\dot H^1)'$. We use $\mathrm{AC}([0,T])$
for the space of absolutely continuous functions.
We write $A\asymp B$ if $C^{-1}B\le A\le CB$ for some $C\ge1$.
Unless otherwise indicated, $C$ is independent of $\eps$.
We use the Fourier convention $\widehat{\partial_j f}=i\xi_j\widehat f$
and the unitary normalization on $L^2$.

Fix $\br,\bar\theta>0$ and $M_0\geq0$.
Assume that the initial density, velocity and temperature satisfy
\begin{equation}\label{eq:data}
\begin{aligned}
 &\rho_0-\rr\in H^1\cap W^{1,q},\quad
u_0,\theta_0-\bt\in D_0^1\cap D^2,\quad 3<q\le6,\\
 &0\leq\rho_0\leq\br,\quad
0\leq\theta_0\leq\bar\theta,\quad
\norm{\nabla u_0}_2^2\leq M_0,
\end{aligned}
\end{equation}
and, with $P_0=R\rho_0\theta_0$, the compatibility relations
\begin{equation}\label{eq:compatibility}
\left\{
\begin{aligned}
 &-\mu\Delta u_0-(\mu+\lambda)\nabla\di u_0
 +\nabla P_0=\sqrt{\rho_0}\,h_1,\\
 &\kappa\Delta\theta_0+Q(\nabla u_0)
 =\sqrt{\rho_0}\,h_2,
\end{aligned}\right.
\qquad h_1,h_2\in L^2(\R^3).
\end{equation}
Here $h_1$ is vector-valued and $h_2$ is scalar-valued.
We assume $\bt\le\bar\theta$ and write
\[
 \nu=2\mu+\lambda,\qquad \pp=R\rr\bt,\qquad
 \mathcal L v=\mu\Delta v+(\mu+\lambda)\nabla\di v .
\]
The momentum, kinetic energy and total energy densities are
\[
 m=\rho u,\qquad k=\frac{1}{2}\rho|u|^2,\qquad
 e_{\mathrm{tot}}=k+c_v\rho\theta.
\]
Write $\displaystyle K(t)=\int k(t)\dx$ and $K_0=K(0)$.
For vacuum at infinity the total energy is
\[
 \mathcal E_v(t)=\int e_{\mathrm{tot}}(t)\dx
 =K(t)+\frac{R}{\eps}\int\rho\theta .
\]
For $\rr,\bt>0$ define $\displaystyle G(h)=h\log(\frac{h}{\rr})-h+\rr$ for $h>0$,
$G(0)=\rr$, and
\begin{equation}\label{energy}
 \mathcal E_p(t)=K(t)+R\bt\int G(\rho)+\frac{R}{2\bt\eps}\|\sqrt{\rho(t)}(\theta-\bt)(t)\|_2^2.
\end{equation}
We define
\begin{equation}\label{eq:E0}
 E_0=\begin{cases}
 \mathcal E_v(0),&\rr=\bt=0,\\
 \mathcal E_p(0),&\rr,\ \bt>0,
 \end{cases}
 \qquad \delta=K_0+\eps E_0 .
\end{equation}
In both cases we assume $E_0<\infty$, so $\sqrt{\rho_0}u_0\in L^2$.
For vacuum at infinity we also have $\rho_0\theta_0\in L^1$, although
the initial mass may be infinite.
For $\rr>0$, these assumptions are equivalent to requiring
$u_0,\theta_0-\bt\in H^2$ in place of homogeneous regularity and
finite energy, with all other data bounds unchanged. Indeed,
\eqref{low-density} below gives the missing $L^2$ norms.
Conversely, $G(\rho_0)\le C_{\rr,\br}|\rho_0-\rr|^2$ and
$\rho_0\le\br$ give finite relative energy.

\subsection{Global existence of strong solutions}

Throughout this paper, we fix $\mu,\lambda,\kappa,R,
\br,\bar\theta$ and $M_0$. In the positive far-field
case, we also fix $\bt>0$ and allow $\rr$ to vary.

The smallness conditions depend on the far-field state.
For vacuum at infinity, we distinguish the contributions
of $\displaystyle \int\rho_0\theta_0$ and $\displaystyle \int\rho_0\theta_0^2$.
For a positive far-field state, the admissible size of
the initial energy depends on $\log(\frac{\br}{\rr})$.
Accordingly, for a given $c_*>0$, we consider the
following two sets of assumptions.

\smallskip
\Needspace{4\baselineskip}
\noindent\refstepcounter{farfieldhyp}\label{hyp:vacuum}%
\textup{(\thefarfieldhyp) Vacuum at infinity:}
$\rr=\bt=0$ and
\begin{equation}\label{eq:small-vacuum}
 K_0(1+A_2(0))+\eps E_0^2(1+A_2(0))^2\le c_*,
 \qquad A_2(0)=\frac{R}{2\eps}\int\rho_0\theta_0^2.
\end{equation}

\smallskip
\Needspace{7\baselineskip}
\noindent\refstepcounter{farfieldhyp}\label{hyp:positive}%
\textup{(\thefarfieldhyp) Positive far-field state:}
$\bt>0$ and either
\begin{equation}\label{small}
 0<\rr\le\br e^{-\frac{1}{\eps}},\qquad
 K_0\max\{1,E_0\}+\eps E_0\max\{1,E_0\}^3\le c_*,
\end{equation}
\quad \quad or $E_0\ge1$,
$\br e^{-\frac{1}{\eps}}<\rr\le\frac{\br}{e}$ and
\begin{equation}\label{eq:small-positive-log}
 \frac{K_0E_0}
 {(\eps\log(\frac{\br}{\rr}))^{\frac{1}{3}}}
 +\frac{E_0^4}
 {\eps(\log(\frac{\br}{\rr}))^2}\le c_*.
\end{equation}

\begin{Theorem}[Global existence and uniqueness]\label{th:global}
Assume \eqref{eq:phys},
\eqref{eq:data}--\eqref{eq:compatibility} and $E_0<\infty$.
There exists a constant $c_*>0$ such that, if either
\eqref{hyp:vacuum} or \eqref{hyp:positive} holds, then the
Cauchy problem \eqref{eq:pde},
\eqref{eq:initial-trace}--\eqref{eq:far-field}
admits a unique global strong solution $(\rho,u,\theta)$
satisfying
\[
 0\le\rho(t,x)\le\frac{3}{2}\br,\qquad \theta(t,x)\ge0.
\]
\par\smallskip
For every finite $T>0$, the solution has the regularity
\begin{equation}\label{eq:strongclass}
\begin{aligned}
 &\rho-\rr\in C([0,T];H^1\cap W^{1,q}),\qquad
 \rho_t\in C([0,T];L^2\cap L^q),\\
 &(u,\theta-\bt)\in C([0,T];D_0^1\cap D^2)
       \cap L^2(0,T;D^{2,q}),\\
 &(u_t,\theta_t)\in L^2(0,T;D_0^1),\qquad
 (\sqrt\rho\,u_t,\sqrt\rho\,\theta_t)\in L^\infty(0,T;L^2).
\end{aligned}
\end{equation}
\par\smallskip
Moreover,
\begin{equation}\label{finalA}
 \sup_{t\ge0}\|\nabla u(t)\|_2^2+\int_0^\infty\|\sqrt\rho\,\dot u\|_2^2\dt\le C .
\end{equation}
Under \eqref{hyp:vacuum}, if $E_0=0$, the solution is
stationary and equals $(\rho_0,0,0)$.
Under \eqref{hyp:positive}, we further have
\begin{equation}\label{finalB}
 \sup_{t\ge0}\mathcal E_p(t)+\int_0^\infty(\|\nabla u\|_2^2+
 \|\nabla\theta\|_2^2)\dt\le C(E_0+\sqrt{E_0}).
\end{equation}
Here $c_*$ and $C$ depend only on the fixed parameters
and are independent of $\eps$, $\rr$ and $E_0$.
\end{Theorem}

For vacuum at infinity,
\(\displaystyle
 A_2(0)\le\frac{\bar\theta}{2}(E_0-K_0).
\)
Thus for $E_0\ge1$ a single sufficient condition covers both
regimes below, after a fixed reduction of the smallness constant.

\begin{Corollary}[Explicit large-energy condition]\label{cor:explicit-large-energy}
Assume \eqref{eq:phys}, \eqref{eq:data}--\eqref{eq:compatibility}
and $1\le E_0<\infty$. Suppose that either $\rr=\bt=0$ or
$\bt>0$ and $0<\rr\le\br e^{-\frac{1}{\eps}}$. For some $c_0>0$ depending
only on the fixed parameters, the condition
\begin{equation}\label{eq:explicit-large-energy}
 K_0 E_0+\eps E_0^4\le c_0
\end{equation}
implies the conclusions of Theorem~\ref{th:global}.
\end{Corollary}

\begin{remark}[Large-energy initial data]\label{rem:large-energy-family}
We give explicit examples illustrating the size of the initial
data allowed by Theorem~\ref{th:global} and
Corollary~\ref{cor:explicit-large-energy}.

\smallskip
\noindent\textit{Vacuum at infinity.}
Fix $0<r\le\br$ and choose $\rho_0\in C_c^\infty(\R^3)$
such that $0\le\rho_0\le r$ and $\rho_0=r$ on $B_1(0)$.
Let $0\le\psi\in C_c^\infty(B_1(0))$ be nontrivial and set
$b=Rr\int\psi\dx$. For
\[
 u_0=0,\qquad \theta_{0,\eps}=a\eps^\beta\psi,
 \qquad \frac{3}{4}\le\beta<1,
\]
we have
\[
 E_0=ab\,\eps^{\beta-1},\qquad
 \eps E_0^4=(ab)^4\eps^{4\beta-3}.
\]
Choosing $a>0$ so that $a\|\psi\|_\infty\le\bar\theta$
and $(ab)^4<c_0$, we see that
Corollary~\ref{cor:explicit-large-energy} applies for all
sufficiently small $\eps$, whereas $E_0\to\infty$ as
$\eps\rightarrow0^+$. In particular, the choice
$\beta=\frac{3}{4}$ gives $E_0=ab\,\eps^{-\frac{1}{4}}$.

The initial velocity may also have arbitrarily large amplitude
at fixed $\|\nabla u_0\|_2$. Indeed, for $\beta=\frac{3}{4}$
and $M_0>0$, take
$u_{0,\eps}(x)=\eps^{-\frac{1}{4}}v(\frac{x}{\sqrt\eps})$,
where $0\ne v\in C_c^\infty(B_1(0);\R^3)$ satisfies
$\|\nabla v\|_2^2\le M_0$. Then
\[
 \|u_{0,\eps}\|_\infty=\eps^{-\frac{1}{4}}\|v\|_\infty,
 \qquad
 \|\nabla u_{0,\eps}\|_2=\|\nabla v\|_2,
 \qquad
 K_0=\frac{r}{2}\eps\|v\|_2^2.
\]
Thus $E_0\sim ab\,\eps^{-\frac{1}{4}}$ and
$K_0E_0+\eps E_0^4\to(ab)^4<c_0$.
Moreover, $K_0E_0$ need not tend to zero. Taking instead
$u_{0,\eps}=\eps^{\frac{1}{8}}v$, we obtain
\[
 K_0E_0\to\frac{rab}{2}\|v\|_2^2,\qquad
 \eps E_0^4\to(ab)^4,
\]
so that \eqref{eq:explicit-large-energy} still holds for
sufficiently small $\|v\|_2$ and $\eps$.

Theorem~\ref{th:global} allows even larger initial energy
when $A_2(0)$ remains bounded. Indeed, taking $u_0=0$ and
$\theta_{0,\eps}=a\sqrt{\eps}\,\psi$, we have
\[
 E_0=ab\,\eps^{-\frac{1}{2}},\qquad
 A_2(0)=\frac{Rra^2}{2}\int\psi^2\dx.
\]
Hence \eqref{hyp:vacuum} holds for sufficiently small $a>0$
independent of $\eps$.

In all these examples, the left-hand sides of
\eqref{eq:compatibility} are smooth and supported in
$B_1(0)$, where $\rho_0=r>0$.
The same constructions work for infinite initial mass.
Indeed, one may take a smooth positive density bounded by $r$,
equal to $r$ on $B_1(0)$ and to $r(1+|x|)^{-2}$ outside
$B_2(0)$. Then $\rho_0\in H^1\cap W^{1,q}$ and
$\rho_0\notin L^1$, while the initial energies and
compatibility conditions remain unchanged.

\smallskip
\noindent\textit{Positive far-field state.}\label{rem:cold-data}
The initial relative energy can be of order
$\eps^{-\frac{1}{4}}$ even when the initial temperature
vanishes on an arbitrarily large ball.
Fix $\phi\in C_c^\infty(\R^3)$ such that $0\le\phi\le1$
and $\phi=1$ on $B_1(0)$. For
$0<\rr\le\br e^{-\frac{1}{\eps}}$, take
\[
 \rho_0=\rr,\qquad u_0=0,\qquad
 \theta_0(x)=\bt\left(1-\phi\left(\frac{x}{L}\right)\right).
\]
Since $\rho_0$ is a positive constant,
\eqref{eq:compatibility} holds for every $L>0$, and
\[
 E_0=\frac{R\bt\rr}{2\eps}L^3\|\phi\|_2^2.
\]
Choosing
\[
 L^3=\frac{2h\eps^{\frac{3}{4}}}{R\bt\rr\|\phi\|_2^2},
 \qquad 0<h<c_0^{\frac{1}{4}},
\]
we obtain
\[
 E_0=h\eps^{-\frac{1}{4}},\qquad
 K_0E_0+\eps E_0^4=h^4<c_0.
\]
Thus Corollary~\ref{cor:explicit-large-energy} applies for
all sufficiently small $\eps$. Although $\theta_0$ vanishes
on $B_L(0)$ with $L\to\infty$ as $\eps\rightarrow0^+$,
the mass of this ball is of order $\eps^{\frac{3}{4}}$.

Finally, the second alternative in \eqref{hyp:positive}
allows substantially larger far-field densities.
For the same initial profiles, by taking 
\[
 \rr=\br e^{-\frac{A}{\sqrt{\eps}}},\qquad
 L^3=\frac{2\eps}{R\bt\rr\|\phi\|_2^2},
\]
then $E_0=1$ and \eqref{eq:small-positive-log} reduces to
$A^{-2}\le c_*$. Thus, for fixed $A$ sufficiently large
and all sufficiently small $\eps$, Theorem~\ref{th:global}
applies even though
\[
 \frac{\rr}{\br e^{-\frac{1}{\eps}}}\to\infty
 \qquad\text{as }\eps\rightarrow0^+.
\]
\end{remark}

\begin{remark}[Comparison of smallness conditions]\label{rem:comparison}
We illustrate two features of \eqref{eq:explicit-large-energy}
using the vacuum far-field data constructed in
Remark~\ref{rem:large-energy-family} with $u_0=0$.

\smallskip
\noindent\textit{Dependence on the initial density.}
Neither $\|\rho_0\|_1$ nor $\|\rho_0\|_3$ needs to be small.
Indeed, fix $\eps>0$ sufficiently small and take the
compactly supported density $\rho_0$ of
Remark~\ref{rem:large-energy-family}. For $L\ge1$, set
$\rho_{0,L}(x)=\rho_0(\frac{x}{L})$, leaving the initial
temperature unchanged. Since $\rho_{0,L}=r$ on the support
of $\theta_{0,\eps}$, both $E_0$ and $A_2(0)$ remain
unchanged, as do the compatibility conditions. On the other
hand,
\[
\begin{aligned}
 &\|\rho_{0,L}\|_1=L^3\|\rho_0\|_1,\\
 &\|\rho_{0,L}\|_3
 \|\sqrt{\rho_{0,L}}\,\theta_{0,\eps}\|_2^2
 =L\|\rho_0\|_3
 \|\sqrt{\rho_0}\,\theta_{0,\eps}\|_2^2.
\end{aligned}
\]
Thus both quantities can be arbitrarily large at fixed
initial energy. In particular, even when $2\mu>\lambda$,
the smallness condition in
Li \cite[Theorem~1.1]{JLi2020} fails for sufficiently
large $L$, since for $u_0=0$ and fixed physical coefficients
its left-hand side is a positive constant multiple of the
second quantity above.

\smallskip
\noindent\textit{Dependence on the specific heat.}
Fix $\rho_0$ and take $\theta_{0,\eps}=a\eps^\beta\psi$
with $\frac{3}{4}<\beta<1$. As $\eps\rightarrow0^+$,
the initial energy tends to infinity, while
\[
 K_0E_0+\eps E_0^4
 =(ab)^4\eps^{4\beta-3}\to0.
\]
In contrast, since $c_v=\frac{R}{\eps}$, we have
\[
 c_v^3\|\rho_0\theta_{0,\eps}\|_1
 \|\sqrt{\rho_0}\,\theta_{0,\eps}\|_2^2
 =R^3r^2a^3\left(\int\psi\dx\right)
 \left(\int\psi^2\dx\right)\eps^{3\beta-3}
 \to\infty.
\]
\end{remark}

\subsection{Large-time behavior}

For vacuum at infinity, we first establish algebraic
decay estimates uniform in $\eps$ and $E_0$.
For the exponential estimates we equip
$L^{\frac{3}{2},\infty}(\R^3)$ with the norm
\[
 \|g\|_{\frac{3}{2},\infty}
 :=\sup_{0<|A|<\infty}
 |A|^{-\frac{1}{3}}\int_A|g|\dx,
\]
where the supremum is taken over all measurable
subsets $A$ of $\R^3$ of finite positive measure.
This norm is equivalent to the usual weak $L^{\frac{3}{2}}$ quasi-norm.

\begin{Theorem}[Decay for vacuum at infinity]\label{th:vacuum}
Let $(\rho,u,\theta)$ be the solution given by Theorem~\ref{th:global}
under \eqref{hyp:vacuum}. Then, for $t\ge1$,
\begin{equation}\label{eq:large-time-decay}
\begin{aligned}
 &\|\nabla u(t)\|_2+\|u(t)\|_6+\|P(t)\|_2
   +\|\sqrt\rho\,\theta(t)\|_2
 \leq C(1+t)^{-\frac{1}{2}},
\end{aligned}
\end{equation}
\begin{equation}\label{eq:large-time-thermal}
 \int_t^\infty\left(\|\sqrt\rho\,\dot u(s)\|_2^2
       +(\gamma-1)\|\nabla\theta(s)\|_2^2\right)\ds
 \leq C(1+t)^{-1}.
\end{equation}
The constant $C$ in \eqref{eq:large-time-decay} and
\eqref{eq:large-time-thermal} is independent of $\eps$ and $E_0$.

If, in addition, $\rho_0\in L^{\frac{3}{2},\infty}(\R^3)$, then for $t\ge1$, we have
\begin{align}
 &\|\sqrt\rho\,u(t)\|_2
 \le C(1+t)^{-\frac{1}{2}},\label{eq:finite-uniform}\\
 &\|P(t)\|_2+\|\sqrt\rho\,\theta(t)\|_2
 \le C\sqrt{\eps(E_0+\sqrt\delta)}\,e^{-\eta\eps t},
 \label{eq:finite-thermal}\\
 &\|\nabla u(t)\|_2^2+\|u(t)\|_6^2+\|\sqrt\rho\,u(t)\|_2^2
 \le C\bigl(\delta e^{-\eta t}
       +\eps(E_0+\sqrt\delta)e^{-\eta\eps t}\bigr).
 \label{eq:finite-velocity}
\end{align}
Here $C,\eta>0$ depend only on $\|\rho_0\|_{\frac{3}{2},\infty}$ and the fixed
parameters. In particular, these estimates hold if $\rho_0\in L^p$
for some $1\le p\le\frac{3}{2}$. If $E_0\ge1$ or $\delta\le E_0^2$, one may replace
$E_0+\sqrt\delta$ by $E_0$ after adjusting $C$. If the initial
mass is finite, then
\[
 \|P(t)\|_1\le C\min\left\{(1+t)^{-\frac{1}{2}},
 \sqrt{\eps(E_0+\sqrt\delta)}\,e^{-\eta\eps t}\right\},
 \qquad t\ge1,
\]
where $C,\eta>0$ depend only on the mass and the fixed parameters.
\end{Theorem}

At a positive far-field state we distinguish convergence to
equilibrium, decay rates for integrable perturbations and the
behavior of the solution near vacuum.

\begin{Theorem}[Large-time behavior at a positive far-field state]\label{th:positive}
Let $(\rho,u,\theta)$ be the solution given by Theorem~\ref{th:global}
under \eqref{hyp:positive}, with $q$ as in \eqref{eq:data}.
{We impose the additional integrability condition
\eqref{eq:positive-L1} only in part \textup{(b)}.}

\smallskip
\noindent{\textup{(a) Convergence to equilibrium.}}
For $2\le p<\infty$ and $2\le r\le6$, we have
\begin{equation}\label{eq:positive-limit}
 \lim_{t\to\infty}\bigl(
 \|\rho(t)-\rr\|_p+\|u(t)\|_2+\|\theta(t)-\bt\|_2
 +\|\nabla u(t)\|_r+\|\nabla\theta(t)\|_r\bigr)=0.
\end{equation}
\quad Moreover,
\begin{equation}\label{eq:positive-higher-limit}
\begin{aligned}
 &\lim_{t\to\infty}\bigl(
 \|u(t)\|_{L^6\cap L^\infty}
 +\|\theta(t)-\bt\|_{L^6\cap L^\infty}+\|\nabla^2\theta(t)\|_2
 +\|\sqrt\rho\,\dot u(t)\|_2
 +\|\sqrt\rho\,\dot\theta(t)\|_2\bigr)=0,
\end{aligned}
\end{equation}
\begin{equation}\label{eq:positive-higher-dissipation}
 \int_0^\infty\left(
 \|\nabla\dot u\|_2^2+\|\sqrt\rho\,\dot\theta\|_2^2+
 \|\nabla\dot\theta\|_2^2\right)\dt<\infty.
\end{equation}

\par\smallskip
\Needspace{8\baselineskip}
\noindent{\textup{(b) Algebraic decay and matching lower bounds.}
Assume in addition that}
\begin{equation}\label{eq:positive-L1}
 (\rho_0-\rr,u_0,\theta_0-\bt)\in L^1(\R^3).
\end{equation}
\quad Then, for $t\ge1$,
\begin{equation}\label{eq:positive-decay}
\begin{aligned}
 &\|\rho-\rr\|_2+\|u\|_2+\|\theta-\bt\|_2
 \le C(1+t)^{-\frac{3}{4}}.
\end{aligned}
\end{equation}
\par\smallskip
Furthermore,
\begin{equation}\label{eq:positive-grad-decay}
\begin{aligned}
 &\|\nabla u\|_2+\|\nabla\theta\|_2+\|\nabla^2\theta\|_2+
 \|\sqrt\rho\,\dot u\|_2+\|\sqrt\rho\,\dot\theta\|_2
 \le C(1+t)^{-\frac{5}{4}}.
\end{aligned}
\end{equation}
\par\smallskip
For $2\le p<\infty$ and $2\le r\le6$, we also have
\begin{equation}\label{eq:positive-Lp-decay}
\begin{aligned}
 &\|\rho-\rr\|_p
 \le C(1+t)^{-\min\{\frac{3}{2}(1-\frac{1}{p}),\,\frac{5}{4}\}},\\
 &\|\nabla u\|_r+\|\nabla\theta\|_r
 \le C(1+t)^{-\frac{5}{4}}.
\end{aligned}
\end{equation}
\quad If
\[
 \int\left(\rho_0-\rr,\ \rho_0u_0,\
      c_v\rho_0(\theta_0-\bt)+\frac{1}{2}\rho_0|u_0|^2\right)\ne0,
\]
\quad then, for all sufficiently large $t$,
\begin{equation}\label{eq:positive-lower}
\begin{aligned}
 &\|\rho-\rr\|_2+\|u\|_2+\|\theta-\bt\|_2
 \ge c(1+t)^{-\frac{3}{4}},\\
 &\|\nabla u\|_2+\|\nabla\theta\|_2+\|\sqrt\rho\,\dot u\|_2
\ge c(1+t)^{-\frac{5}{4}}.
\end{aligned}
\end{equation}
\quad If $\displaystyle \int\rho_0u_0\ne0$, then for all sufficiently large $t$,
\[
 \|u(t)\|_2\ge c(1+t)^{-\frac{3}{4}},\qquad
 \|\nabla u(t)\|_2\ge c(1+t)^{-\frac{5}{4}}.
\]
\quad Here $C,c>0$ may depend on the initial data, $\eps$, $\rr$,
the fixed parameters and the exponents.

\par\smallskip
\Needspace{10\baselineskip}
\noindent\textup{(c) Vacuum volume and growth of the density gradient.}
If $|\{\rho_0=0\}|=0$, then $|\{\rho(t)=0\}|=0$ for
 
every $t\ge0$.
If $|\{\rho_0=0\}|>0$, then
\begin{equation}\label{eq:positive-vacuum-volume}
 0<\lim_{t\to\infty} e^{\frac{\pp t}{\nu}}
      |\{x\in\R^3:\rho(t,x)=0\}|<\infty .
\end{equation}
\quad In either case, if $\rho_0(x_0)=0$ for some $x_0\in\R^3$, then
\begin{equation}\label{eq:positive-vacuum-growth}
 \lim_{t\to\infty}\exp\!\left\{-\frac{\pp}{\nu}
 \left(\frac{1}{3}-\frac{1}{q}\right)t\right\}\|\nabla\rho(t)\|_q=\infty .
\end{equation}
\end{Theorem}

\begin{remark}[Uniform decay and time scales]
\label{rem:decay-mechanisms}
\textit{Uniform algebraic decay.}
For vacuum at infinity, \eqref{eq:large-time-decay} is
uniform in $\eps$ and $E_0$ and requires no bound on the
initial mass. Even when \eqref{eq:finite-thermal} applies,
converting exponential decay into algebraic decay by
\[
 \sqrt{\eps E_0}\,e^{-\eta\eps t}
 \le C\sqrt{E_0}(1+t)^{-\frac{1}{2}}
\]
leaves a factor $\sqrt{E_0}$ for $E_0\ge1$.
The key to removing this dependence is the pressure
estimate, which gives
$\displaystyle \int_0^\infty\|\sqrt\rho\,\theta\|_2^2\dt\le C$
independently of $\eps$ and $E_0$.

\smallskip
\noindent\textit{Critical integrability and time scales.}
Exponential decay of the kinetic energy and the weighted
temperature is possible even for infinite initial mass.
Since $0\le\rho_0\le\br$,
\[
 \|\rho_0\|_{\frac{3}{2},\infty}
 \le\|\rho_0\|_{\frac{3}{2}}
 \le\br^{1-\frac{2p}{3}}\|\rho_0\|_p^{\frac{2p}{3}},
 \qquad 1\le p\le\frac{3}{2}.
\]
The weak endpoint also admits densities comparable to
$(1+|x|^2)^{-1}$ at infinity. The exponent $\frac{3}{2}$
is sharp in the Lebesgue scale.
Proposition~\ref{prop:sharp-vacuum}
constructs a single solution for which
$\rho_0\in L^p(\R^3)$ for every $p>\frac{3}{2}$,
yet both \eqref{eq:finite-thermal} and
\eqref{eq:finite-velocity} fail.

A uniform lower bound for the flow Jacobian propagates
the weak $L^{\frac{3}{2}}$ bound on the density.
By \eqref{eq:vac-coercive}, we then have
\[
 \|\sqrt{\rho(t)}\,f\|_2^2
 \le C\|\rho_0\|_{\frac{3}{2},\infty}\|\nabla f\|_2^2,
 \qquad f\in D_0^1,\quad t\ge0.
\]
Thus viscosity and heat conduction control the weighted
$L^2$ norms of $u$ and $\theta$, respectively.
Since $\frac{\kappa}{c_v}=\frac{\eps\kappa}{R}$,
the thermal time scale is of order $\eps^{-1}$,
whereas the viscous time scale is of order one.
The pressure coupling $P=R\rho\theta$ accounts for the
presence of both $e^{-\eta t}$ and $e^{-\eta\eps t}$
in \eqref{eq:finite-velocity}.

\smallskip
\noindent\textit{Pressure decay and internal energy.}
For the infinite-mass data in Remark~\ref{rem:infinite-pressure},
\[
 \|P(t)\|_2\le Ce^{-\eta\eps t},\qquad
 \lim_{t\to\infty}\frac{1}{\eps}\|P(t)\|_1=E_0>0.
\]
Thus, although the pressure decays exponentially in $L^2$,
the entire initial energy is asymptotically retained
as internal energy.
\end{remark}

\begin{remark}[Convergence and gradient growth at a positive far-field state]\label{rem:positive-comparison}
\mbox{}\\
\textit{Convergence and optimal decay rates.}
The convergence in \eqref{eq:positive-limit} includes the endpoints
$p=2$ for the density and $r=6$ for the velocity and
temperature gradients. Under \eqref{eq:positive-L1},
the $L^2$ decay rates for the perturbations and for the
velocity and temperature gradients agree with those in
\cite[Theorem~1.1]{HHW2020} and
\cite[Theorem~2.4]{GWY2021}, respectively, even though
both $\rho_0$ and $\theta_0$ may vanish.

When the vector of initial integrals in
Theorem~\ref{th:positive}\textup{(b)} is nonzero,
the two sums of norms in \eqref{eq:positive-lower}
have matching upper and lower bounds. If
$\int\rho_0u_0\ne0$, we obtain matching bounds for the velocity
and its gradient separately, namely,
\[
 \|u(t)\|_2\asymp(1+t)^{-\frac{3}{4}},\qquad
 \|\nabla u(t)\|_2\asymp(1+t)^{-\frac{5}{4}}
 \qquad\text{as }t\to\infty.
\]

\smallskip
\noindent\textit{Growth of the density gradient.}
For the Cauchy problem in $\R^3$, Huang, Li and Xin
\cite[Theorem~1.2]{HLX2012} and Huang and Li
\cite[Corollary~1.3]{HL2018} proved that $\|\nabla\rho(t)\|_q\to\infty$
in the presence of initial vacuum for
the isentropic and full systems, respectively, without
specifying a growth rate. See also
\cite[Corollary~1.2]{LLLExterior} for the full system
in exterior domains. In bounded domains, exponential
convergence to equilibrium yields exponential lower bounds
for the density gradient in the full system
\cite[Corollary~1.3]{LLWBounded} and for large isentropic
solutions \cite[Corollary~1.2]{SXuYZhang2026}.

In $\R^3$, a single initial vacuum point suffices for
\eqref{eq:positive-vacuum-growth}. For $q$ as in
\eqref{eq:data}, $\|\nabla\rho(t)\|_q$ eventually exceeds
every fixed multiple of
\[
 \exp\!\left\{\frac{\pp}{\nu}
 \left(\frac{1}{3}-\frac{1}{q}\right)t\right\}.
\]
This conclusion requires neither \eqref{eq:positive-L1}
nor any prescribed rate of convergence to equilibrium.

\smallskip
\noindent\textit{Compression near vacuum.}
If $\rho_0(x_0)=0$, then along the trajectory $X(t;x_0)$, one has
\[
 \rho(t,X(t;x_0))=0,\qquad
 \int_0^t\di u(s,X(s;x_0))\ds
 =-\frac{\pp}{\nu}t+O(1),
\]
where the remainder converges as $t\to\infty$.
For an initial vacuum set of positive measure, the
corresponding Jacobian asymptotics give the exact volume
decay in \eqref{eq:positive-vacuum-volume}.

The key to gradient growth is the volume of the transition
layer, even when the vacuum set has measure zero.
By \eqref{eq:transition-layer}, one has
\[
 \left|\left\{x\in\R^3:
 \frac{\rr}{4}<\rho(t,x)<\frac{\rr}{2}\right\}\right|
 =o\!\left(e^{-\frac{\pp}{\nu}t}\right)
 \qquad\text{as }t\to\infty.
\]
Across this layer the density changes by $\frac{\rr}{4}$.
A Sobolev estimate for the density truncated between these
two levels gives \eqref{eq:positive-vacuum-growth}.
Thus, in the presence of initial vacuum, $\rho(t)-\rr$
tends to zero in $L^2$ while
$\|\nabla\rho(t)\|_q$ grows at least exponentially.
\end{remark}

\subsection{Main difficulties and proof strategy}\label{sec:strategy}

The main difficulty in proving global existence is to
obtain uniform-in-time bounds on $\|\rho\|_\infty$ and
$\|\nabla u\|_2$ in the presence of vacuum and large
initial energy. By Lemma~\ref{lem:local} and Sobolev's
inequality, these bounds suffice for continuation.
However, the energy estimates require an a priori upper
bound on the density, which in turn relies on the control
of the effective viscous flux provided by these estimates.
To close the argument, we derive the energy estimates
under the bootstrap assumption $\rho\le2\br$ and then
improve the density bound to $\rho\le\frac{3}{2}\br$
along particle trajectories.

To this end, set
\begin{equation}\label{P}
 \Pi=P-\pp,\qquad F=\nu\di u-\Pi,\qquad
 \omega=\operatorname{curl}u.
\end{equation}
In the energy estimate for $F$, the contribution of the
far-field pressure can be handled by the kinetic energy
identity
\[
 \frac{\gamma\pp}{\nu}\int F\di u
 =-\frac{\gamma\pp}{\nu}K'
  -\frac{\gamma\mu\pp}{\nu}\|\omega\|_2^2.
\]
This identity accounts for the kinetic energy correction
$\frac{\gamma\pp}{\nu}K$ in \eqref{V-def}.

To estimate the density, we follow Li~\cite{JLi2020} and
write $F=D_t\Psi-\J$, where $\Psi$ and $\J$ are the
momentum potential and the commutator defined in
Section~\ref{sec:density}. The continuity equation then gives
\[
 D_t(\nu\log\rho+\Psi)=\J-\Pi
\]
along almost every trajectory issuing from a point of
positive density. For vacuum at infinity, $\Pi=P\ge0$,
so the pressure contributes favorably to the density
upper bound. For a positive far-field state, however,
$\Pi$ may be negative even at high density if the
temperature is sufficiently low. This difference in sign
necessitates distinct strategies for controlling the
density in the two far-field regimes.

\subsubsection{Vacuum at infinity}

Viscous heating cancels the kinetic energy dissipation in the
total energy balance. When the mass is infinite, even the bound
$\|P(t)\|_1\le\eps E_0$ requires justification, since
$\theta\to0$ at infinity does not rule out a net heat flux.
We integrate the local energy balance in time and over balls.
An increase in total energy would force the spherical mean
$\overline{\Theta}$ of the time-integrated temperature to satisfy
$\overline{\Theta}(2r)-\overline{\Theta}(r)\ge c r^{-1}$
for all large $r$. Dyadic iteration and nonnegativity would
then give a positive lower bound at all large radii, contrary
to $L^6$ integrability (Lemma~\ref{lem:total-energy}).

To recover dissipation, we test the pressure equation by
$\frac{\Phi}{\eps}$, with $\Phi$ and $\mathcal N$ as in
\eqref{eq:pressure-potential}. This gives
\[
 \frac{\mathrm d}{\mathrm dt}\left(\frac{\mathcal N}{\eps}\right)
 +\kappa R\|\sqrt\rho\,\theta\|_2^2
 =\frac{1}{\eps}\int Pu\cdot\nabla\Phi
 -\int P\Phi\di u+\int Q\Phi .
\]
The left-hand side supplies the $L^2$ pressure estimate
needed in the kinetic energy inequality. The difficulty is
the factor $\eps^{-1}$ in the transport term. Writing
$u=u_F-\nu^{-1}\nabla\Phi$ as in \eqref{eq:modified-velocity}
and using $\|P\|_1\le\eps E_0$, we obtain
\[
 \frac{1}{\eps}\int Pu\cdot\nabla\Phi
 \le -\frac{1}{2\nu\eps}\int P|\nabla\Phi|^2
      +\frac{\nu E_0}{2}\|u_F\|_\infty^2 .
\]
Since $\mathcal L u_F=\rho\dot u$, elliptic estimates and
Young's inequality reduce the last term to a small multiple
of $\|\nabla u\|_2^2+\|P\|_2^2$ plus
$CE_0^2\|\sqrt\rho\,\dot u\|_2^2$. The remaining terms are
absorbed using the smallness of
$\|\Phi\|_\infty\le C\|P\|_1^{\frac{1}{3}}\|P\|_2^{\frac{2}{3}}$.
Combining the two energy inequalities gives \eqref{eq:comp}.

The factor $E_0^2$ prevents us from using the initial flux
energy directly when $E_0$ is large. For $E_0>0$, we first
derive \eqref{eq:vac-initial} up to time $\min\{T,E_0^2\}$.
If $T>E_0^2$, averaging as in \cite{HHPZ2024} gives
$\tau\in[\frac{E_0^2}{4},\frac{E_0^2}{2}]$ such that
\[
 E_0^2V(\tau)\le C\bigl(K_0+\eps E_0^2(1+A_2(0))\bigr).
\]
Integrating \eqref{eq:massfree-V} from $\tau$ gives the required
bound on $\displaystyle E_0^2\int_\tau^T\|\sqrt\rho\,\dot u\|_2^2\dt$.
The commutator estimate costs a further factor $1+A_2(0)$,
since under the bootstrap assumptions
\[
 \left(\int_0^T\|\J\|_\infty\dt\right)^2
 \le C(1+A_2(0))\int_0^T\|\nabla u\|_2^2\dt .
\]
This explains the two weights in \eqref{eq:small-vacuum}.

\subsubsection{A positive far-field state}

Here $\Pi$ need not belong to $L^1$, and a potential test
would produce the mixed term $R\bt\int(\rho-\rr)(\theta-\bt)$
of indefinite sign. We instead test the temperature equation
by $\frac{\theta-\bt}{\bt}$ and use the mass and kinetic
energy balances. Replacing the logarithmic thermal term of
\cite{HL2018} by the quadratic term in \eqref{energy} allows
$\theta$ to vanish but leaves two error terms,
\[
 \mathcal E_p'+\int Q+\frac{\kappa}{\bt}\|\nabla\theta\|_2^2
 =\frac{1}{\bt}\int(\theta-\bt)Q
 -\frac{R}{\bt}\int\rho(\theta-\bt)^2\di u .
\]
After absorption, both errors carry a factor $\|\nabla u\|_2^2$
(Lemma~\ref{energy-lemma}). We first make its time integral
small on an initial interval and then use averaging to start
the flux estimate at a time when $V$ is small.

The thermal and density fluctuations have different weights.
With $d$ as in \eqref{eq:density-weight}, Lemma~\ref{diff} gives
\[
 \|\sqrt\rho\,(\theta-\bt)\|_2^2\le C\eps\mathcal E_p,\qquad
 \|\rho-\rr\|_2^2+\|\Pi\|_2^2\le Cd\mathcal E_p.
\]
For moderate and large energies, take $E=\max\{1,E_0\}$.
Averaging over $[\frac{1}{4},\frac{1}{2}]$ gives
$V(\tau)\le C(K_0+dE)$. The density fluctuation contributes
a further $CE(dE)^{\frac{2}{3}}$ to the flux estimate.
By \eqref{ES}, the sum of these bounds times $E$ is small
when $\chi$ in \eqref{eq:chi-weight} is small.

It remains to control the density while the gas is cold.
The bound $-\Pi\le\pp$ alone allows $\nu\log\rho$ to grow
linearly in time. We therefore estimate the time needed for
$\theta$ to reach $\frac{\bt}{2}$ throughout space.
In the slow time $s=\eps t$, the deficit $w=(\bt-\theta)_+$
satisfies
\[
 \rho(\partial_s+\eps^{-1}u\cdot\nabla)w
 -\frac{\kappa}{R}\Delta w
 \le C\rho\bigl(|F|+(\rho-\rr)_+\bigr)
\]
in distributions. Indeed, $Q\ge0$ and
$\Pi\le R\bt(\rho-\rr)_+$ on $\{w>0\}$.
Following the level-set approach of Mellet and Vasseur
\cite{MV}, we test the rescaled temperature equation by
$-(w-b)_+$. The continuity equation absorbs the transport
term into a weighted time derivative, while the unweighted
gradient term controls the truncation even on the vacuum set.
Under \eqref{windows}, the iteration in Lemma~\ref{rec}
gives $T_{\mathrm{rec}}=\frac{c_{\mathrm{rec}}\eta^{\frac{2}{3}}}{\eps}$.

For moderate and large energies, $\eta=C\eps E$, so we may
take $T_h=L\eps^{-\frac{1}{3}}E^{\frac{2}{3}}\ge T_{\mathrm{rec}}$.
Up to this time, \eqref{comm} and \eqref{recovery-kinetic} give
\[
 \left(\int_0^{\min\{T,T_h\}}\|\J\|_\infty\dt\right)^2
 \le C(K_0+dET_h)\bigl(1+E+T_h(dE)^{\frac{1}{3}}\bigr)
 \le C\chi^{\frac{2}{3}} .
\]
In particular, $T_h(dE)^{\frac{1}{3}}=LE(\frac{d}{\eps})^{\frac{1}{3}}$
accounts for the weight on $K_0$ in $\chi$.
For $E_0\ge1$, substituting the two possible values of $d$
in $\chi\le c_*$ gives precisely the two alternatives in
\eqref{hyp:positive}. For small $E_0>0$, averaging on an
interval of length comparable to $\sqrt{E_0}$ gives
$\mathcal E_p(\tau)+V(\tau)\le C\sqrt{E_0}$.
Then \eqref{diss} allows $\eta=C\eps\sqrt{E_0}$ and
$T_h=L\eps^{-\frac{1}{3}}E_0^{\frac{1}{3}}$.

In either case, the bounds on $\|\Psi\|_\infty$,
$\pp T_h$ and the time integral of $\|\J\|_\infty$ control
the density up to $T_h$ (see \eqref{two-intervals}).
After $T_h$, we have $\Pi\ge p_c>0$ wherever $\rho\ge\br$.
On any trajectory segment in this region, \eqref{comm-budget}
with $\sigma\le p_c$ gives
\[
 \int_s^t(\J-\Pi)(r,X(r;x))\dd r
 \le \sigma+(\sigma-p_c)(t-s)\le\sigma.
\]
Taking $s$ to be the last crossing of $\br$ or $T_h$ and
using the endpoint bounds for $\Psi$ closes the density
estimate without a global $L^1_tL^\infty_x$ bound on $\J$.

\subsubsection{Large-time behavior for vacuum at infinity}

Averaging the coupled thermal and flux inequality over
$[\frac{t}{2},t]$ gives
$\eps V(t)+\|\sqrt{\rho(t)}\theta(t)\|_2^2\le C(1+t)^{-1}$.
Dividing by $\eps$ would destroy uniformity. Instead, we
interpolate $F$, $\omega$ and $P$ separately in
\eqref{eq:massfree-V}. The thermal decay just obtained
controls the time integral of the forcing terms, and a
second averaging argument gives $V(t)\le C(1+t)^{-1}$.

For exponential decay, \eqref{eq:vac-coercive} controls
$\|\sqrt\rho\,\theta\|_2$ by $\|\nabla\theta\|_2$. By duality
and the elliptic equations for $F$ and $\omega$, it also gives
$\|F\|_2+\|\omega\|_2\le C\|\rho\dot u\|_{\dot H^{-1}}
\le C\|\rho_0\|_{\frac{3}{2},\infty}^{\frac{1}{2}}\|\sqrt\rho\,\dot u\|_2$.

To prove sharpness, we choose $\rho_0$ comparable to
$|x|^{-2}\log^2|x|$ at infinity. Its weak $L^{\frac{3}{2}}$
norm on $B_L$ grows like $(\log L)^2$. Taking
$L=\exp(A\sqrt t)$ with $A$ large makes the heat flux error
$O(\frac{t}{(\log L)^2})$ small in the localized energy balance.
A fixed fraction of the energy then remains in $B_L$ as
internal energy for $t\le s\le2t$. This yields the thermal
lower bound in \eqref{eq:subexp-vac}. Testing the momentum
equation by a cutoff of $x$ and integrating over $[t,t+1]$
gives the velocity bound in the same formula.

\subsubsection{Large-time behavior at a positive far-field state}

\textit{Higher-order estimates.}
Testing $R\bt(\rho-\rr)=\nu\di u-F-R\rho(\theta-\bt)$
against $(\rho-\rr)^3$ gives \eqref{lt:density} without
differentiating $\rho$.
To handle viscous heating, we include $\displaystyle -\int(\theta-\bt)Q$
in the thermal gradient energy. By \eqref{lt:nonlinear},
\[
 \left|\int(\theta-\bt)Q\right|
 \le C\bigl(\|\nabla u\|_2^2+\|\nabla\theta\|_2^2+
              \|\sqrt\rho\,\dot u\|_2^2\bigr)^{\frac{4}{3}}.
\]
The exponent $\frac{4}{3}>1$ ensures coercivity when the
sum in parentheses is small. By \eqref{lt:basic} we can make
both this sum and its time integral over $[s,\infty)$ small
at a suitable starting time $s$. A continuity argument using
\eqref{lt:energy}--\eqref{lt:equiv} then preserves coercivity
and gives the higher-order dissipation.

\smallskip
\noindent\textit{Convergence in $L^2$ and decay rates.}
The preceding argument gives density convergence in $L^p$ for
$2<p<\infty$. The endpoint $p=2$ requires control of low
frequencies. To avoid dividing by $\rho$, we set
$a=\rho-\rr$, $\vartheta=\theta-\bt$ and use the conservative variables
\begin{equation}\label{eq:conservative-U}
 U=(a,m,\mathfrak e),\qquad
 \mathfrak e=e_{\mathrm{tot}}-c_v\bt\rho=c_v\rho\vartheta+k.
\end{equation}
Subtracting $c_v\bt$ times the continuity equation from the
total energy equation gives the third equation in
\eqref{eq:positive-decay-system}. Each nonlinear source
contains a spatial derivative, which supplies a factor
$|\xi|$ at low frequencies.

Let $\mathcal P_h$ denote the orthogonal Fourier projection
onto $\{|\xi|\le h\}$, acting componentwise, and $I$ the
identity operator. For $0<h\le1$, the flux identity and
$\|\vartheta(t)\|_\infty\to0$ give, for large $t$,
\[
 \|a\|_2\le C\|\mathcal P_h a\|_2+
 Ch^{-1}\bigl(\|\nabla u\|_2+\|\nabla\theta\|_2+
                 \|\sqrt\rho\,\dot u\|_2\bigr).
\]
For $h=t^{-\frac{1}{2}}$, the low-frequency energy on
$[\frac{t}{2},t]$ is bounded by
$C\|\mathcal P_h U(0)\|_2^2+Ct^2h^5=o(1)$
by \eqref{eq:positive-lowfreq} and $U(0)\in L^2$.
Averaging \eqref{eq:positive-frequency-bound} and using
monotonicity of the combined energy gives $L^2$ convergence. Under
\eqref{eq:positive-L1}, two applications of Fourier splitting
give \eqref{eq:positive-decay}.

To gain a further half power of time for the gradients,
we subtract the quadratic low-frequency energies from the
combined energy. Since $G''$ is singular at zero, we compare
$G(\rho)$ with its tangent at $b=\rr+\mathcal P_1 a$.
For large $t$, $b\ge\frac{\rr}{2}$ by $L^2$ convergence.
The tangent remainder is comparable to $|\rho-b|^2$ even
at $\rho=0$. Orthogonality and \eqref{eq:positive-lowlinfty}
bound the cross terms and Taylor errors in
\eqref{eq:positive-low-subtract} by
$C(1+t)^{-3}$. The derivatives of the subtracted energies
are $O((1+t)^{-\frac{5}{2}})$, which yields
\eqref{eq:positive-grad-decay}.

On $t^{-\frac{1}{2}}\le|\xi|\le2t^{-\frac{1}{2}}$, the
nonlinear contribution is now $O(|\xi|)$ by time integrability
of the products in the source terms. If $\int U(0)\ne0$,
the linear contribution stays bounded away from zero there.
For nonzero total momentum, projection onto $\xi^\perp$
gives the same bound for the transverse momentum on a fixed
fraction of the annulus, yielding separate lower bounds for
$u$ and $\nabla u$.

\smallskip
\noindent\textit{Compression along particle paths.}
Without assuming \eqref{eq:positive-L1}, the density damping
estimate \eqref{eq:density-damping} at $p=6$ gives
$\int_0^\infty\|\rho-\rr\|_6^2\dt<\infty$ and hence
\eqref{eq:comm-global}. Since $\|\Psi(t)\|_\infty\to0$,
the identity $F=D_t\Psi-\J$ gives uniform convergence of the
time integral of $F$ along trajectories. On vacuum paths
this determines the asymptotics of the flow Jacobian $J_X$.
For particles in the transition layer at time $t$, the
Jacobian equation gives both $J_X\le Ce^{-\frac{\pp t}{\nu}}$
and $0<\rho_0\le Ce^{-\frac{\pp t}{\nu}}$. The set of such
initial points has measure tending to zero. Consequently, the volume of the transition layer is
$o(e^{-\frac{\pp}{\nu}t})$ as $t\to\infty$, as shown in
\eqref{eq:transition-layer}. This yields
\eqref{eq:positive-vacuum-growth}.

The rest of the paper is organized as follows.
Section~\ref{sec:local} contains the local existence theorem,
the continuation criterion and the estimates common to both
far-field states. Sections~\ref{sec:analytic} and~\ref{sec:positive}
establish the a priori estimates for vacuum at infinity and for
a positive far-field state, respectively. We prove
Theorem~\ref{th:global} and Corollary~\ref{cor:explicit-large-energy}
in Section~\ref{sec:main-proof}. Section~\ref{sec:decay} is devoted
to the proofs of Theorems~\ref{th:vacuum} and~\ref{th:positive}.
Appendices~\ref{app:density-details} and~\ref{app:analytic-details}
justify the Lagrangian formulas and the basic energy identities,
respectively.

\section{Preliminaries}
\label{sec:local}

\subsection{Local theory and continuation}
\begin{Lemma}\label{lem:local}
Under \eqref{eq:phys}, \eqref{eq:data}--\eqref{eq:compatibility}
and $E_0<\infty$,
there is a unique maximal strong
solution on $[0,T^*)$ with $\rho,\theta\ge0$ and regularity
\eqref{eq:strongclass} on every compact existence interval.
If $T^*<\infty$, then
\begin{equation}\label{eq:continuation}
 \limsup_{T\uparrow T^*}
 \left(\pnorm{\rho}{L^\infty(0,T;L^\infty)}
       +\pnorm u{L^4(0,T;L^6)}\right)=\infty.
\end{equation}

Moreover, $K$ and $\|\sqrt{\rho}(\theta-\bt)\|_2^2$ are continuous.
If $\rr>0$, then $\mathcal E_p$ is continuous and, for every $0<T<T^*$,
$(u,\theta-\bt)\in C([0,T];H^2)\cap L^2(0,T;W^{2,q})$.
\end{Lemma}
\begin{proof}
For $3<q<6$, we apply Zhang and Fang \cite[Theorem~1.1]{ZF}
with constant transport coefficients, specific internal energy $c_v\theta$, pressure $R\rho\theta$,
zero external sources and the constant temperature lift $\theta_c=\bt$.

Sobolev embedding gives $\rho_0-\rr\in L^6$. The compatibility
conditions in \cite[Theorem~1.1]{ZF} are precisely
\eqref{eq:compatibility} with $g_1=-h_2$ and $g_2=h_1$.
Integration of $\rho_t\in C([0,T];L^2\cap L^q)$ gives the
corresponding continuity of $\rho-\rr$. For $q=6$ we first
construct the solution with $q=4$ by interpolation and recover
the endpoint below. The additional integrability
$\rho_0(|u_0|^2+|\theta_0-\bt|^2)\in L^1$ follows from \eqref{eq:E0},
since $\theta_0^2\le\bar\theta\theta_0$ in the vacuum case.
Since the regularity class \eqref{eq:strongclass} agrees with
\cite[Definition~1.1]{XXZ}, we apply the weak Serrin
continuation criterion of Xie, Xu and Zhang
\cite[Theorem~1.5]{XXZ} with $(s,r)=(4,6)$,
since $\frac{2}{4}+\frac{3}{6}=1$ and
$L^6\hookrightarrow L^{6,\infty}$. In the momentum compatibility
condition of \cite{XXZ} the right-hand side is
$-\sqrt{\rho_0}\,h_1$, in accordance with their sign convention.

On each compact existence interval, we have
\[
 \int_0^T\pnorm{\nabla u}\infty\dt<\infty.
\]
Indeed, using the local exponent $q$ (take $q=4$ for endpoint data),
the Gagliardo--Nirenberg inequality \cite[Lemma~2.2]{HLX2012} gives
\[
 \pnorm{\nabla u}\infty
 \le C_q\pnorm{\nabla u}2^{1-\alpha}
           \pnorm{\nabla^2u}q^\alpha,\qquad
 \alpha=\frac{3q}{5q-6}<1.
\]

The velocity generates a bi-Lipschitz flow $X$ (see also \cite[Section~2]{AmbrosioCrippa2014}). The continuity equation preserves nonnegativity and gives \eqref{eq:flow} below.
For $f=u,\theta-\bt$, the pullback $\sqrt{\rho_0}f(t,X(t;\cdot))$
belongs to $H^1(0,T;L^2)$ with derivative
$\sqrt{\rho_0}\dot f(t,X(t;\cdot))$. Indeed, spatial mollification
gives the chain rule locally in $L^2$ by the bounded flow Jacobians.
The derivative is globally square integrable by \eqref{eq:flow},
the weighted time derivative estimate and
$u\in L^\infty(0,T;L^\infty)$, $\nabla f\in L^\infty(0,T;L^2)$.
The initial trace gives the asserted global membership and continuity of $K,\|\sqrt{\rho}(\theta-\bt)\|_2^2$.

For $\rr>0$ we can recover inhomogeneous regularity.
Indeed, for $f\in L^6$ with $\sqrt\rho f\in L^2$,
\begin{equation}\label{low-density}
 \pnorm f2^2\le \frac{2}{\rr}\pnorm{\sqrt\rho f}2^2+
 \left(\frac{4}{\rr^2}\pnorm{\rho-\rr}2^2\right)^{\frac{2}{3}}
 \pnorm f6^2 .
\end{equation}
This follows by splitting the integral into
$\{\rho\ge\frac{\rr}{2}\}$ and its complement.

Apply \eqref{low-density} first to the initial perturbations and then
to $u_t,\theta_t$ to obtain $L^2(0,T;L^2)$ time derivatives.
Integration in time
gives $(u,\theta-\bt)\in C([0,T];L^2)$, hence continuity
in $H^2$. Interpolation and the homogeneous $D^{2,q}$
regularity give $L^2(0,T;W^{2,q})$. These arguments use
constants depending on the compact existence interval and
$\rr$, only to establish regularity.

The quotient $\frac{G(h)}{(h-\rr)^2}$ extends continuously across $\rr$
and is bounded on bounded subsets of $[0,\infty)$ for fixed $\rr>0$.
Continuity of $\rho-\rr$ in $L^2\cap L^\infty$ thus gives continuity of $\mathcal E_p$.
For the endpoint $q=6$, we use the flux in \eqref{P} and
write $\mathbf g=\nabla\rho$.
In the $q=4$ class, $\rho\dot u\in L^2(0,T;L^6)$ since
$u_t\in L^2(0,T;L^6)$, $u\in L^\infty(0,T;L^\infty)$ and
$\nabla u\in L^\infty(0,T;L^6)$. Thus
$\Delta F=\di(\rho\dot u)$ gives $\nabla F\in L^2(0,T;L^6)$.
Differentiating the continuity equation yields
\[
 D_t \mathbf g=-\left[(\nabla u)^{\mathrm T}
    +\left(\di u+\frac{R\rho\theta}{\nu}\right)\mathrm{Id}\right]\mathbf g
       -\frac{\rho}{\nu}(\nabla F+R\rho\nabla\theta).
\]
The matrix coefficient belongs to $L^1(0,T;L^\infty)$.
The source belongs to $L^1(0,T;L^4\cap L^6)$, by the
$L^4$ regularity already established and the estimate for $\nabla F$.
To justify propagation at the endpoint, solve this linear system
along the flow with initial value $\nabla\rho_0\in L^4\cap L^6$.
The bounds on the Jacobian and its inverse, together with
approximation by smooth data, give a solution in
$C([0,T];L^4\cap L^6)$. Uniqueness in $C([0,T];L^4)$
for transport by a Lipschitz velocity identifies this solution
with $\mathbf g$. Thus $\mathbf g\in C([0,T];L^6)$.
Hence $\rho_t=-u\cdot \mathbf g-\rho\di u\in C([0,T];L^6)$.
The Lam\'e estimate applied to $\rho\dot u+\nabla P$ now gives
$\nabla^2u\in L^2(0,T;L^6)$. In the temperature equation,
$Q\in L^2(0,T;L^6)$ by $\nabla u\in L^2(0,T;L^\infty)
\cap L^\infty(0,T;L^6)$, and $\rho\dot\theta,P\di u\in L^2(0,T;L^6)$.
The Poisson estimate gives $\nabla^2\theta\in L^2(0,T;L^6)$.
Thus the $q=4$ solution has the asserted endpoint regularity on
every compact subinterval of its lifespan. Uniqueness in the
$q=4$ class shows that the two maximal existence times coincide.
Testing the temperature
equation by $-\theta_-$, with $\theta_-=\max\{-\theta,0\}$,
gives
\[
 \frac{c_v}{2}\frac{\mathrm d}{\mathrm dt}
 \int\rho\theta_-^2\dx+\kappa\pnorm{\nabla\theta_-}2^2
 \le R\pnorm{\di u}\infty\int\rho\theta_-^2\dx .
\]
The initial negative part is zero. Gronwall's inequality and
Sobolev's inequality therefore give $\theta_-=0$,
including on vacuum sets.

The weighted chain rule above applies to the negative part by truncation.
\end{proof}
\begin{Lemma}[{Flow and mass conservation}]\label{lem:flow}
For each $0<T<T^*$, one has $\nabla u\in L^1(0,T;L^\infty)$,
and $u$ generates a spatially bi-Lipschitz flow $X(t;x)$ on $[0,T]$,
with $X(0;x)=x$. Write $J_X(t;x)=\det\nabla_x X(t;x)$.
For a.e.\ $x\in\R^3$ and every $t\in[0,T]$,
\begin{equation}\label{eq:flow}
\rho(t,X(t;x)){J_X}(t;x)=\rho_0(x),\qquad
{J_X}(t;x)=\exp\!\left(
\int_0^t\di u(s,X(s;x))\ds
\right).
\end{equation}
{
For every spacetime null set $N$, a.e.\ initial point $x$ satisfies
$(t,X(t;x))\notin N$ for a.e.\ $t\in[0,T]$. Moreover,
$u,\theta\in C([0,T];L^\infty)$. If $\rho_0\in L^1$, then
\[
 \rho\in C([0,T];L^1),\qquad \int\rho(t)=\int\rho_0=:{\mathfrak m}.
\]

}
\end{Lemma}

\begin{proof}
The estimate for $\nabla u$ in the proof of Lemma~\ref{lem:local}
gives $\nabla u\in L^1(0,T;L^\infty)$.
The embedding $D_0^1\cap D^2\hookrightarrow L^\infty$ also gives
$u,\theta\in C([0,T];L^\infty)$.

To justify the flow representation without assuming finite
initial mass, fix $t\in[0,T]$ and $\varphi\in C_c^1(\R^3)$.
Let $X(t;s,x)$ denote the flow starting at $x$ at time $s$,
so that $X(t;0,x)=X(t;x)$.
Then
\[
 \psi(s,x)=\varphi(X(t;s,x))
\]
satisfies
\[
 \psi_s+u\cdot\nabla\psi=0,
 \qquad \psi(t,\cdot)=\varphi.
\]
Since $u\in L^1(0,T;L^\infty)$, the spatial support of
$\psi$ remains in a fixed bounded set.
Testing the continuity equation by $\psi$, justified
by approximation, yields
\[
 \int_{\R^3}\varphi(y)\rho(t,y)\dd y
 =\int_{\R^3}\varphi(X(t;x))\rho_0(x)\dx.
\]

{Change of variables with the flow Jacobian gives} \eqref{eq:flow} for a.e.\ $x$ at each fixed $t$.
Taking a common full-measure set at rational times and using
continuity along the flow extends the identity to every
$t\in[0,T]$. Since $X(t;\cdot)^{-1}$ preserves null sets,
Tonelli's theorem gives the assertion for spacetime null sets.

If $\rho_0\in L^1$, the flow formula gives mass conservation
by monotone convergence. Moreover, $q>3$ and
$\rho-\rr\in C([0,T];W^{1,q})$ imply uniform convergence
of $\rho(s)$ to $\rho(t)$ as $s\to t$.
Hence, by nonnegativity and mass conservation,
\[
 \|\rho(s)-\rho(t)\|_1
 =2{\mathfrak m}-2\int\min\{\rho(s),\rho(t)\}
 \longrightarrow0
\]
by dominated convergence.
Thus $\rho\in C([0,T];L^1)$ whenever $\rho_0\in L^1$.
\end{proof}

\subsection{Elliptic estimates and the effective viscous flux}
\begin{Lemma}[Whole-space Lam\'e elliptic estimates]
\label{lem:lame-elliptic}
Let $\mu>0$, $2\mu+3\lambda\geq0$, and
$1<p<\infty$. Consider
\[
 \mathcal L v=f\qquad\text{in }\R^3.
\]

For distributional solutions $v\in D_0^1(\R^3)$, the following
estimates hold whenever the corresponding right-hand sides
belong to $L^p$,
\begin{equation}\label{eq:lame-Lp-second}
\begin{aligned}
 &\norm{\nabla^2 v}_{L^p}\leq C\norm f_{L^p},\\
 &\norm{\nabla v}_{L^p}\leq C\norm{\mathbb A}_{L^p}
\qquad\text{if } f=\di {\mathbb A},
\end{aligned}
\end{equation}
where ${\mathbb A}$ is a matrix field with row-wise divergence.
In particular, if $f=\nabla g$, then
$\norm{\nabla v}_{L^p}\leq C\norm g_{L^p}$.
The constant $C$ depends only on $\mu,\lambda,p$.
\end{Lemma}

\begin{proof}
The symbol of $-\mathcal L$ has transverse and longitudinal eigenvalues $\mu|\xi|^2$ and
$(2\mu+\lambda)|\xi|^2$. Thus $\nabla^2\mathcal L^{-1}$ and $\nabla\mathcal L^{-1}\di $
are smooth homogeneous multipliers of order zero. The Mihlin multiplier theorem \cite{Grafakos2014} gives both estimates.
For the divergence-form bound see also Huang--Li \cite[(2.5)]{HuangLi2013}.
\end{proof}

For the same viscosity coefficients, every
$u\in D_0^1(\R^3;\R^3)$ satisfies
\begin{equation}\label{eq:korn-whole}
\begin{aligned}
 &\int \left(2\mu|D(u)|^2
       +\lambda|\di u|^2\right)
 =\mu\|\nabla u\|_2^2
   +(\mu+\lambda)\|\di u\|_2^2
 =\mu\|\omega\|_2^2+\nu\|\di u\|_2^2
 \geq\mu\|\nabla u\|_2^2.
\end{aligned}
\end{equation}
For $u\in C_c^\infty(\R^3;\R^3)$,
integration by parts gives
$
 \int\partial_i u_j\partial_j u_i
 =\int(\di u)^2,
$
with summation over $i,j$. Hence
\[
 \int Q=\mu\|\nabla u\|_2^2
       +(\mu+\lambda)\|\di u\|_2^2.
\]
Combining this with the identity
$
 \|\nabla u\|_2^2
 =\|\omega\|_2^2+\|\di u\|_2^2,
$
and using $\mu+\lambda\geq\frac{\mu}{3}$,
we obtain \eqref{eq:korn-whole} by density.

By \eqref{P} and the momentum equation,
\begin{equation}\label{flux-def}
 \nu\di u=F+\Pi,\qquad
 \rho\dot u=\nabla F-\mu\operatorname{curl}\omega.
\end{equation}
Taking the divergence and curl gives
\begin{equation}\label{eq:flux-vorticity-elliptic}
\begin{aligned}
 &\Delta F=\di (\rho\dotu),\\
 &\mu\Delta\omega=\operatorname{curl}(\rho\dotu).
\end{aligned}
\end{equation}

\begin{Lemma}\label{lem:L3}
Let $0\le\rho\le2\br$ and $1<p<\infty$. Then
\begin{equation}\label{elliptic}
\begin{aligned}
 &\pnorm{\nabla F}p+\pnorm{\nabla\omega}p
\le C_p\pnorm{\rho\dot u}p,\\
 &\pnorm{\nabla u}p
\le C_p(\pnorm Fp+\pnorm\omega p+\pnorm\Pi p).
\end{aligned}
\end{equation}
These estimates apply whenever their right-hand sides are finite.
In particular,
\begin{equation}\label{eq:flux-vorticity-L6}
 \|F\|_6+\|\omega\|_6\le C\|\sqrt\rho\,\dot u\|_2 .
\end{equation}
\end{Lemma}
\begin{proof}
Apply the singular integral estimates to \eqref{eq:flux-vorticity-elliptic}
and the div--curl estimate to $u$, using $\nu\di u=F+\Pi$.
The last inequality follows from Sobolev embedding and
$\|\rho\dot u\|_2\le(2\br)^{\frac{1}{2}}\|\sqrt\rho\,\dot u\|_2$.
\end{proof}
To account for the constant background pressure, define
\begin{equation}\label{V-def}
 V(t)=\frac{\mu}{2}\pnorm\omega2^2+
       \frac{1}{2\nu}\pnorm F2^2+
       \frac{\gamma\pp}{\nu}K(t).
\end{equation}
By \eqref{flux-def} and \eqref{elliptic},
\begin{equation}\label{V-compare}
\begin{aligned}
 &\pnorm{\nabla u}2^2\le C(V+\pnorm\Pi2^2),\\
 &V\le C(\pnorm{\nabla u}2^2+\pnorm\Pi2^2+\rr K).
\end{aligned}
\end{equation}

\subsection{Kinetic and flux energy estimates}
\begin{Lemma}[Kinetic energy identity]
\label{lem:kinetic}
Let $(\rho,u,\theta)$ be a strong solution in the class
\eqref{eq:strongclass} on $[0,T]$, with $\rho\geq0$ and
$\sqrt{\rho_0}\,u_0\in L^2(\mathbb R^3)$. Then
$
K(t)\in W^{1,1}(0,T)\cap C([0,T])$ and satisfies
\begin{equation}\label{eq:kinetic-identity}
K'(t)+\int_{\mathbb R^3}Q\dx
=\int_{\mathbb R^3}\Pi\di u\dx
\qquad\text{for a.e. }t\in(0,T).
\end{equation}
\end{Lemma}

\begin{proof}
Let $X$ be the flow given by Lemma~\ref{lem:flow}. By
\eqref{eq:flow}, $\sqrt{\rho_0}u_0\in L^2$, and
$\sqrt{\rho}\,\dot u\in L^2(0,T;L^2)$, the function
$\sqrt{\rho_0}\,u(t,X(t;\cdot))$ belongs to $W^{1,2}(0,T;L^2)$.
Thus $K\in W^{1,1}(0,T)\cap C([0,T])$ and
\[
K'(t)=\int_{\mathbb R^3}\rho\dot u\cdot u\dx
\qquad\text{for a.e. }t\in(0,T).
\]

Taking the scalar product of the momentum equation with $u$ gives
\[
\rho\dot u\cdot u+Q-\Pi\di u
=\di \bigl((\mathbb S-\Pi\,\mathrm{Id})u\bigr).
\]
Since $(\mathbb S-\Pi\,\mathrm{Id})u\in L^{\frac{3}{2}}$ and
$\di \bigl((\mathbb S-\Pi\,\mathrm{Id})u\bigr)\in L^1$,
integration over $\R^3$ by a standard cutoff
argument gives \eqref{eq:kinetic-identity}.
\end{proof}

\begin{Lemma}\label{common-energy}
If $0\le\rho\le2\br$ on a compact existence interval $I$, then
for almost every $t\in I$,
\begin{align}
 &K'+c\pnorm{\nabla u}2^2
 \le C\pnorm\Pi2^2,\label{kinetic}\\
 &V'+c\pnorm{\sqrt\rho\,\dot u}2^2
 \le C\pnorm{\nabla u}2^2
       \bigl(\pnorm{\nabla u}3^2+\pnorm\Pi3^2\bigr)
       +C\eps^2\pnorm{\nabla\theta}2^2.\label{Vdiff}
\end{align}
\end{Lemma}

\begin{proof}
The estimate \eqref{kinetic} follows from \eqref{eq:korn-whole},
\eqref{eq:kinetic-identity} and Young's inequality.
To prove \eqref{Vdiff}, test the second identity in \eqref{flux-def}
by $u_t$. Since $\nu\di u_t=F_t+\Pi_t$, integration by
parts gives
\begin{align*}
 &\frac{\mathrm d}{\mathrm dt}
 \left(\frac{\mu}{2}\pnorm\omega2^2
       +\frac{1}{2\nu}\pnorm F2^2\right)
 +\pnorm{\sqrt\rho\,\dot u}2^2
=-\frac{1}{\nu}\int F\Pi_t
       +\int\rho\dot u\cdot(u\cdot\nabla u) .
\end{align*}
The continuity and temperature equations imply
\[
 \Pi_t+\di(\Pi u)
 =-\eps\Pi\di u-\gamma\pp\di u
   +\eps(\kappa\Delta\theta+Q).
\]
By \eqref{eq:kinetic-identity} and \eqref{eq:korn-whole}, the term
involving the constant pressure satisfies
\begin{align*}
 &\frac{\gamma\pp}{\nu}\int F\di u
 =\frac{\gamma\pp}{\nu}
   \left(\nu\pnorm{\di u}2^2-K'-\int Q\right)
 =-\frac{\gamma\pp}{\nu}K'
   -\frac{\gamma\mu\pp}{\nu}\pnorm\omega2^2.
\end{align*}
Thus, recalling \eqref{V-def} and integrating by parts,
we obtain
\begin{align*}
 &V'+\pnorm{\sqrt\rho\,\dot u}2^2
    +\frac{\gamma\mu\pp}{\nu}\pnorm\omega2^2
    = -\frac{1}{\nu}\int\Pi u\cdot\nabla F
       +\frac{\eps}{\nu}\int F\Pi\di u\\
 &{}+\frac{\eps\kappa}{\nu}
        \int\nabla F\cdot\nabla\theta
       -\frac{\eps}{\nu}\int FQ
       +\int\rho\dot u\cdot(u\cdot\nabla u) .
\end{align*}
By \eqref{elliptic}, Sobolev's inequality and the upper
bound on $\rho$, we have
\[
 \pnorm F6+\pnorm{\nabla F}2
 \le C\pnorm{\sqrt\rho\,\dot u}2,\qquad
 \pnorm Q{\frac{6}{5}}
 \le C\pnorm{\nabla u}2\pnorm{\nabla u}3.
\]
It follows from H\"older's inequality that
\begin{align*}
 &\left|\int\Pi u\cdot\nabla F\right|
 +\left|\int F\Pi\di u\right|
 \le C\pnorm{\sqrt\rho\,\dot u}2
             \pnorm{\nabla u}2\pnorm\Pi3,\\
 &\left|\int FQ\dx\right|
 +\left|\int\rho\dot u\cdot(u\cdot\nabla u)\right|\le C\pnorm{\sqrt\rho\,\dot u}2
             \pnorm{\nabla u}2\pnorm{\nabla u}3,\\
 &\left|\int\nabla F\cdot\nabla\theta\right|
 \le C\pnorm{\sqrt\rho\,\dot u}2\pnorm{\nabla\theta}2.
\end{align*}
Combining these estimates and using $\eps\le1$, we obtain
\begin{align*}
 &V'+\pnorm{\sqrt\rho\,\dot u}2^2
 \le C\pnorm{\sqrt\rho\,\dot u}2
 \bigl[\pnorm{\nabla u}2
       (\pnorm{\nabla u}3+\pnorm\Pi3)
       +\eps\pnorm{\nabla\theta}2\bigr].
\end{align*}
Young's inequality yields \eqref{Vdiff}.

For the time derivatives we use the following local bounds.
Since
$\theta-\bt\in C([0,T];D_0^1\cap D^2)$, Sobolev's
inequality gives $\theta\in L^\infty(0,T;L^\infty)$.
It follows from
\(\displaystyle
 P_t=R(\rho_t\theta+\rho\theta_t)
\)
and the estimate
\(\displaystyle
 \pnorm{P_t}2
 \le R\pnorm{\rho_t}2\pnorm\theta\infty
    +R\pnorm{\sqrt\rho}\infty
      \pnorm{\sqrt\rho\,\theta_t}2
\)
that $P_t\in L^\infty(0,T;L^2)$.

Since $\nabla u_t\in L^2(0,T;L^2)$, both
\(\displaystyle
 F_t=\nu\di u_t-P_t,\
 \omega_t=\operatorname{curl}u_t
\)
belong to $L^2(0,T;L^2)$. Hence,
$F,\omega\in H^1(0,T;L^2)$, which justifies the
differentiation of their squared $L^2$-norms.
All spatial integrations by parts involving the pressure
and temperature are performed using the fluctuations
$\Pi$ and $\theta-\bt$, respectively. The resulting cutoff
errors vanish by H\"older's inequality and the Sobolev
integrability provided by Lemma~\ref{lem:local}.

In particular, the boundary error in testing by $u_t$ is bounded by
$C\|(|F|+|\omega|)\mathbf1_{\{|x|>a\}}\|_2\|u_t\|_6$
for cutoffs on $B_{2a}$ equal to one on $B_a$.
It tends to zero in $L^1(0,T)$, while the inertial term converges
by the weighted $L^2$ estimates.
\end{proof}
\begin{Lemma}\label{lem:time-continuity}
On compact existence intervals $\|\rho\|_\infty$, $\|\sqrt{\rho}(\theta-\bt)\|_2^2$ and
$\|\nabla u\|_2^2$ are continuous and $V$ is absolutely continuous.
\end{Lemma}
\begin{proof}
Use Lemma~\ref{lem:local}, $W^{1,q}\hookrightarrow L^\infty$,
Lemma~\ref{lem:kinetic} and the $H^1$ time regularity of $F,\omega$ just proved.
\end{proof}
\subsection{Density control by Lagrangian trajectories and commutators}
\label{sec:density}
With $\Delta^{-1}$ normalized by the kernel $-\frac{1}{4\pi|x|}$, set
\[
 \Psi=\Delta^{-1}\di m,\qquad
 \mathcal R_{ij}=\partial_i\partial_j\Delta^{-1},\qquad
 \J=\sum_{i,j=1}^3[u_j,\mathcal R_{ij}]m_i,
\]
where $[v,\mathcal R_{ij}]f=v\mathcal R_{ij}f-\mathcal R_{ij}(vf)$.
\begin{Lemma}[An $L^\infty$ bound for the Riesz commutator]
\label{lem:comm-verified}
Let $b\in L^\infty(\R^3)$ and $v\in D_0^1(\R^3)$ with
$\nabla v\in L^6(\R^3)$.
Then
\begin{equation}\label{eq:comm-analytic}
\left\|\sum_{i,j=1}^3[v_j,\mathcal R_{ij}](bv_i)\right\|_\infty
\leq C\|b\|_\infty\|\nabla v\|_2\|\nabla v\|_6,
\end{equation}
where $C$ is dimensional. {For the continuous representative of $v$ and any Borel representative of
$b$, the kernel integral below converges absolutely for each $x\in\R^3$.
Changing $b$ on a null set of integration variables leaves its value
unchanged for every $x$.} For $b=\rho$ and $v=u$,
see also \cite[proof of Proposition~2.6]{JLi2020}.
\end{Lemma}

\begin{proof}
The kernel of $\mathcal R_{ij}$ is
\[
\operatorname{pv}K_{ij}+\frac{1}{3}\delta_{ij}\delta_0,
\qquad
K_{ij}(z)=\frac{\delta_{ij}|z|^2-3z_i z_j}{4\pi|z|^5}.
\]
The delta term cancels in the commutator. By Sobolev's and Morrey's
inequalities,
\[
\|v\|_6\leq C\|\nabla v\|_2,\qquad
|v(x)-v(y)|\leq C\|\nabla v\|_6|x-y|^{\frac{1}{2}}.
\]
Averaging over $B_r(x)$ gives
\(\displaystyle
|v(x)|\leq C\bigl(r^{-\frac{1}{2}}\|\nabla v\|_2
                 +r^{\frac{1}{2}}\|\nabla v\|_6\bigr).
\)
Optimizing in $r$ yields
$\|v\|_\infty\leq C\|\nabla v\|_2^{\frac{1}{2}}\|\nabla v\|_6^{\frac{1}{2}}$.

Set
\[
B(x,y)=\sum_{i,j=1}^3 K_{ij}(x-y)
       \bigl(v_j(x)-v_j(y)\bigr)b(y)v_i(y).
\]
Morrey's inequality on $|x-y|<r$ and H\"older's inequality on
$|x-y|>r$ give
\begin{equation}\label{eq:comm-mixed}
\begin{aligned}
 &\int_{|x-y|<r}|B(x,y)|\dd y
\leq C\|b\|_\infty r^{\frac{1}{2}}\|\nabla v\|_6\|v\|_\infty,\\
 &\int_{|x-y|>r}|B(x,y)|\dd y
\leq C\|b\|_\infty
\bigl(r^{-\frac{1}{2}}\|v\|_\infty\|v\|_6+r^{-1}\|v\|_6^2\bigr).
\end{aligned}
\end{equation}
In the second estimate, the two terms use the $L^{\frac{6}{5}}$ and
$L^{\frac{3}{2}}$ norms of $|z|^{-3}$ on $|z|>r$, respectively. Thus
$\int B(x,y)\dd y$ converges absolutely for every $x$. If
$v\not\equiv0$, taking $r=\frac{\|\nabla v\|_2}{\|\nabla v\|_6}$ bounds
this integral by $C\|b\|_\infty\|\nabla v\|_2\|\nabla v\|_6$.
The case $v\equiv0$ is immediate.

Applying the same spherical truncation to both Riesz transforms
gives the truncated commutator
$\int_{|x-y|>a}B(x,y)\dd y$, which converges uniformly as
$a\downarrow0$ by \eqref{eq:comm-mixed}. Since $bv_i\in L^6$
and $bv_iv_j\in L^3$, the strong $L^p$ convergence of the
truncated singular integrals \cite{Stein1970} and
H\"older's inequality give convergence in $L^3$ to the
commutator. The two limits agree in distributions, proving
the kernel representation and \eqref{eq:comm-analytic}. {Appendix~\ref{app:comm-paths} identifies this representative along almost every particle path.}
\end{proof}
Following the effective-flux argument of \cite[proof of Proposition~2.6]{JLi2020},
we integrate the equation for $Z=\rho e^{\frac{\Psi}{\nu}}$ along the flow
of Lemma~\ref{lem:flow}.

\begin{Lemma}\label{lem:log}
Fix $T<T^*$. Then $\Psi\in W^{1,1}(0,T;L^\infty)$ and
$\nabla\Psi\in L^\infty(0,T;L^\infty)$. There is a full-measure set
$G_T\subset\R^3$ such that, for each $x\in G_T$, $Z(t,X(t;x))$
is absolutely continuous and satisfies
\begin{equation}\label{eq:log}
 \frac{\mathrm d}{\mathrm dt}Z(t,X(t;x))
 =\nu^{-1}\bigl[(\J-\Pi)Z\bigr](t,X(t;x))
 \quad\text{for a.e. }t\in(0,T).
\end{equation}

Consequently, for every $x\in G_T$ and $0\le t\le T$,
\begin{equation}\label{eq:q-integrated}
 Z(t,X(t;x))=Z(0,x)
 \exp\!\left(\nu^{-1}\int_0^t(\J-\Pi)(s,X(s;x))\ds\right).
\end{equation}
\end{Lemma}
\begin{proof}
Applying $\Delta^{-1}\di $ to the conservative
momentum equation and using
$\partial_j\Psi=\sum_i\mathcal R_{ij}(\rho u_i)$ gives
$D_t\Psi=F+\J$.
The regularity of $\Psi$ and the chain rule along $X$ follow from
Appendix~\ref{app:Psi}, while Appendix~\ref{app:comm-paths}
gives $\J(\cdot,X(\cdot;x))\in L^1(0,T)$ for a.e.\ $x$.

Along these paths, the continuity equation gives
$D_t\rho=-\nu^{-1}\rho(F+\Pi)$. Differentiating $Z$ along the
flow yields \eqref{eq:log}, and integration
gives \eqref{eq:q-integrated}, including preservation of vacuum.
\end{proof}

Write $f_X(t)=f(t,X(t;x))$ along such a path.
Since $\theta\ge0$, we have $\Pi\ge-\pp$.
Thus \eqref{eq:q-integrated} gives, for every $0\le t\le T<T^*$,
\begin{equation}\label{density-before}
\begin{aligned}
 &\pnorm{\rho(t)}\infty
 \le\pnorm{\rho_0}\infty
 \exp\left\{\frac{1}{\nu}\left(
 \pnorm{\Psi(0)}\infty+\pnorm{\Psi(t)}\infty
 +\int_0^t\pnorm{\J(s)}\infty\ds+\pp t
 \right)\right\}.
\end{aligned}
\end{equation}
\begin{Lemma}\label{lem:Psi}
Suppose $0\leq\rho\leq2\br$ on a strong-solution interval $I$.
Then
\begin{equation}\label{eq:Psi}
\|\Psi\|_\infty\leq CK^{\frac{1}{4}}\|\nabla u\|_2^{\frac{1}{2}}.
\end{equation}
Additionally,
\begin{equation}\label{common-comm}
 \|\J\|_\infty\le C\|\nabla u\|_2\|\nabla u\|_6
 \le C\|\nabla u\|_2(\|\sqrt\rho\,\dot u\|_2+\|\Pi\|_6).
\end{equation}
\end{Lemma}
\begin{proof}
The kernel of $\Delta^{-1}\di $ is bounded by
$C|x|^{-2}$. Splitting at radius $r$ and applying H\"older's
inequality with $L^6$ on the inner ball and $L^2$ on its complement
gives
\[
\|\Psi\|_\infty
\leq C\bigl(r^{\frac{1}{2}}\|\rho u\|_6+r^{-\frac{1}{2}}\|\rho u\|_2\bigr).
\]
Optimizing in $r$ yields
$\|\Psi\|_\infty\leq C\|\rho u\|_2^{\frac{1}{2}}\|\rho u\|_6^{\frac{1}{2}}$.
Since $\|\rho u\|_2\leq CK^{\frac{1}{2}}$ and
$\|\rho u\|_6\leq C\|\nabla u\|_2$, this gives \eqref{eq:Psi}.

The remaining inequalities follow from \eqref{eq:comm-analytic},
\eqref{elliptic} and \eqref{eq:flux-vorticity-L6}.
\end{proof}
For later use, set
\begin{equation}\label{eq:ABdef}
 A_1(a,t)=\sup_{a\le s\le t}\|\nabla u(s)\|_2^2+
 \int_a^t\|\sqrt\rho\,\dot u\|_2^2\ds.
\end{equation}
\section{A priori estimates for vacuum at infinity}
\label{sec:analytic}
Here $\rr=\bt=0$, so $\pp=0$ and $\Pi=P$ by \eqref{P}.
The constants in the
a priori estimates depend only on the fixed parameters, unless
otherwise indicated.

\subsection{Total energy and pressure estimates}\label{sec:energy}
\begin{Lemma}[Whole-space total-energy inequality]
\label{lem:total-energy}
For $0\leq a\leq t<T^*$, we have
\begin{equation}\label{eq:total-balance-all-times}
    \mathcal E_v(t)\leq\mathcal E_v(a)\leq E_0.
\end{equation}
In particular,
\begin{equation}\label{eq:energy}
    K(t)+\frac{1}{\eps}\|P(t)\|_1\leq E_0,
    \qquad
    \|P(t)\|_1\leq\eps E_0.
\end{equation}
\end{Lemma}

\begin{proof}
Combining the momentum and temperature equations
with the continuity equation, we obtain
\[
    \partial_t e_{\mathrm{tot}}=\di
    \bigl(\mathbb S u-(e_{\mathrm{tot}}+P)u\bigr)
    +\kappa\Delta\theta.
\]
For $0\leq a<t<T^*$, define
\begin{equation}\label{Theta}
    \Theta=\int_a^t\theta(s)\ds,
    \qquad
    \mathcal F=\int_a^t
    [\mathbb S u-(e_{\mathrm{tot}}+P)u](s)\ds.
\end{equation}
Then
\(\displaystyle
    e_{\mathrm{tot}}(t)-e_{\mathrm{tot}}(a)
    =\di \mathcal F+\kappa\Delta\Theta.
\)

By the local regularity and H\"older's inequality,
\[
\begin{aligned}
 &\|\rho|u|^3\|_1
    \leq\|\rho\|_2\|u\|_6^3,\\
 &\|\rho\theta u\|_{\frac{6}{5}}
    \leq\|\rho\|_2\|\theta\|_6\|u\|_6,\\
 &\|\mathbb S u\|_{\frac{3}{2}}
    \leq C\|\nabla u\|_2\|u\|_6.
\end{aligned}
\]
Since $\theta\geq0$ and
$\theta\in C([a,t];D_0^1\cap D^2)$, we have
\(\displaystyle
    0\leq\Theta\in D_0^1\cap D^2
    \hookrightarrow L^6\cap W_{\rm loc}^{2,2}.
\)

Let
\[
\begin{aligned}
 &\overline{\Theta}(r)=\frac{1}{4\pi}
    \int_{\mathbb S^2}\Theta(r\zeta)\,\dd\zeta,\\
 &\mathcal D(r)=\int_{B_r}(e_{\mathrm{tot}}(t)-e_{\mathrm{tot}}(a))\dx.
\end{aligned}
\]
Using radial cutoff functions, we obtain
\(\displaystyle
    4\pi\kappa r^2 \overline{\Theta}'(r)
    =\mathcal D(r)-\int_{\partial B_r}\mathcal F\cdot n\dd S
\)
for a.e.\ $r>0$.

Suppose that $\mathcal E_v(a)<\infty$ and
$\mathcal E_v(t)>\mathcal E_v(a)$.
Since $e_{\mathrm{tot}}\geq0$, there exist $d_*>0$ and $r_0>0$
such that
\[
    \mathcal D(r)\geq d_*,\qquad r\geq r_0.
\]
Integrating over $(L,2L)$ with $L\geq r_0$ gives
\[
    4\pi\kappa\bigl(\overline{\Theta}(2L)-\overline{\Theta}(L)\bigr)
    \geq\frac{d_*}{2L}
    -L^{-2}\int_{\mathcal A_L}|\mathcal F|\dx,
\]
where $\mathcal A_L=B_{2L}\setminus B_L$.

\eqref{Theta} and H\"older's inequality yield
\[
\begin{aligned}
L^{-2}\int_{\mathcal A_L}|\mathcal F|\dx
    \leq &C L^{-2}\int_a^t
       \|\rho|u|^3\|_{L^1(\mathcal A_L)}\ds
   +C L^{-\frac{3}{2}}\int_a^t
       \|\rho\theta u\|_{L^{\frac{6}{5}}(\mathcal A_L)}\ds\\
 &{}+C L^{-1}\int_a^t
       \|\mathbb S u\|_{L^{\frac{3}{2}}(\mathcal A_L)}\ds\\
=& o(L^{-1})
\end{aligned}
\]
as $L\to\infty$, by the preceding estimates
and dominated convergence.
Here $C$ may depend on the fixed value of $\eps$.

Consequently, there exists $L_0\geq r_0$ such that
\[
    \overline{\Theta}(2L)-\overline{\Theta}(L)
    \geq\frac{d_*}{16\pi\kappa L},
    \qquad L\geq L_0.
\]
Since $\overline{\Theta}\geq0$, for $L\in[L_0,2L_0)$ and
$n\geq1$, dyadic iteration gives
\[
    \overline{\Theta}(2^nL)\geq \overline{\Theta}(2L)
    \geq\frac{d_*}{32\pi\kappa L_0}.
\]
Thus $\overline{\Theta}$ is bounded below by a positive constant
on $[2L_0,\infty)$, contradicting Jensen's inequality
\[
    4\pi\int_0^\infty \overline{\Theta}(r)^6r^2\dd r
    \leq\|\Theta\|_6^6<\infty.
\]

Hence $\mathcal E_v(t)\leq\mathcal E_v(a)$.
Taking first $a=0$ and then arbitrary $a$
gives \eqref{eq:total-balance-all-times}.
The estimate \eqref{eq:energy} follows from
the identity
\(\displaystyle
    \mathcal E_v(t)
    =K(t)+\frac{1}{\eps}\|P(t)\|_1.
\)
\end{proof}
For vacuum at infinity the pressure equation follows directly from
$\dot P+P\di u=R\rho\dot\theta$ and the temperature equation.
In distributions,
\begin{equation}\label{eq:Pevolution}
 P_t+\di(Pu)=-\eps P\di u+\eps\kappa\Delta\theta+\eps Q.
\end{equation}
Since $P(t)\in L^1\cap L^2\subset\dot H^{-1}$, define
\begin{equation}\label{eq:pressure-potential}
 \Phi=(-\Delta)^{-1}P,\qquad
 \mathcal N(t)=\frac{1}{2}\|\nabla\Phi(t)\|_2^2
              =\frac{1}{2}\int P(t)\Phi(t)\dx .
\end{equation}
The last equality follows by testing $-\Delta\Phi=P$ with $\Phi$.

\begin{Lemma}[Negative-order pressure test]
\label{lem:negative-rigorous}
For every $0<T<T^*$,
\[
P\in W^{1,\infty}(0,T;\dot H^{-1}),\qquad
\Phi\in W^{1,\infty}(0,T;\dot H^1).
\]
Consequently, $\mathcal N$ is absolutely
continuous on $[0,T]$, and
\begin{equation}\label{eq:negative-chain}
\mathcal N'(t)
=\langle P_t(t),\Phi(t)\rangle_{\dot H^{-1},\dot H^1}
\qquad\text{for a.e.\ }t\in(0,T).
\end{equation}
Moreover, $\displaystyle\langle\Delta\theta,\Phi\rangle_{\dot H^{-1},\dot H^1}
=-\int P\theta$ for a.e.\ $t\in(0,T)$.
\end{Lemma}

\begin{proof}
{By Lemma~\ref{lem:total-energy} and \eqref{eq:strongclass}, $P\in L^\infty(0,T;L^1\cap L^2)$} and hence
$P\in L^\infty(0,T;L^{\frac{6}{5}})$. The same regularity gives
\[
Pu,\ \nabla\theta\in L^\infty(0,T;L^2),
\qquad
P\di u,\ Q\in L^\infty(0,T;L^{\frac{6}{5}}).
\]
Indeed, $\|P\di u\|_{\frac{6}{5}}
\leq\|P\|_3\|\nabla u\|_2$ and
$\|Q\|_{\frac{6}{5}}\leq C\|\nabla u\|_{\frac{12}{5}}^2$, with
$P\in L^\infty(0,T;L^2\cap L^\infty)$ and
$\nabla u\in L^\infty(0,T;L^2\cap L^6)$.
Thus \eqref{eq:Pevolution} and $\dot H^1\hookrightarrow L^6$
give $P_t\in L^\infty(0,T;\dot H^{-1})$.

The isomorphism $-\Delta:\dot H^1\to\dot H^{-1}$ gives the
stated time regularity of $\Phi$. The Hilbert-space chain rule
then yields \eqref{eq:negative-chain}. Finally, testing
\eqref{eq:Pevolution} by $\Phi$ is justified by the bounds above,
and
\[
\langle\Delta\theta,\Phi\rangle_{\dot H^{-1},\dot H^1}
=-\int_{\R^3}\nabla\theta\cdot\nabla\Phi\dx
=-\int_{\R^3}P\theta\dx,
\]
where we tested $-\Delta\Phi=P$ by $\theta\in\dot H^1$.
\end{proof}

Under $0\le\rho\le2\br$, the bounds $\|P\|_2\le C\|\sqrt{\rho}\theta\|_2$ and
$\|P\|_6\le C\|\nabla\theta\|_2$ imply
\begin{align}
 &\|\nabla u\|_6\le C(\|\sqrt\rho\,\dot u\|_2+\|\nabla\theta\|_2),\label{eq:gradL6}\\
 &\|\nabla u\|_3^2\le C[(\|\nabla u\|_2+\|\sqrt\rho\,\theta\|_2)\|\sqrt\rho\,\dot u\|_2
 +\|\sqrt\rho\,\theta\|_2\|\nabla\theta\|_2],\label{eq:gradL3}\\
 &c\|\nabla u\|_2^2-C\|\sqrt\rho\,\theta\|_2^2\le V(t)\le C(\|\nabla u\|_2^2+\|\sqrt\rho\,\theta\|_2^2).\label{eq:V-grad-comparison}
\end{align}

Indeed, apply \eqref{elliptic} and \eqref{eq:flux-vorticity-L6},
interpolate $F,\omega,P$ separately between $L^2$ and $L^6$,
and use \eqref{V-compare} with $\rr=0$.
\subsection{Negative-order pressure energy and compensated dissipation}
\label{sec:pressure}

By \eqref{eq:energy}, $\|P(t)\|_1\le\eps E_0\le\delta$.
To estimate the transport term $\displaystyle \int Pu\cdot\nabla\Phi$ in the
evolution of $\mathcal N$, we introduce the modified velocity
\begin{equation}\label{eq:modified-velocity}
 u_F=u+\nu^{-1}\nabla\Phi .
\end{equation}
For zero reference pressure, $-\nu^{-1}\nabla\Phi$ is Hoff's
pressure component \cite{Hoff2002}.
Related modified velocities appear in \cite{Haspot2011,DFP2020}.

\begin{Lemma}\label{lem:negative}
Let $(\rho,u,\theta)$ be the strong solution of
Lemma~\ref{lem:local} on $[0,T]$. For a.e.\ $t\in(0,T)$,
\begin{equation}\label{eq:Nexact}
\mathcal N'+\eps\kappa\int P\theta
=\int Pu\cdot\nabla\Phi
-\eps\int\Phi P\di u+\eps\int\Phi Q.
\end{equation}
Moreover,
\begin{equation}\label{eq:modified-velocity-estimate}
\mathcal L u_F=\rho\dotu,\qquad
\int Pu\cdot\nabla\Phi
\leq-\frac{1}{2\nu}\int P|\nabla\Phi|^2
+\frac{\nu}{2}\int P|u_F|^2
\end{equation}
for a.e.\ $t\in(0,T)$, with the first identity understood in
$\mathcal D'(\R^3)$.
\end{Lemma}

\begin{proof}
Pairing \eqref{eq:Pevolution} with $\Phi$, as justified in
Lemma~\ref{lem:negative-rigorous}, gives
\[
\langle P_t,\Phi\rangle-\int Pu\cdot\nabla\Phi
=-\eps\int\Phi P\di u
+\eps\kappa\langle\Delta\theta,\Phi\rangle+\eps\int\Phi Q.
\]
Using \eqref{eq:negative-chain} and
$\langle\Delta\theta,\Phi\rangle=-\int P\theta$ yields
\eqref{eq:Nexact}.

Since $\mathcal L(\nabla\Phi)=\nu\nabla\Delta\Phi
=-\nu\nabla P$, the momentum equation gives
$\mathcal L u_F=\mathcal L u-\nabla P=\rho\dotu$.

Finally, $P\geq0$ and Young's inequality yield
\[
Pu\cdot\nabla\Phi
=P u_F\cdot\nabla\Phi-\nu^{-1}P|\nabla\Phi|^2
\leq-\frac{1}{2\nu}P|\nabla\Phi|^2+\frac{\nu}{2}P|u_F|^2.
\]
Integration gives the second assertion in \eqref{eq:modified-velocity-estimate}.
\end{proof}

\begin{Lemma}\label{lem:pot}
Assume $0\leq\rho\leq2\br$.
Then, for a.e.\ $t\in(0,T)$,
\begin{equation}\label{eq:potential-bounds}
\|P\|_2^2\leq C\|\sqrt\rho\,\theta\|_2^2,
\qquad
\|\Phi\|_\infty\leq C\|P\|_1^{\frac{1}{3}}\|P\|_2^{\frac{2}{3}},
\end{equation}
and
\begin{equation}\label{eq:modified-velocity-bounds}
\begin{aligned}
 &\|\nabla^2 u_F\|_2
\leq C\|\sqrt\rho\,\dot u\|_2,\\
 &\|\nabla u_F\|_2
\leq C\bigl(\|\nabla u\|_2+\|P\|_2\bigr),\\
 &\|u_F\|_\infty^2
\leq C\bigl(\|\nabla u\|_2+\|P\|_2\bigr)
          \|\sqrt\rho\,\dot u\|_2,\\
 &\int P|u_F|^2
\leq C\eps E_0\bigl(\|\nabla u\|_2+\|P\|_2\bigr)
          \|\sqrt\rho\,\dot u\|_2.
\end{aligned}
\end{equation}
Moreover, the negative-order energy in \eqref{eq:pressure-potential} satisfies
\begin{equation}\label{eq:Nbound}
\frac{\mathcal N}{\eps}
\leq CE_0(\eps E_0)^{\frac{1}{3}}\|\sqrt\rho\,\theta\|_2^{\frac{2}{3}}.
\end{equation}
\end{Lemma}

\begin{proof}
Since $P=R\rho\theta$ and $\rho\leq2\br$,
$\|P\|_2^2\leq2R^2\br\|\sqrt\rho\,\theta\|_2^2$.
Splitting the Newtonian potential at $|x-y|=r$ and applying
Cauchy--Schwarz on the inner ball gives
\(\displaystyle
|\Phi(x)|\leq C\bigl(r^{\frac{1}{2}}\|P\|_2+r^{-1}\|P\|_1\bigr).
\)

For $P\not\equiv0$, taking
$r=(\frac{\|P\|_1}{\|P\|_2})^{\frac{2}{3}}$ gives the second estimate in
\eqref{eq:potential-bounds}. The case $P\equiv0$ is immediate.

By \eqref{eq:modified-velocity-estimate}, \eqref{eq:lame-Lp-second}, and the density bound, we have
\(\displaystyle
\|\nabla^2u_F\|_2
\leq C\|\rho\dot u\|_2
\leq C\|\sqrt\rho\,\dot u\|_2.
\)

The Newtonian potential estimates give
$\|\nabla^2\Phi\|_2+\|\nabla\Phi\|_6\leq C\|P\|_2$.
Thus $u_F\in L^6$ and
$\|\nabla u_F\|_2\leq\|\nabla u\|_2+C\|P\|_2$.

The remaining estimates in \eqref{eq:modified-velocity-bounds} follow from
\[
\|u_F\|_\infty^2\leq C\|\nabla u_F\|_2\|\nabla^2u_F\|_2,
\qquad
\intx P|u_F|^2\dx
\leq\|P\|_1\|u_F\|_\infty^2
\leq\eps E_0\|u_F\|_\infty^2.
\]

Finally, combining \eqref{eq:pressure-potential} and \eqref{eq:potential-bounds}
with $\|P\|_1\le\eps E_0$, we obtain
\[
\frac{\mathcal N}{\eps}
\leq\frac{\|P\|_1 \|\Phi\|_\infty}{2\eps}
\leq\frac{C}{\eps}\|P\|_1^{\frac{4}{3}}\|P\|_2^{\frac{2}{3}}
\leq CE_0(\eps E_0)^{\frac{1}{3}}\|\sqrt\rho\,\theta\|_2^{\frac{2}{3}}.
\]
This completes the proof.
\end{proof}

\begin{Proposition}\label{prop:comp}
Let $(\rho,u,\theta)$ be a strong solution on
$I=[a,b]\subset[0,T^*)$. Assume that
\[
0\leq\rho\leq2\br,
\qquad \|\Phi\|_\infty+\|\Phi\|_\infty^2\leq W_*
\quad\text{on }I,
\]
{where $W_*$ is given by \eqref{eq:Wthreshold}.
Then for almost every $t\in I$,}
\begin{equation}\label{eq:comp}
\left(K+\frac{L_P}{\eps}\mathcal N\right)'
+c\bigl(\|\nabla u\|_2^2+\|P\|_2^2+{\|\sqrt\rho\,\theta\|_2^2}\bigr)
\leq CE_0^2\|\sqrt\rho\,\dot u\|_2^2.
\end{equation}
{The positive constants $W_*,L_P,c,C$ depend only on
$\mu,\lambda,\kappa,R$ and $\br$.}
\end{Proposition}

\begin{proof}
{We divide \eqref{eq:Nexact} by $\eps$ so that the
coefficient of $\|P\|_2^2$ supplied by heat conduction is independent
of $\eps$.}
By \eqref{eq:Nexact}, \eqref{eq:modified-velocity-estimate}, and \eqref{eq:modified-velocity-bounds},
and using $0\leq Q\leq C|\nabla u|^2$, we have
\[
\begin{aligned}
 &(\frac{\mathcal N}{\eps})'+\kappa\int P\theta
\leq{}
CE_0\bigl(\|\nabla u\|_2+\|P\|_2\bigr)
        \|\sqrt\rho\,\dot u\|_2
+C\|\Phi\|_\infty\|P\|_2\|\nabla u\|_2
 +C\|\Phi\|_\infty\|\nabla u\|_2^2.
\end{aligned}
\]
Since $P^2\leq2R\br P\theta$ and
$\int P\theta=R\|\sqrt\rho\,\theta\|_2^2$, we have
\[
\kappa\int P\theta
\geq \frac{3\kappa}{8R\br}\|P\|_2^2
+\frac{\kappa R}{4}\|\sqrt\rho\,\theta\|_2^2.
\]
Applying Young's inequality to the two terms containing
$\|P\|_2$, we obtain
\begin{equation}\label{eq:Ninequality}
\begin{aligned}
 &(\frac{\mathcal N}{\eps})'+c_P\|P\|_2^2+
 {\frac{\kappa R}{4}\|\sqrt\rho\,\theta\|_2^2}\\
\leq &C_PE_0\|\nabla u\|_2\|\sqrt\rho\,\dot u\|_2
+C_PE_0^2\|\sqrt\rho\,\dot u\|_2^2
+C_P(\|\Phi\|_\infty+\|\Phi\|_\infty^2)\|\nabla u\|_2^2,
\end{aligned}
\end{equation}
where $c_P,C_P>0$ depend only on the fixed parameters.

On the other hand, \eqref{eq:kinetic-identity} and \eqref{eq:korn-whole}
give
\(\displaystyle
K'+\mu\|\nabla u\|_2^2
\leq\sqrt{3}\,\|P\|_2\|\nabla u\|_2.
\)
Hence
\begin{equation}\label{eq:kinetic}
K'+c_K\|\nabla u\|_2^2\leq C_K\|P\|_2^2,
\qquad c_K=\frac{\mu}{2},\qquad C_K=\frac{3}{2\mu}.
\end{equation}

Set $L_P=\max\{1,\frac{2C_K}{c_P}\}$ and define
\begin{equation}\label{eq:Wthreshold}
W_*:=\frac{c_K}{4L_P C_P}.
\end{equation}
Adding $L_P$ times \eqref{eq:Ninequality} to \eqref{eq:kinetic}
leaves a pressure coefficient $L_P c_P-C_K\geq \frac{L_P c_P}{2}$.
The assumption $\|\Phi\|_\infty+\|\Phi\|_\infty^2\leq W_*$ gives
$L_P C_P(\|\Phi\|_\infty+\|\Phi\|_\infty^2)\leq \frac{c_K}{4}$, while Young's inequality gives
\[
L_P C_PE_0\|\nabla u\|_2\|\sqrt\rho\,\dot u\|_2
\leq
\frac{c_K}{4}\|\nabla u\|_2^2
+\frac{L_P^2C_P^2}{c_K}E_0^2\|\sqrt\rho\,\dot u\|_2^2.
\]
This proves \eqref{eq:comp} with
$c={\min\{\frac{c_K}{2},\frac{L_P c_P}{2},\frac{L_P \kappa R}{4}\}}$ and $C=L_P C_P+\frac{L_P^2C_P^2}{c_K}$.
\end{proof}

\begin{Corollary}
Under the assumptions of Proposition~\ref{prop:comp},
for any $s,t\in I$ with $s\leq t$, we have
\begin{equation}\label{eq:integrated}
\begin{aligned}
 &\sup_{\tau\in[s,t]}K(\tau)
+\int_s^t\bigl(\|\nabla u\|_2^2+\|P\|_2^2+{\|\sqrt\rho\,\theta\|_2^2}\bigr)\,d\tau
\leq C\left(
K(s)+\frac{\mathcal N(s)}{\eps}
+E_0^2\int_s^t\|\sqrt\rho\,\dot u\|_2^2\,d\tau
\right).
\end{aligned}
\end{equation}
\end{Corollary}

\begin{proof}
Integrating \eqref{eq:comp} from $s$ to $r\in[s,t]$
and using $\mathcal N\geq0$, we take the supremum
over $r\in[s,t]$ for the kinetic energy and set
$r=t$ for the dissipation, which yields
\eqref{eq:integrated}.
\end{proof}

\subsection{Thermal and effective-flux energy estimates}

\label{sec:thermal}
Throughout this subsection we assume $0\le\rho\le2\br$.
We use $V$ from \eqref{V-def} with $\pp=0$.
\begin{Lemma}\label{lem:thermal}
For a.e.\ $t$ in the strong-solution interval,
\begin{equation}\label{eq:thermal}
\begin{aligned}
 &\frac{R}{2\eps}\frac{\mathrm d}{\mathrm dt}\|\sqrt\rho\,\theta\|_2^2
+\frac{\kappa}{2}\|\nabla\theta\|_2^2
\leq{}
C\bigl(\eps E_0\|\sqrt\rho\,\theta\|_2^2\bigr)^{\frac{2}{3}}
  \|\sqrt\rho\,\dot u\|_2^2
+C\|\nabla u\|_2^2\|\nabla u\|_3^2.
\end{aligned}
\end{equation}
\end{Lemma}

\begin{proof}
Testing the temperature equation by $\theta$, as justified in
Appendix~\ref{app:analytic-details}, and using the continuity
equation and $\nu\di u=F+P$, we obtain
\[
\frac{R}{2\eps}\frac{\mathrm d}{\mathrm dt}\|\sqrt\rho\,\theta\|_2^2
+\kappa\|\nabla\theta\|_2^2+\frac{1}{\nu}\int P^2\theta
=-\frac{1}{\nu}\int P\theta F+\int\theta Q.
\]
Since $P,\theta\geq0$, the last term on the
left-hand side is nonnegative.
By interpolation,
\eqref{eq:potential-bounds}, and the total-energy inequality, one has
\(\displaystyle
\|P\|_{\frac{3}{2}}\leq\|P\|_1^{\frac{1}{3}}\|P\|_2^{\frac{2}{3}}
\leq C\bigl(\eps E_0\|\sqrt\rho\,\theta\|_2^2\bigr)^{\frac{1}{3}}.
\)

Also, $\Delta F=\di (\rho\dot u)$ and the density
bound give
$\|F\|_6\leq C\|\nabla F\|_2
\leq C\|\sqrt\rho\,\dot u\|_2$.
Thus H\"older's and Young's inequalities, together with
$\|\theta\|_6\leq C\|\nabla\theta\|_2$, yield
\[
\begin{aligned}
 &\frac{1}{\nu}\left|\int P\theta F\right|
\leq C\|P\|_{\frac{3}{2}}\|\theta\|_6\|F\|_6
\leq\frac{\kappa}{4}\|\nabla\theta\|_2^2
+C\bigl(\eps E_0\|\sqrt\rho\,\theta\|_2^2\bigr)^{\frac{2}{3}}
  \|\sqrt\rho\,\dot u\|_2^2.
\end{aligned}
\]
Similarly, $Q\leq C|\nabla u|^2$ gives
\[
\int\theta Q
\leq C\|\theta\|_6\|\nabla u\|_2\|\nabla u\|_3
\leq\frac{\kappa}{4}\|\nabla\theta\|_2^2
+C\|\nabla u\|_2^2\|\nabla u\|_3^2.
\]
Absorbing the two gradient terms gives \eqref{eq:thermal}.
\end{proof}

\begin{Lemma}\label{lem:Vexact}
For the same solution,
\begin{equation}\label{eq:Vexact}
V'+\|\sqrt\rho\,\dot u\|_2^2
=-\frac{1}{\nu}\int F P_t
+\int\rho(u\cdot\nabla u)\cdot\dotu
\end{equation}
for a.e.\ $t$ in the strong-solution interval. Moreover,
\begin{equation}\label{eq:Vestimate}
\begin{aligned}
 &V'+c\|\sqrt\rho\,\dot u\|_2^2
\leq{}
C\|\nabla u\|_2^2\|\nabla u\|_3^2
+C\|\sqrt\rho\,\theta\|_2\,\|\nabla u\|_2^2
  \|\nabla\theta\|_2
+C\eps^2\|\nabla\theta\|_2^2.
\end{aligned}
\end{equation}
\end{Lemma}

\begin{proof}
The identity is the $u_t$ test in Lemma~\ref{common-energy} with
$\pp=0$. In \eqref{Vdiff} use $\|P\|_3^2\le\|P\|_2\|P\|_6
\le C\|\sqrt\rho\,\theta\|_2\|\nabla\theta\|_2$.
\end{proof}
\subsection{Density estimates for vacuum at infinity}
Since $\pp=0$, \eqref{density-before} becomes
\begin{equation}\label{eq:q-density-bound}
\|\rho(t)\|_\infty\leq\|\rho_0\|_\infty
\exp\left[
\frac{\|\Psi(0)\|_\infty+\|\Psi(t)\|_\infty+
\int_0^t\|\J(s)\|_\infty\ds}{\nu}
\right].
\end{equation}

Combining \eqref{common-comm} with $\|P\|_6\le C\|\nabla\theta\|_2$,
we obtain the following bounds by the Cauchy--Schwarz inequality
on any interval $I$ where $0\le\rho\le2\br$.
At each $t\in I$ for which $\nabla u(t)\in L^2\cap L^6$,
\begin{equation}\label{eq:comm-target}
\|\J\|_\infty
\leq C\|\nabla u\|_2
\bigl(\|\sqrt\rho\,\dot u\|_2+\|\nabla\theta\|_2\bigr){.}
\end{equation}
In particular,
\begin{equation}\label{eq:comm-interval}
\int_I\|\J\|_\infty\dt
\leq C\|\nabla u\|_{L_I^2L_x^2}
\bigl(\|\sqrt\rho\,\dot u\|_{L_I^2L_x^2}
      +\|\nabla\theta\|_{L_I^2L_x^2}\bigr).
\end{equation}
The constants depend only on the fixed physical parameters and
$\br$.
\subsection{Closure of the bootstrap estimates}\label{sec:bootstrap}
We extend the initial quantity $A_2(0)$ in \eqref{eq:small-vacuum}
to positive times by setting
\begin{align}
 &A_2(t)
=\frac{R}{2\eps}
  \sup_{0\leq s\leq t}\|\sqrt{\rho(s)}\,\theta(s)\|_2^2
  +\frac{\kappa}{2}\int_0^t\|\nabla\theta\|_2^2\ds.
\label{eq:Bdef}
\end{align}
For fixed $a$, $A_1(a,t)$ and $A_2(t)$ are continuous in $t$ by
Lemma~\ref{lem:time-continuity} and \eqref{eq:strongclass}.

\subsubsection{Integrated nonlinear estimates}
\begin{Lemma}\label{lem:nonlinear}
Let $I=[a,b]\subset[0,T]$, with $T<T^*$, and assume
$0\leq\rho\leq2\br$ on $[0,T]\times\R^3$.
Then
\begin{align}
&\int_I\|\nabla u\|_2^2\|\nabla u\|_3^2\dt
\leq C\|\nabla u\|_{L_I^2L_x^2}
\Bigl[A_1(a,b)^{\frac{3}{2}}
+\|\sqrt\rho\,\theta\|_{L_I^\infty L_x^2}A_1(a,b)
\notag\\
 &\ \ \ \ \ \ \ \ \ \ \ \ \ \ \ \ \ \ \ \ \ \ \ \ \ \ \ \ \ \ \ \ \ \ {}+\|\sqrt\rho\,\theta\|_{L_I^\infty L_x^2}
 \sqrt{A_1(a,b)}\|\nabla\theta\|_{L_I^2L_x^2}\Bigr],
\label{eq:nonlinear}\\
&\int_I\|\sqrt\rho\,\theta\|_2\|\nabla u\|_2^2
        \|\nabla\theta\|_2\dt
\leq \|\sqrt\rho\,\theta\|_{L_I^\infty L_x^2}
\sqrt{A_1(a,b)}\|\nabla u\|_{L_I^2L_x^2}
\|\nabla\theta\|_{L_I^2L_x^2}.
\label{eq:ghz}
\end{align}
Moreover,
\begin{align}
&A_2(T)
\leq C A_2(0)
+C\Bigl(\eps E_0\sup_{0\leq t\leq T}\|\sqrt{\rho(t)}\,\theta(t)\|_2^2\Bigr)^{\frac{2}{3}}
  \int_0^T\|\sqrt\rho\,\dot u\|_2^2\dt
\notag\\
 &\ \ \ \ \ \ \ \ \ \ \ \ {}+C\int_0^T\|\nabla u\|_2^2\|\nabla u\|_3^2\dt.
\label{eq:Bintegrated}
\end{align}
If $0<\eps\leq1$, then
\begin{align}
&A_1(a,b)
\leq C\Biggl[V(a)
+\sup_{t\in I}\|\sqrt{\rho(t)}\,\theta(t)\|_2^2
\notag\\
 &\ \ \ \ \ \ \ \ \ \ \ \ \ \ \ \ \ \ \ \ {}+\int_I\Bigl(
\|\nabla u\|_2^2\|\nabla u\|_3^2
+\|\sqrt\rho\,\theta\|_2\|\nabla u\|_2^2\|\nabla\theta\|_2
+\eps^2\|\nabla\theta\|_2^2
\Bigr)\dt\Biggr].
\label{eq:Aintegrated}
\end{align}
\end{Lemma}

\begin{proof}
Multiplying \eqref{eq:gradL3} by $\|\nabla u\|_2^2$,
integrating over $I$, and applying the Cauchy--Schwarz
inequality in time, we obtain
\begin{align*}
&\int_I\|\nabla u\|_2^2\|\nabla u\|_3^2\dt
\leq C\|\nabla u\|_{L_I^\infty L_x^2}^2
\|\nabla u\|_{L_I^2L_x^2}
\|\sqrt\rho\,\dot u\|_{L_I^2L_x^2}\\
 &\ \ \ \ \ \ \ \ \ \ \ \ \ \ \ \ \ \ \ \ \ \ \ \ \ \ \ {}+C\|\sqrt\rho\,\theta\|_{L_I^\infty L_x^2}
\|\nabla u\|_{L_I^\infty L_x^2}
\|\nabla u\|_{L_I^2L_x^2}
\times\Bigl(
\|\sqrt\rho\,\dot u\|_{L_I^2L_x^2}
+\|\nabla\theta\|_{L_I^2L_x^2}
\Bigr).
\end{align*}
This yields \eqref{eq:nonlinear} by the definition
of $A_1(a,b)$. Similarly, by the Cauchy--Schwarz
inequality in time,
\begin{align*}
 &\int_I\|\sqrt\rho\,\theta\|_2
\|\nabla u\|_2^2\|\nabla\theta\|_2\dt
\leq
\|\sqrt\rho\,\theta\|_{L_I^\infty L_x^2}
\|\nabla u\|_{L_I^\infty L_x^2}
\|\nabla u\|_{L_I^2L_x^2}
\|\nabla\theta\|_{L_I^2L_x^2},
\end{align*}
which gives \eqref{eq:ghz}.

Integrating \eqref{eq:thermal} from $0$ to $t\in[0,T]$
and taking the supremum over $t$ for the weighted
temperature and $t=T$ for the thermal dissipation,
we obtain \eqref{eq:Bintegrated}.

Similarly, integrating \eqref{eq:Vestimate} from $a$
to $t\in I$ and using $V\geq0$, we obtain
\begin{align*}
 &\sup_{t\in I}V(t)
+\int_I\|\sqrt\rho\,\dot u\|_2^2\dt\\
\leq &CV(a)+C\int_I\Bigl(
\|\nabla u\|_2^2\|\nabla u\|_3^2
+\|\sqrt\rho\,\theta\|_2\|\nabla u\|_2^2
\|\nabla\theta\|_2
+\eps^2\|\nabla\theta\|_2^2
\Bigr)\dt.
\end{align*}
Combining this with \eqref{eq:V-grad-comparison}
and using the definitions of $A_1(a,b)$ and $V(a)$,
we obtain \eqref{eq:Aintegrated}.
\end{proof}

\subsubsection{Uniform estimates up to the maximal time}

\begin{Proposition}\label{vac-final}
Assume \eqref{eq:phys}, \eqref{eq:data}--\eqref{eq:compatibility},
$0<E_0<\infty$ and \eqref{hyp:vacuum}. Then, for every $0<T<T^*$,
\begin{equation}\label{eq:vac-bounds}
\begin{aligned}
 &\sup_{[0,T]}\|\rho\|_\infty\le\frac{3}{2}\br,\qquad
 A_1(0,T)\le C,\qquad A_2(T)\le C(1+A_2(0)),\\
 &\sup_{[0,T]}K+\int_0^T(\|\nabla u\|_2^2+\|P\|_2^2+\|\sqrt{\rho}\theta\|_2^2)\dt
 \le\frac{C}{1+A_2(0)}.
\end{aligned}
\end{equation}
Moreover, $A_2(T)\le C(E_0+\sqrt\delta)$.
\end{Proposition}

\begin{proof}
Fix $M,\Nboot\ge1$ to be chosen below and suppose that
\begin{equation}\label{eq:vac-bootstrap}
\begin{aligned}
 &\sup_{[0,T]}\|\rho\|_\infty\le2\br,\quad
 A_1(0,T)\le 2M,\quad A_2(T)\le2\Nboot(1+A_2(0)),\\
 &\sup_{[0,T]}K+\int_0^T(\|\nabla u\|_2^2+\|P\|_2^2+\|\sqrt{\rho}\theta\|_2^2)\dt
 \le\frac{c_*^{\frac{1}{2}}}{1+A_2(0)} .
\end{aligned}
\end{equation}
By \eqref{eq:Bdef},
\[
 \sup_{[0,T]}\|\sqrt{\rho}\theta\|_2^2\le C_{\Nboot}\eps(1+A_2(0)),\qquad
 \int_0^T\|\nabla\theta\|_2^2\dt\le C_{\Nboot}(1+A_2(0)).
\]
Since $A_2(0)\le\frac{\bar\theta E_0}{2}$ and
$\sqrt\eps\,E_0(1+A_2(0))\le\sqrt{c_*}$, we have
$\sqrt\eps(1+A_2(0))\le C$. Thus, by
\eqref{eq:nonlinear}--\eqref{eq:ghz},
\begin{align*}
 &\int_0^T\left(\|\nabla u\|_2^2\|\nabla u\|_3^2+
 \|\sqrt{\rho}\theta\|_2\|\nabla u\|_2^2\|\nabla\theta\|_2\right)\dt\\
\le &C_{M,\Nboot}\frac{c_*^{\frac{1}{4}}}{(1+A_2(0))^{\frac{1}{2}}}
           \bigl(1+\sqrt\eps(1+A_2(0))\bigr)
 \le C_{M,\Nboot}c_*^{\frac{1}{4}}.
\end{align*}
Also $\eps^2 E_0(1+A_2(0))\le\sqrt{c_*}$. Hence
\eqref{eq:Bintegrated}--\eqref{eq:Aintegrated} yield
\begin{align*}
 &A_2(T)\le C A_2(0)+C_{M,\Nboot}c_*^{\frac{1}{4}},\\
 &A_1(0,T)\le C(1+M_0)+C_{\Nboot}+C_{M,\Nboot}c_*^{\frac{1}{4}}.
\end{align*}
Choose $\Nboot$ and then $M>M_0+1$ sufficiently large.
For small $c_*$, we obtain $A_2(T)\le\Nboot(1+A_2(0))$
and $A_1(0,T)\le M$. Hereafter $C$ may depend on these choices.
By \eqref{eq:Psi}, \eqref{eq:comm-target}--\eqref{eq:comm-interval}
and \eqref{eq:vac-bootstrap},
\[
 \sup_{[0,T]}\|\Psi\|_\infty\le Cc_*^{\frac{1}{8}},\qquad
 \int_0^T\|\J\|_\infty\dt
 \le Cc_*^{\frac{1}{4}}\frac{1+(1+A_2(0))^{\frac{1}{2}}}{(1+A_2(0))^{\frac{1}{2}}}.
\]
It follows from \eqref{eq:q-density-bound} that $\rho\le\frac{3\br}{2}$.

For $s\le\min\{E_0^2,T\}$, \eqref{eq:potential-bounds} and \eqref{eq:kinetic} give
\begin{equation}\label{eq:vac-initial}
 \sup_{[0,s]}K+\int_0^s(\|\nabla u\|_2^2+\|P\|_2^2+\|\sqrt{\rho}\theta\|_2^2)\dt
 \le C\bigl(K_0+\eps E_0^2(1+A_2(0))\bigr)
 \le\frac{Cc_*}{1+A_2(0)} .
\end{equation}
If $T>E_0^2$, averaging \eqref{eq:V-grad-comparison} over
$[\frac{E_0^2}{4},\frac{E_0^2}{2}]$ gives a time $\tau$ in this interval with
\[
 V(\tau)\le\frac{Cc_*}{E_0^2(1+A_2(0))}.
\]
Interpolating $F$, $\omega$ and $P$ separately between $L^2$ and
$L^6$, we deduce from \eqref{elliptic}--\eqref{eq:flux-vorticity-L6}
that
\[
 \|\nabla u\|_3^2\le C\bigl(V^{\frac{1}{2}}\|\sqrt\rho\,\dot u\|_2+
 \|\sqrt{\rho}\theta\|_2\|\nabla\theta\|_2\bigr).
\]
By \eqref{eq:Vestimate}, Young's inequality and
$\|\nabla u\|_2^2\le C(V+\|\sqrt{\rho}\theta\|_2^2)$ give
\begin{equation}\label{eq:massfree-V}
\begin{aligned}
 &V'+c\|\sqrt\rho\,\dot u\|_2^2
 \le C(\|\nabla u\|_2^4+\|\sqrt{\rho}\theta\|_2\|\nabla\theta\|_2)V
 +C(\|\sqrt{\rho}\theta\|_2^3\|\nabla\theta\|_2+\eps^2\|\nabla\theta\|_2^2).
\end{aligned}
\end{equation}
By the Cauchy--Schwarz inequality and \eqref{eq:vac-bootstrap},
\begin{align*}
 &\int_0^T(\|\nabla u\|_2^4+\|\sqrt{\rho}\theta\|_2\|\nabla\theta\|_2)\dt
 \le Cc_*^{\frac{1}{4}},\\
 &\int_0^T(\|\sqrt{\rho}\theta\|_2^3\|\nabla\theta\|_2+\eps^2\|\nabla\theta\|_2^2)\dt
 \le C\eps(1+A_2(0))(c_*^{\frac{1}{4}}+\eps)
 \le\frac{Cc_*}{E_0^2(1+A_2(0))}.
\end{align*}
Gronwall's inequality yields
\[
 \sup_{[\tau,T]}V+\int_\tau^T\|\sqrt\rho\,\dot u\|_2^2\dt
 \le \frac{Cc_*}{E_0^2(1+A_2(0))}.
\]
On the other hand, by \eqref{eq:energy}, \eqref{eq:potential-bounds}
and \eqref{eq:Nbound},
\begin{align*}
 &\sup_{[0,T]}\|\Phi\|_\infty
 \le C\bigl(\eps^2E_0(1+A_2(0))\bigr)^{\frac{1}{3}}\le Cc_*^{\frac{1}{6}},\\
 &\frac{\mathcal N(\tau)}{\eps}
\le CE_0\bigl(\eps^2E_0(1+A_2(0))\bigr)^{\frac{1}{3}}
 = C\frac{(\eps E_0^2(1+A_2(0))^2)^{\frac{2}{3}}}{1+A_2(0)} .
\end{align*}
Taking $c_*$ small enough for Proposition~\ref{prop:comp} and
applying \eqref{eq:integrated} on $[\tau,T]$, we get
\[
 \sup_{[\tau,T]}K+\int_\tau^T(\|\nabla u\|_2^2+\|P\|_2^2+\|\sqrt{\rho}\theta\|_2^2)\dt
 \le\frac{Cc_*^{\frac{2}{3}}}{1+A_2(0)}.
\]
Together with \eqref{eq:vac-initial}, this improves the last
bound in \eqref{eq:vac-bootstrap} for $Cc_*^{\frac{2}{3}}<c_*^{\frac{1}{2}}$.
Since all the upper bounds in \eqref{eq:vac-bootstrap} hold
strictly at $T=0$, continuity gives \eqref{eq:vac-bounds} for
every $T<T^*$.

For $E_0\ge1$, the last assertion follows from
$A_2(0)\le\frac{\bar\theta E_0}{2}$. Let $0<E_0<1$. By
\eqref{eq:vac-bounds} the above bound for $\|\Phi\|_\infty$ holds
on every $[0,T]$ with $T<T^*$. Using
$\|\sqrt{\rho_0}\theta_0\|_2^2\le C\eps E_0$ in \eqref{eq:Nbound} and taking $s=0$
in \eqref{eq:integrated}, we have
\[
 \int_0^T\|\nabla u\|_2^2\dt
 \le C\bigl(K_0+E_0(\eps E_0)^{\frac{2}{3}}+E_0^2\bigr)
 \le C(\delta+E_0^2).
\]
Since $A_1(0,T)+A_2(T)\le C$, \eqref{eq:nonlinear}
and \eqref{eq:Bintegrated} now yield
\[
 A_2(T)\le C\bigl(E_0+(\eps^2E_0)^{\frac{2}{3}}+\sqrt{\delta+E_0^2}\bigr)
 \le C(E_0+\sqrt\delta).\qedhere
\]
\end{proof}
\section{A priori estimates for a positive far-field state}
\label{sec:positive}

Throughout this section $\bt>0$ and $0<\rr\le\frac{\br}{e}$. Set
\begin{equation}\label{eq:density-weight}
 d=\max\left\{\eps,\frac{1}{\log(\frac{\br}{\rr})}\right\}.
\end{equation}
Then $\eps\le d\le1$ and $\rr\le\br e^{-\frac{1}{d}}$. In particular,
$d=\eps$ under \eqref{small}.
Since $P$ tends to a positive constant at infinity, the pressure
estimate of Proposition~\ref{prop:comp} is no longer available.
We obtain the dissipation of $u$ and $\theta$ from the relative
energy $\mathcal E_p$ in \eqref{energy}. The quadratic thermal term leaves two nonlinear terms in the energy
balance.

A second difficulty arises in \eqref{eq:q-integrated}. The pressure
fluctuation $\Pi$ may be negative even at high density, and the
bound $\Pi\ge-\pp$ gives a contribution growing linearly in time.
We first estimate how long it takes for $\theta$ to reach $\frac{\bt}{2}$
throughout space. From that time on, the pressure damps the growth
of the density whenever $\rho\ge\br$.

In addition to $A_1$ in \eqref{eq:ABdef}, we use
\[
 \Bcal(T)=\sup_{0\le t\le T}\mathcal E_p(t)
 +\int_0^T\bigl(\|\nabla u\|_2^2+\|\nabla\theta\|_2^2\bigr)\dt .
\]
Our goal is the following estimate.

\begin{Proposition}\label{pos-final}
Assume \eqref{eq:phys}, \eqref{eq:data}--\eqref{eq:compatibility},
$E_0<\infty$ and \eqref{hyp:positive}. Then, for every $0<T<T^*$,
\[
 \sup_{0\le t\le T}\|\rho(t)\|_\infty\le\frac{3}{2}\br,\qquad
 A_1(0,T)\le C,\qquad \Bcal(T)\le C(E_0+\sqrt{E_0}).
\]
Both $c_*$ and $C$ depend only on the fixed parameters.
In particular, they are independent of $\eps$, $\rr$, $E_0$ and $T$.
\end{Proposition}

\subsection{Pressure fluctuations and relative energy estimates}

The logarithmic density potential in \eqref{energy} controls
$\|\rho-\rr\|_2^2$ with a factor $d$. The corresponding factor
for $\|\sqrt{\rho}(\theta-\bt)\|_2^2$ is $\eps$.

\begin{Lemma}\label{diff}
Suppose $0\le\rho\le2\br$ on $\R^3\times I$, where $I$ is a
compact subinterval of $[0,T^*)$. Then
\begin{equation}\label{press}
\begin{aligned}
 &{\|\sqrt{\rho}(\theta-\bt)\|_2^2\le C\eps\mathcal E_p,\qquad
 \|\rho-\rr\|_2^2+\|\Pi\|_2^2\le Cd\mathcal E_p,}\\
 &\ \ \ \ \ \ \ \ \ \ \ \ \  \ \ \ \|\Pi\|_6\le C\bigl(\|\nabla\theta\|_2+({d} \mathcal E_p)^{\frac{1}{6}}\bigr).
\end{aligned}
\end{equation}
Moreover,
\begin{equation}\label{interp}
\begin{aligned}
 &\|\nabla u\|_3^2+\|\Pi\|_3^2
 \le C\bigl[
 (\|\nabla u\|_2+\sqrt{{d} \mathcal E_p})\|\sqrt\rho\,\dot u\|_2
 +\sqrt{{d} \mathcal E_p}\,\|\nabla\theta\|_2+({d} \mathcal E_p)^{\frac{2}{3}}\bigr].
\end{aligned}
\end{equation}
\end{Lemma}

\begin{proof}
For $0\le h\le2\br$, Taylor's formula gives
\(\displaystyle
 \frac{G(h)}{(h-\rr)^2}
 =\int_0^1\frac{1-s}{\rr+s(h-\rr)}\ds ,
\)
with the values at $0$ and $\rr$ understood by continuity.
The quotient is nonincreasing in $h$. Writing
$\ell_\rho=\log(\frac{2\br}{\rr})\ge\log 2+\frac{1}{d}$, we have
\[
 \ell_\rho -1+e^{-\ell_\rho}=\int_0^{\ell_\rho} (1-e^{-s})\ds
 \ge\frac{1}{2}(\ell_\rho -\log 2)\ge\frac{1}{2d}.
\]
Hence
\[
 \frac{G(h)}{(h-\rr)^2}
 \ge\frac{2\br(\ell_\rho -1+e^{-\ell_\rho})}{(2\br-\rr)^2}
 \ge\frac{1}{4\br{d}}.
\]
By \eqref{energy}, $\|\rho-\rr\|_2^2\le Cd\mathcal E_p$
and $\|\sqrt{\rho}(\theta-\bt)\|_2^2\le C\eps\mathcal E_p$.
The decomposition of $\Pi$ now gives \eqref{press}, since
$\|\rho-\rr\|_6\le C\|\rho-\rr\|_2^{\frac{1}{3}}$ and
$\|\theta-\bt\|_6\le C\|\nabla\theta\|_2$.
Finally, $\|F\|_2+\|\omega\|_2\le C(\|\nabla u\|_2+\sqrt{{d} \mathcal E_p})$.
Interpolating $F,\omega,\Pi$ separately between $L^2$ and $L^6$
and using \eqref{elliptic} and \eqref{eq:flux-vorticity-L6}
proves \eqref{interp}.
\end{proof}

In particular, by \eqref{common-comm} and \eqref{press},
\begin{equation}\label{comm}
 \|\J\|_\infty\le C\|\nabla u\|_2
 \bigl(\|\sqrt\rho\,\dot u\|_2+\|\nabla\theta\|_2+({d} \mathcal E_p)^{\frac{1}{6}}\bigr).
\end{equation}

\begin{Lemma}\label{energy-lemma}
Under the hypotheses of Lemma~\ref{diff}, for almost every $t\in I$,
\begin{align}
 &\mathcal E_p'+c\bigl(\pnorm{\nabla u}2^2+\pnorm{\nabla\theta}2^2\bigr)
 \le C\pnorm{\nabla u}2^2
       \bigl(\pnorm{\nabla u}3^2+\|\sqrt{\rho}(\theta-\bt)\|_2^2\pnorm{\nabla u}2^2\bigr).
       \label{Bdiff}
\end{align}
\end{Lemma}

\begin{proof}
The continuity equation gives
\[
 \frac{\mathrm d}{\mathrm dt}\int G(\rho)\dx
 =-\int(\rho-\rr)\di u\dx.
\]
To justify this identity at vacuum, first use
$G_a(h)=(h+a)\log(\frac{h+a}{\rr+a})-h+\rr$ with $a>0$.
Then $hG_a'(h)-G_a(h)=h-\rr-a\log(\frac{h+a}{\rr+a})$.
Since $0\le G_a\le G$ and
$|a\log(\frac{h+a}{\rr+a})|\le|h-\rr|$, dominated convergence
in the time-integrated identity gives the claim as $a\to0^+$.

Test the temperature equation by $\frac{\theta-\bt}{\bt}$ and add
\eqref{eq:kinetic-identity} and $R\bt$ times the preceding
identity. The terms linear in $\theta-\bt$ cancel, giving
\begin{equation*}
\begin{aligned}
 &\mathcal E_p'+\int Q\dx+\frac{\kappa}{\bt}\pnorm{\nabla\theta}2^2
 =\frac{1}{\bt}\int\bigl[
 (\theta-\bt)Q-R\rho(\theta-\bt)^2\di u\bigr]\dx .
\end{aligned}
\end{equation*}
By H\"older's inequality, Sobolev embedding and interpolation,
\begin{align*}
 &\left|\int(\theta-\bt)Q\dx\right|
 \le C\|\nabla\theta\|_2\|\nabla u\|_2\|\nabla u\|_3,\\
 &\left|\int\rho(\theta-\bt)^2\di u\dx\right|
 \le C\|\rho(\theta-\bt)\|_3\|\nabla\theta\|_2\|\nabla u\|_2
 \le C\|\sqrt\rho\,(\theta-\bt)\|_2^{\frac{1}{2}}
       \|\nabla\theta\|_2^{\frac{3}{2}}\|\nabla u\|_2.
\end{align*}
Here we used $\|\rho(\theta-\bt)\|_3^2
\le\|\rho(\theta-\bt)\|_2\|\rho(\theta-\bt)\|_6
\le C\|\sqrt\rho\,(\theta-\bt)\|_2\|\nabla\theta\|_2$.
Applying Young's inequality to both terms and using the viscous
coercivity in \eqref{eq:korn-whole}, we obtain \eqref{Bdiff}.
\end{proof}

For $I=[t_1,t_2]\subset[0,T]$, write
\[
 \Ical(I)=\int_I\|\nabla u\|_2^2
 \bigl(\|\nabla u\|_3^2+\|\Pi\|_3^2+\|\sqrt{\rho}(\theta-\bt)\|_2^2\|\nabla u\|_2^2\bigr)\dt .
\]
Under the bound $0\le\rho\le2\br$ on $[0,T]$, integration of
\eqref{Bdiff} and \eqref{Vdiff}, together with \eqref{V-compare},
gives
\begin{align}
 &\Bcal(T)
 \le C\bigl(E_0+\Ical([0,T])\bigr),
 \label{int-B}\\
 &A_1(t_1,t_2)
 \le C\left(
 V(t_1)+\sup_{t\in I}\pnorm{\Pi(t)}2^2
 +\Ical(I)+\eps^2\int_I\pnorm{\nabla\theta}2^2\dt
 \right).
 \label{int-A}
\end{align}

By Lemmas~\ref{lem:local} and~\ref{lem:time-continuity},
$\Bcal(T)$, $A_1(t_1,T)$ and the running supremum of
$\|\rho\|_\infty$ are continuous in $T$.

\subsection{Recovery of a positive temperature lower bound}

We use a level-set argument related to that of Mellet and
Vasseur \cite{MV}. The dependence of the recovery time on the
size of the fluctuations is needed in the density estimate.

\begin{Lemma}\label{rec}
Suppose that $0\le\rho\le2\br$ on $[0,T]\times\R^3$,
where $T<T^*$, and that
\begin{equation}\label{windows}
\begin{aligned}
 &{\sup_{0\le t\le T}\|\sqrt{\rho(t)}(\theta-\bt)(t)\|_2^2
 +\eps\int_0^T\pnorm{\nabla\theta}2^2\dt\le\eta,}\\
 &{\sup_{0\le t\le T}\|\rho-\rr\|_2^2+
 \int_0^T\pnorm{\sqrt\rho\,\dot u}2^2\dt\le C_0}
\end{aligned}
\end{equation}
for some $\eta>0$ and a fixed constant $C_0>0$.
Then there exist positive constants $\eta_*$ and $c_{\mathrm{rec}}$,
depending only on $C_0$ and the fixed parameters,
such that, if $\eta\le \eta_*$ and
\[
 T_{\mathrm{rec}}:=\frac{c_{\mathrm{rec}}\eta^{\frac{2}{3}}}{\eps}\le T,
\]
then
\[
 \theta(t,x)\ge\frac{\bt}{2},
 \qquad x\in\R^3,\quad T_{\mathrm{rec}}\le t\le T.
\]
\end{Lemma}

\begin{proof}
In the slow time $s=\eps t$, let $w$ be the temperature deficit
introduced in Section~\ref{sec:strategy} and set $f=|F|+(\rho-\rr)_+$.
In the rescaled equations we suppress the substitution $t=\frac{s}{\eps}$
and retain $\dot u$ for
the material derivative in the original time variable.
The rescaled continuity equation is
$\partial_s\rho+\eps^{-1}\di(\rho u)=0$,
and the temperature equation becomes
\[
 \rho\left(\partial_s+\eps^{-1}u\cdot\nabla\right)\theta
 -\frac{\kappa}{R}\Delta\theta
 =\frac{Q}{R}-\rho\theta\di u.
\]
On $\{w>0\}$, we have $0\le\theta\le\bt$ and
\(\displaystyle
 \Pi=R\rho(\theta-\bt)+R\bt(\rho-\rr)
 \le R\bt(\rho-\rr)_+.
\)
Hence, by $Q\ge0$ and $\nu\di u=F+\Pi$, we have
\(\displaystyle
 \rho\theta\di u-\frac{Q}{R}\le C\rho f
 \quad\text{on }\{w>0\}.
\)

Let $I=[s_0,s_0+\ell]\subset[0,\eps T]$.
Then \eqref{windows} yields
\begin{equation}\label{window-bound}
 \sup_{s\in I}\int\rho w^2
 +\int_I\pnorm{\nabla w}2^2\ds\le\eta.
\end{equation}
Moreover, \eqref{elliptic}, Sobolev's inequality and
the upper bound on $\rho$ give
\begin{align*}
 &\int_I\pnorm f6^2\ds
 \le C\int_I\left(
       \pnorm{\sqrt\rho\,\dot u}2^2
       +\pnorm{\rho-\rr}2^{\frac{2}{3}}\right)\ds
 \le C(\eps+{\ell}).
\end{align*}

For $b>0$, set
\[
 w_b=(w-b)_+,\qquad
 M_b(s)=\int_{\{w>b\}}\rho\dx.
\]
Testing the temperature equation by $-w_b$ and using
the continuity equation, we obtain
\[
 \frac{1}{2}\frac{\mathrm d}{\mathrm ds}
 \int\rho w_b^2
 +\frac{\kappa}{R}\pnorm{\nabla w_b}2^2
 \le C\int\rho f w_b.
\]
Here the transport terms combine into the time derivative of
$\frac{1}{2}\int\rho w_b^2\dx$ by the rescaled continuity equation,
without division by $\rho$.
This test is justified by a standard truncation argument
and the local regularity in Lemma~\ref{lem:local}, since
$w_b\in H^1(\R^3)$ by
\(\displaystyle
 \pnorm{w_b}2^2\le b^{-4}\pnorm{\theta-\bt}6^6.
\)

By H\"older's and Sobolev's inequalities, we get
\begin{align*}
 &\int\rho f w_b
 \le\pnorm{\rho\mathbf{1}_{\{w>b\}}}{\frac{3}{2}}
       \pnorm f6\pnorm{w_b}6
 \le CM_b^{\frac{2}{3}}\pnorm f6\pnorm{\nabla w_b}2.
\end{align*}
Young's inequality therefore yields
\begin{equation}\label{truncated}
 \frac{\mathrm d}{\mathrm ds}\int\rho w_b^2
 +c\pnorm{\nabla w_b}2^2
 \le C\pnorm f6^2M_b^{\frac{4}{3}}.
\end{equation}

We now apply a De Giorgi iteration on $I$.
For $n\ge0$, let
\[
 b_n=\frac{\bt}{2}-\bt\,2^{-n-2},\qquad
 s_n=s_0+\frac{\ell}{2}(1-2^{-n}),\qquad
 I_n=[s_n,s_0+\ell],
\]
and define
\begin{equation}\label{Yn}
 Y_n=\sup_{s\in I_n}\int\rho w_{b_n}^2\dx
     +\int_{I_n}\pnorm{\nabla w_{b_n}}2^2\ds.
\end{equation}
By \eqref{window-bound} and \eqref{Yn}, $Y_0\le\eta$.
For $n\ge1$, since $w_{b_{n-1}}\ge b_n-b_{n-1}$
on $\{w>b_n\}$, we have
\begin{equation}\label{level-mass}
 \sup_{s\in I_{n-1}}M_{b_n}(s)
 \le(b_n-b_{n-1})^{-2}Y_{n-1}
 \le C2^{2n}Y_{n-1}.
\end{equation}
Furthermore, H\"older's and Sobolev's inequalities again give
\[
 \int\rho|v|^{\frac{10}{3}}
 \le\left(\int\rho|v|^2\right)^{\frac{2}{3}}
     \left(\int\rho|v|^6\right)^{\frac{1}{3}}
 \le C\left(\int\rho|v|^2\right)^{\frac{2}{3}}
     \pnorm{\nabla v}2^2.
\]
It follows that
\begin{align}
 &\int_{I_{n-1}}\int\rho w_{b_n}^2\ds
 \le C2^{\frac{4n}{3}}
 \int_{I_{n-1}}\int\rho w_{b_{n-1}}^{\frac{10}{3}}\ds
 \le C2^{\frac{4n}{3}}Y_{n-1}^{\frac{5}{3}}.
 \label{parabolic-interp}
\end{align}

Applying \eqref{truncated} with $b=b_n$ and a time
cutoff increasing from zero to one between $s_{n-1}$
and $s_n$, and using \eqref{level-mass}
and \eqref{parabolic-interp}, we deduce for some $A>1$ that
\begin{align}
 &Y_n
 \le\frac{C2^n}{\ell}
      \int_{I_{n-1}}\int\rho w_{b_n}^2\ds
     +C\left(\int_I\pnorm f6^2\ds\right)\left(\sup_{I_{n-1}}M_{b_n}\right)^{\frac{4}{3}}
\notag\\
 &\le CA^n\left(
      \ell^{-1}Y_{n-1}^{\frac{5}{3}}
      +\left(\int_I\pnorm f6^2\ds\right)Y_{n-1}^{\frac{4}{3}}\right).
 \label{iter}
\end{align}

Now choose $\ell=c_{\mathrm{rec}}\eta^{\frac{2}{3}}$ and set $y_n=\frac{Y_n}{\eta}$.
Then $y_0\le1$ and, by \eqref{iter}, we also have
\[
 y_n\le CA^n\left[
 c_{\mathrm{rec}}^{-1}y_{n-1}^{\frac{5}{3}}
 +(\eps+{c_{\mathrm{rec}}\eta^{\frac{2}{3}}})\eta^{\frac{1}{3}}y_{n-1}^{\frac{4}{3}}\right].
\]
Since $\eps\le1$, we may first choose $c_{\mathrm{rec}}$ sufficiently
large and then $\eta_*$ sufficiently small such that
\[
 C\left[c_{\mathrm{rec}}^{-1}+(1+{c_{\mathrm{rec}}\eta^{\frac{2}{3}}})\eta^{\frac{1}{3}}\right]
 \le A^{-4}
 \qquad\text{for }0<\eta\le \eta_*.
\]
Since $y_0\le1$, induction gives
\(\displaystyle
 y_n\le A^{n-4}y_{n-1}^{\frac{4}{3}}\le A^{-3n}.
\)
Thus $Y_n\to0$ as $n\to\infty$, and hence
\[
 \int_{s_0+\frac{\ell}{2}}^{s_0+\ell}
 \pnorm{\nabla(w-\frac{\bt}{2})_+}2^2\ds=0.
\]
By Sobolev's inequality,
$(w-\frac{\bt}{2})_+=0$ almost everywhere on
$[s_0+\frac{\ell}{2},s_0+\ell]\times\R^3$,
including the vacuum region.

Finally, for any $s\in[\ell,\eps T]$, we apply the
above argument to the interval $[s-\ell,s]$.
The continuity of $\theta-\bt$ in $D_0^1\cap D^2$
and the Sobolev embedding yield
$\theta(\frac{s}{\eps},x)\ge\frac{\bt}{2}$ for every $x\in\R^3$.
Since $\frac{\ell}{\eps}=T_{\mathrm{rec}}$, this proves the claim.
\end{proof}

\subsection{Density comparison along particle trajectories}
Since $\rr\le\frac{\br}{e}$, we have the following lower bound
wherever $\theta\ge\frac{\bt}{2}$ and $\rho\ge\br$:
Since $\rr\le\frac{\br}{e}$, wherever $\theta\ge\frac{\bt}{2}$ and $\rho\ge\br$, then
\begin{equation}\label{positive}
 \Pi\ge R\bt\left(\frac{\br}{2}-\rr\right)
 \ge R\bt\br\left(\frac{1}{2}-e^{-1}\right)
 =:p_c>0.
\end{equation}
\begin{Lemma}\label{comparison}
Suppose that
\[
 \theta\ge\frac{\bt}{2}
 \quad\text{on }[t_0,T]\times\R^3,
 \qquad
 \pnorm{\rho(t_0)}\infty\le\frac{5}{4}\br.
\]
Assume further that, for some $\sigma\in[0,p_c]$ and
every $t_0\le s\le t\le T$,
\begin{equation}\label{comm-budget}
 \int_s^t\pnorm{\J(r)}\infty\,\mathrm dr
 \le\sigma(1+t-s).
\end{equation}
Then, for every $t\in[t_0,T]$, we have
\begin{equation}\label{density-after}
 \pnorm{\rho(t)}\infty
 \le\frac{5}{4}\br
 \exp\left\{\frac{1}{\nu}\left(
 2\sup_{t_0\le r\le T}\pnorm{\Psi(r)}\infty
 +\sigma\right)\right\}.
\end{equation}
\end{Lemma}

\begin{proof}
Consider a path in Lemma~\ref{lem:log} with $\rho_X(t)>\br$.
Let $s$ be its last crossing of $\br$ in $[t_0,t]$, or $t_0$
if there is no crossing. Then $\rho_X(s)\le\frac{5\br}{4}$ and
$\rho_X\ge\br$ on $[s,t]$. By \eqref{eq:q-integrated},
\eqref{positive} and \eqref{comm-budget},
\[
 \nu\log\frac{\rho_X(t)}{\rho_X(s)}
 \le 2\sup_{t_0\le r\le T}\|\Psi(r)\|_\infty
      +\sigma+(\sigma-p_c)(t-s).
\]
Since $\sigma\le p_c$, this proves \eqref{density-after}.
\end{proof}

We record how this comparison will be used in both energy regimes.
Choose $T_h\ge T_{\mathrm{rec}}$, where $T_{\mathrm{rec}}$ is given
by Lemma~\ref{rec}. If $T<T_h$, no lower
bound on $\theta$ beyond nonnegativity is needed. By
\eqref{density-before} and Lemma~\ref{comparison}, it suffices to verify
\begin{equation}\label{two-intervals}
\begin{aligned}
 &2\sup_{[0,T]}\|\Psi\|_\infty
 +\int_0^{\min\{T,T_h\}}\|\J\|_\infty\dt+\pp T_h\le\nu\log(\frac{5}{4}),\\
 &2\sup_{[0,T]}\|\Psi\|_\infty+\sigma\le\nu\log(\frac{6}{5}),
\end{aligned}
\end{equation}
where the second inequality and \eqref{comm-budget} with $t_0=T_h$
and $\sigma\le p_c$ are required only if $T>T_h$.
The first inequality gives $\rho\le\frac{5\br}{4}$ up to $\min\{T,T_h\}$, and the
second gives $\rho\le(\frac{5}{4})(\frac{6}{5})\br=\frac{3\br}{2}$ thereafter.

\subsection{Moderate and large initial relative energy}
Let $E\ge\max\{1,E_0\}$ and set
\begin{equation}\label{eq:chi-weight}
 \chi=K_0E\left(\frac{d}{\eps}\right)^{\frac{1}{3}}
                  +\frac{d^2 E^4}{\eps}.
\end{equation}
We assume $\chi\le1$. Since $d\ge\eps$ and $E\ge1$, we have
\begin{equation}\label{small-parameters}
 dE^4\le\chi,\qquad (K_0+dE) E\le K_0E+dE^4\le\chi .
\end{equation}
\subsubsection{Estimates on the initial time interval}
Let $0<T\le1$ with $T<T^*$ and suppose that
\begin{equation}\label{early-bootstrap}
 \sup_{0\le t\le T}\pnorm{\rho(t)}\infty\le2\br,\qquad
 A_1(0,T)\le M,\qquad \Bcal(T)\le NE,
\end{equation}
where $M,N\ge1$ are fixed below. By \eqref{press},
\eqref{kinetic} and using $T\le1$, we have
\begin{equation}\label{earlyD}
 \sup_{0\le t\le T}K(t)+\int_0^T\pnorm{\nabla u}2^2\dt
 \le C_N(K_0+{d} E) .
\end{equation}
In particular,
\(\displaystyle
 \sup_{[0,T]}(\|\sqrt{\rho}(\theta-\bt)\|_2^2+\|\Pi\|_2^2)\le C_N{d} E,\
 \int_0^T\|\nabla u\|_2^4\dt\le C_{N,M}(K_0+dE) .
\)
Applying Cauchy--Schwarz to the terms containing
$\|\sqrt\rho\,\dot u\|_2$ and $\|\nabla\theta\|_2$ in
\eqref{interp} gives
\begin{equation}\label{earlyR}
 \Ical([0,T])\le C_{N,M}
 \left(\sqrt{K_0+dE}+(K_0+dE)\sqrt E+
       ({d} E)^{\frac{2}{3}}(K_0+dE)+{d} E(K_0+dE)\right)
 \le C_{N,M}\chi^{\frac{1}{2}}.
\end{equation}
Here we used \eqref{small-parameters} and $E\ge1$.
Since $V(0)\le C(M_0+(K_0+dE))$ by \eqref{V-compare} and
$\eps^2\Bcal(T)\le N(K_0+dE)$, \eqref{int-B}--\eqref{int-A} imply
\(\displaystyle
 \Bcal(T)\le C_0 E+C_{N,M}\sqrt\chi,\
 A_1(0,T)\le C_0(1+M_0)+C_{N,M}\sqrt\chi .
\)
Fix $N\ge4C_0$ and $M\ge4C_0(1+M_0)$ with $C_0\ge1$.
For sufficiently small $\chi$,
\begin{equation}\label{early-energy-improve}
 \Bcal(T)\le N\frac{E}{2},\qquad A_1(0,T)\le \frac{M}{2} .
\end{equation}
Then \eqref{eq:Psi}, \eqref{comm} and \eqref{earlyD} imply
\[
 \sup_{[0,T]}\|\Psi\|_\infty\le C_{N,M}(K_0+dE)^{\frac{1}{4}},
 \qquad
 \int_0^T\|\J\|_\infty\dt\le C_{N,M}\sqrt{(K_0+dE)E}.
\]
Since $\pp T\le C e^{-\frac{1}{d}}\le Cd\le C\chi$,
\eqref{density-before} yields, upon reducing $\chi$,
\begin{equation}\label{early-density-improve}
 \sup_{[0,T]}\|\rho\|_\infty\le\frac{5}{4}\br.
\end{equation}
These strict improvements close \eqref{early-bootstrap} by continuity.
If $T^*\le1$, then $\int_0^{T^*}\|u\|_6^4\dt\le CM^2$ by
Sobolev's inequality, contradicting \eqref{eq:continuation}.
Thus $T^*>1$.
Averaging \eqref{earlyD} over $[\frac{1}{4},\frac{1}{2}]$ and using
\eqref{V-compare} and \eqref{press}, we find $\tau\in[\frac{1}{4},\frac{1}{2}]$
such that
\begin{equation}\label{lateinitial}
 \|\nabla u(\tau)\|_2^2+V(\tau)\le C_N(K_0+dE) .
\end{equation}

\subsubsection{Energy estimates after the restart}

The bound in \eqref{lateinitial} is of order $(K_0+dE)$.
Under the assumption $\Bcal(T)\le NE$, the last term in
\eqref{interp} contributes at most
\[
 C\int_\tau^T(d\mathcal E_p)^{\frac{2}{3}}\|\nabla u\|_2^2\dt
 \le C_N E(dE)^{\frac{2}{3}}
\]
to $\Ical([\tau,T])$. We therefore estimate $A_1(\tau,T)$ in
terms of the sum
\[
 S=K_0+dE+E(dE)^{\frac{2}{3}}.
\]
Since ${d} E^4\le\chi\le1$, we have
\(\displaystyle
 {d} E^3=({d} E^4)^{\frac{1}{3}}E({d} E)^{\frac{2}{3}}\le S
\)
and
\begin{equation}\label{ES}
 ES=(K_0+dE) E+({d} E^4)^{\frac{2}{3}}
 \le\chi+\chi^{\frac{2}{3}}\le2\chi^{\frac{2}{3}}.
\end{equation}

Let $I=[\tau,T]$, where $\tau\le T<T^*$, and suppose that
\begin{equation}\label{late-bootstrap}
 \sup_{0\le t\le T}\pnorm{\rho(t)}\infty\le2\br,\qquad
 A_1(\tau,T)\le\Lambda S,\qquad
 \Bcal(T)\le NE,
\end{equation}
where $\Lambda\ge1$ is to be chosen independently of $E$.
By \eqref{early-energy-improve},
\eqref{early-density-improve} and \eqref{lateinitial},
these bounds hold strictly at $T=\tau$ for sufficiently
large $\Lambda$.
By Cauchy--Schwarz inequality and $\displaystyle\int_I\|\nabla u\|_2^4\dt\le N\Lambda SE$,
\[
 \int_I\|\nabla u\|_2^2\|\sqrt\rho\,\dot u\|_2\dt
 \le C_N\Lambda S\sqrt E,\qquad
 \int_I\|\nabla u\|_2^2\|\nabla\theta\|_2\dt
 \le C_N\sqrt{\Lambda S}\,E.
\]
Also,
\[
 \int_I \|\sqrt{\rho}(\theta-\bt)\|_2^2\|\nabla u\|_2^4\dt
 \le C_N{d} E^2\Lambda S.
\]
Thus \eqref{press} and \eqref{interp} give
\begin{align*}
 &\Ical(I)\le C_N\bigl[
 (\sqrt{\Lambda S}+\sqrt{{d} E})\Lambda S\sqrt E
 +\sqrt{{d} E^3\Lambda S}
 +E({d} E)^{\frac{2}{3}}+{d} E^2\Lambda S\bigr].
\end{align*}
Since ${d} E\le S$, ${d} E^3\le S$ and
${d} E^2\le\chi$, \eqref{ES} implies
\begin{equation}\label{R-budget}
 \Ical(I)\le C_N\Lambda S
 \bigl(\sqrt{\Lambda}\,\chi^{\frac{1}{3}}+\Lambda^{-\frac{1}{2}}\bigr).
\end{equation}
Also, $\sup_I\|\Pi\|_2^2+\eps^2\int_I\|\nabla\theta\|_2^2\dt
\le C_N{d} E$. By \eqref{int-A} and \eqref{lateinitial},
\[
 \frac{A_1(\tau,T)}{\Lambda S}
 \le C_N\left(\Lambda^{-\frac{1}{2}}+\sqrt\Lambda\,\chi^{\frac{1}{3}}\right).
\]
Choose $\Lambda$ large and then $\chi$ sufficiently small to obtain
\begin{equation}\label{late-A-improve}
 A_1(\tau,T)\le\frac{1}{2}\Lambda S .
\end{equation}
For this choice of $\Lambda$, \eqref{R-budget} gives
$\Ical(I)\le C_{N,\Lambda}\chi^{\frac{2}{3}}$. Hence, by \eqref{int-B},
\eqref{earlyR} and $N\ge4C_0$, after decreasing $\chi$ further,
\begin{equation}\label{late-B-improve}
 \Bcal(T)\le C_0E+C_{N,M,\Lambda}\sqrt\chi\le N\frac{E}{2} .
\end{equation}

\subsubsection{Uniform upper bound for the density}

We verify \eqref{two-intervals}. By \eqref{energy}, \eqref{press},
\eqref{early-energy-improve} and
\eqref{late-A-improve}--\eqref{late-B-improve}, we have
\begin{align*}
 &\sup_{[0,T]}\|\sqrt{\rho}(\theta-\bt)\|_2^2+\eps\int_0^T\|\nabla\theta\|_2^2\dt
 \le C_N\eps E,\\
 &\sup_{[0,T]}\|\rho-\rr\|_2^2+\int_0^T\|\sqrt\rho\,\dot u\|_2^2\dt
 \le C_N dE+M+2\Lambda .
\end{align*}
Thus \eqref{windows} holds with $\eta=C_N\eps E$ and a fixed $C_0$.
Choose $L\ge1$ sufficiently large and set
\begin{equation}\label{Th}
 T_h=L\eps^{-\frac{1}{3}}E^{\frac{2}{3}},\qquad
 T_h(dE)^{\frac{1}{3}}=LE(\frac{d}{\eps})^{\frac{1}{3}}.
\end{equation}
For small $\chi$, Lemma~\ref{rec} gives $\theta\ge\frac{\bt}{2}$ on
$[T_h,T]$ whenever $T\ge T_h$.

By \eqref{kinetic} and \eqref{press},
\begin{equation}\label{recovery-kinetic}
 \sup_{[0,\min\{T,T_h\}]}K+\int_0^{\min\{T,T_h\}}\|\nabla u\|_2^2\dt
 \le C(K_0+dET_h).
\end{equation}
Then \eqref{comm}, \eqref{Th} and \eqref{recovery-kinetic} give
\begin{align*}
\left(\int_0^{\min\{T,T_h\}}\|\J\|_\infty\dt\right)^2
 \le &C(K_0+dET_h)\bigl(1+E+T_h(dE)^{\frac{1}{3}}\bigr)\\
\le &C\left[K_0 E(\frac{d}{\eps})^{\frac{1}{3}}
             +(\frac{d^2E^4}{\eps})^{\frac{2}{3}}\right]\le C\chi^{\frac{2}{3}}.
\end{align*}
By \eqref{eq:Psi}, $\|\Psi\|_\infty$ is bounded by
$C(K_0+dE)^{\frac{1}{4}}$ on $[0,\tau]$ and by $C(ES)^{\frac{1}{4}}$ on
$[\tau,T]$. Also $\pp T_h\le CdT_h\le C\chi^{\frac{2}{3}}$, since
$dT_h=L(\frac{d^2E^4}{\eps})^{\frac{2}{3}}(\frac{\eps}{d})^{\frac{1}{3}}E^{-2}$. Thus
\begin{equation}\label{late-potential}
 2\sup_{[0,T]}\|\Psi\|_\infty
 +\int_0^{\min\{T,T_h\}}\|\J\|_\infty\dt+\pp T_h\le C\chi^{\frac{1}{6}}.
\end{equation}
In particular, for small $\chi$,
\begin{equation*}
 \sup_{[0,\min\{T,T_h\}]}\|\rho\|_\infty\le \frac{5}{4}\br.
\end{equation*}

If $T>T_h$, then $\theta\ge\frac{\bt}{2}$ on $[T_h,T]$.
For $T_h\le s\le t\le T$, write $\ell=t-s$.
Since $T_h\ge\tau$, \eqref{comm} and \eqref{late-bootstrap} yield
\[
 \int_s^t\|\J(r)\|_\infty\,\mathrm dr
 \le C\sqrt S\bigl[(\sqrt S+\sqrt E)\sqrt\ell
                  +({d} E)^{\frac{1}{6}}\ell\bigr]
 \le C\chi^{\frac{1}{3}}(1+\ell).
\]
Taking $\sigma=C\chi^{\frac{1}{3}}$, we have $\sigma\le p_c$ and
\eqref{two-intervals} for sufficiently small $\chi$. Hence
\begin{equation}\label{late-density-improve}
 \sup_{[0,T]}\|\rho\|_\infty\le\frac{3}{2}\br .
\end{equation}
Together with \eqref{late-A-improve}, \eqref{late-B-improve} and \eqref{late-density-improve},
this strictly improves \eqref{late-bootstrap}. Continuity and
the initial estimates now give, for some fixed $c_L>0$,
\begin{equation}\label{large-final}
 \sup_{[0,T]}\|\rho\|_\infty\le\frac{3}{2}\br,\quad
 A_1(0,T)\le C,\quad \Bcal(T)\le CE
 \qquad (T<T^*,\ \chi\le c_L).
\end{equation}

\subsection{Small initial relative energy}

For $0<E_0\le E_s<1$, we have $d=\eps$ by \eqref{small}.
To obtain the dependence on $E_0$ in \eqref{finalB}, we take
$T_0=\sqrt{E_0}$.

\subsubsection{Short-time estimates}

For $0<T\le T_0$ with $T<T^*$ assume
\begin{equation}\label{small-bootstrap}
 \sup_{[0,T]}\|\rho\|_\infty\le2\br,\qquad
 A_1(0,T)\le M,\qquad \Bcal(T)\le1 .
\end{equation}
By \eqref{kinetic} and \eqref{press},
\begin{equation}\label{small-kinetic}
 \sup_{[0,T]}K+\int_0^T\|\nabla u\|_2^2\dt
 \le C\bigl(E_0+\eps T\Bcal(T)\bigr).
\end{equation}
Since $\eps \mathcal E_p\le1$ and $\displaystyle \int_0^T\|\nabla u\|_2^2\dt\le1$,
the Cauchy--Schwarz argument leading to \eqref{earlyR} gives
\[
 \Ical([0,T])\le C_M
 \left(\int_0^T\|\nabla u\|_2^2\dt\right)^{\frac{1}{2}}.
\]
Inserting this into \eqref{int-B} and using \eqref{small-kinetic}
and Young's inequality, we obtain
\begin{equation}\label{small-B}
 \Bcal(T)\le C_M\bigl(\sqrt{E_0}+\sqrt{\eps T\Bcal(T)}\bigr)
 \le\frac{1}{2}\Bcal(T)+C_M\sqrt{E_0}.
\end{equation}
It follows that $\Bcal(T)\le C_M\sqrt{E_0}$ and
\begin{equation}\label{small-D}
 \sup_{[0,T]}K+\int_0^T\|\nabla u\|_2^2\dt\le C_M E_0 .
\end{equation}
Thus \eqref{int-A} gives $A_1(0,T)\le C_0(1+M_0)+C_M\sqrt{E_0}$.
Moreover, by \eqref{eq:Psi}, \eqref{comm} and \eqref{small-D},
\[
 \sup_{[0,T]}\|\Psi\|_\infty\le C_ME_0^{\frac{1}{4}},\qquad
 \int_0^T\|\J\|_\infty\dt+\pp T\le C_M\sqrt{E_0}.
\]
Fixing $M\ge4C_0(1+M_0)$ and then decreasing $E_s$, we improve
the three bounds in \eqref{small-bootstrap} to $\frac{5\br}{4}$, $\frac{M}{2}$
and $\frac{1}{2}$, respectively, by \eqref{density-before} and the
preceding estimates. Continuity and \eqref{eq:continuation}
give $T^*>T_0$ as before.

Averaging \eqref{small-D} over $[\frac{T_0}{4},\frac{T_0}{2}]$ gives a time
$\tau$ in this interval with
$\|\nabla u(\tau)\|_2^2\le C_M\frac{E_0}{T_0}=C_M\sqrt{E_0}$.
Consequently, by \eqref{V-compare}, \eqref{press}
and \eqref{small-B},
\begin{equation}\label{smallrestart}
 \pnorm{\nabla u(\tau)}2^2+\mathcal E_p(\tau)+V(\tau)
 \le C_M\sqrt{E_0}.
\end{equation}

\subsubsection{Dissipation of the combined energy}

Unlike in the preceding subsection, both $\mathcal E_p(\tau)$ and $V(\tau)$
are now small. Set $Y=\mathcal E_p+\alpha V$ with $\alpha>0$ fixed so small
that the term $C\alpha\eps^2\|\nabla\theta\|_2^2$ in
$\alpha$ times \eqref{Vdiff} is absorbed by \eqref{Bdiff}.
Under the bound $\rho\le2\br$, we obtain
\begin{equation}\label{Y-ineq}
\begin{aligned}
 &Y'+c_\alpha\bigl(
 \pnorm{\nabla u}2^2+\pnorm{\nabla\theta}2^2
 +\pnorm{\sqrt\rho\,\dot u}2^2\bigr)
 \le C_\alpha\pnorm{\nabla u}2^2
 \bigl(\pnorm{\nabla u}3^2+\pnorm\Pi3^2
       +\|\sqrt{\rho}(\theta-\bt)\|_2^2\pnorm{\nabla u}2^2\bigr).
\end{aligned}
\end{equation}
By \eqref{V-compare} and \eqref{press}, we get
\(\displaystyle
 \pnorm{\nabla u}2^2+\mathcal E_p+\|\sqrt{\rho}(\theta-\bt)\|_2^2\le C_\alpha Y.
\)
Thus, whenever $Y\le1$, it follows from \eqref{interp}
and Young's inequality that
\begin{align*}
 &\pnorm{\nabla u}2^2
 \bigl(\pnorm{\nabla u}3^2+\pnorm\Pi3^2
       +\|\sqrt{\rho}(\theta-\bt)\|_2^2\pnorm{\nabla u}2^2\bigr)
 \le C_\alpha\pnorm{\nabla u}2^2
 \left[
 Y^{\frac{1}{2}}\bigl(\pnorm{\sqrt\rho\,\dot u}2
              +\pnorm{\nabla\theta}2\bigr)
 +Y^{\frac{2}{3}}+Y^2\right]\\
 &\le C_\alpha Y^{\frac{2}{3}}
 \bigl(\pnorm{\nabla u}2^2+\pnorm{\nabla\theta}2^2
       +\pnorm{\sqrt\rho\,\dot u}2^2\bigr).
\end{align*}
Hence, there exists a fixed $y_*\in(0,1)$ such that,
as long as $Y\le y_*$ and $0\le\rho\le2\br$,
\begin{equation}\label{diss}
 Y'+c\bigl(\pnorm{\nabla u}2^2
 +\pnorm{\nabla\theta}2^2
 +\pnorm{\sqrt\rho\,\dot u}2^2\bigr)\le0.
\end{equation}

By \eqref{smallrestart}, we may choose $E_s$ sufficiently
small so that $Y(\tau)\le \frac{y_*}{2}$.
Let $\tau\le T<T^*$ and suppose that
\begin{equation}\label{small-late-bootstrap}
 \sup_{0\le t\le T}\pnorm{\rho(t)}\infty\le2\br,\qquad
 \sup_{\tau\le t\le T}Y(t)\le y_*.
\end{equation}
Integrating \eqref{diss} yields
\[
 \sup_{[\tau,T]}Y\le Y(\tau)\le \frac{y_*}{2},\qquad
 \int_\tau^T\bigl(\|\nabla u\|_2^2+\|\nabla\theta\|_2^2+
 \|\sqrt\rho\,\dot u\|_2^2\bigr)\dt\le C\sqrt{E_0}.
\]
Together with the initial estimates this gives
\begin{equation}\label{small-global-cond}
 \Bcal(T)\le C\sqrt{E_0},\qquad
 A_1(0,T)\le C.
\end{equation}

\subsubsection{Closure of the density estimate}

By \eqref{press} and \eqref{small-global-cond}, \eqref{windows}
holds with $\eta=C\eps\sqrt{E_0}$ and a fixed $C_0$.
Decreasing $E_s$ if necessary, we have
$\eta\le C\sqrt{E_s}\le \eta_*$, where $\eta_*$ is given by
Lemma~\ref{rec}.
We can thus take
\[
 T_h=L\eps^{-\frac{1}{3}}E_0^{\frac{1}{3}},\qquad
 T_h(\eps\sqrt{E_0})^{\frac{1}{3}}=L\sqrt{E_0}
\]
with $L\ge1$ sufficiently large. On $[0,\tau]$ use \eqref{small-D} and
$A_1(0,\tau)\le M$ and on $[\tau,T]$ use
$K+\|\nabla u\|_2^2\le C_\alpha Y\le C\sqrt{E_0}$.
In either interval $K\|\nabla u\|_2^2\le CE_0$, so \eqref{eq:Psi} gives
\begin{equation*}
 \sup_{[0,T]}\|\Psi\|_\infty\le CE_0^{\frac{1}{4}}.
\end{equation*}
By \eqref{comm} and \eqref{small-global-cond}, for $0\le s\le t\le T$, one has
\begin{equation}\label{small-comm}
 \int_s^t\|\J(r)\|_\infty\,\mathrm dr
 \le CE_0^{\frac{1}{4}}\bigl[1+(\eps\sqrt{E_0})^{\frac{1}{6}}\sqrt{t-s}\bigr].
\end{equation}
In particular, the integral up to $\min\{T,T_h\}$ is at most
$CE_0^{\frac{1}{4}}$, and $\pp T_h\le C(\frac{\rr}{\eps})(\eps\sqrt{E_0})^{\frac{2}{3}}
\le CE_0^{\frac{1}{3}}$. If $T>T_h$, Lemma~\ref{rec} gives
$\theta\ge\frac{\bt}{2}$ on $[T_h,T]$, and \eqref{small-comm} gives
\eqref{comm-budget} with $\sigma=CE_0^{\frac{1}{4}}$. For sufficiently
small $E_s$ we have $\sigma\le p_c$ and \eqref{two-intervals}.
Hence $\rho\le\frac{3\br}{2}$, and both bounds in
\eqref{small-late-bootstrap} are strictly improved.
By continuity, for every $T<T^*$ and $0<E_0\le E_s$,
\begin{equation}\label{small-final}
 \sup_{0\le t\le T}\pnorm{\rho(t)}\infty
 \le\frac{3}{2}\br,\qquad
 \Bcal(T)\le C\sqrt{E_0},\qquad
 A_1(0,T)\le C.
\end{equation}

\begin{proof}[Proof of Proposition~\ref{pos-final}]
If $E_0=0$, then \eqref{eq:E0} implies that
$(\rho_0,u_0,\theta_0)=(\rr,0,\bt)$, and the conclusion
follows from the stationary solution.
We thus assume that $E_0>0$.

Let $c_L>0$ and $E_s\in(0,1)$ be the constants obtained
in \eqref{large-final} and \eqref{small-final}, respectively, and choose
$c_*\le E_sc_L$. If $E_0\ge1$, take $E=E_0$. By the definition
of $d$, either alternative in \eqref{hyp:positive} gives $\chi\le c_*$.
If $E_s\le E_0<1$, take $E=1$. Only \eqref{small} applies,
so $d=\eps$ and
\[
 \chi=K_0+\eps\le E_s^{-1}(K_0+\eps E_0)\le c_L.
\]
In either case \eqref{large-final} yields $\Bcal(T)\le CE_s^{-1}E_0$.
For $0<E_0<E_s$, the result follows from \eqref{small-final}.\qedhere
\end{proof}
\section{Global existence and uniqueness}\label{sec:main-proof}

\begin{proof}[Proof of Theorem~\ref{th:global}]

      If $E_0=0$, the initial data coincide with the
equilibrium state in the positive far-field case.
In the vacuum far-field case, $E_0=0$ implies
$\sqrt{\rho_0}u_0=\sqrt{\rho_0}\theta_0=0$ and $P_0=0$.
Testing the two compatibility relations \eqref{eq:compatibility}
successively by $u_0$ and $\theta_0$, and using \eqref{eq:korn-whole},
we obtain $u_0=\theta_0=0$.
In either case, the stationary solution is global
and unique by Lemma~\ref{lem:local}.

For $E_0>0$, start with the maximal solution of Lemma~\ref{lem:local}.
We apply Proposition~\ref{vac-final} under \eqref{hyp:vacuum}
and Proposition~\ref{pos-final} under \eqref{hyp:positive}.
In both cases,
\[
 \sup_{t<T^*}\|\rho(t)\|_\infty\le\frac{3}{2}\br,\qquad
 \sup_{T<T^*}A_1(0,T)\le C .
\]
If $T^*<\infty$, Sobolev's inequality gives
\[
 \int_0^{T^*}\|u\|_6^4\dt
 \le CT^*\sup_{t<T^*}\|\nabla u(t)\|_2^4<\infty,
\]
contrary to \eqref{eq:continuation}. This proves global existence.
Uniqueness, nonnegativity and \eqref{eq:strongclass} follow from
Lemma~\ref{lem:local} on each finite interval. Letting $T\to\infty$
yields \eqref{finalA} and, at a positive far-field state, \eqref{finalB}.
\end{proof}

\begin{proof}[Proof of Corollary~\ref{cor:explicit-large-energy}]
For vacuum at infinity, $1+A_2(0)\le (1+\frac{\bar\theta}{2})E_0$ since
$E_0\ge1$. Hence
\[
 K_0(1+A_2(0))+\eps E_0^2(1+A_2(0))^2
 \le (1+\frac{\bar\theta}{2})^2(K_0E_0+\eps E_0^4).
\]
Thus \eqref{eq:explicit-large-energy} implies \eqref{hyp:vacuum} if
$c_0=\frac{c_*}{(1+\frac{\bar\theta}{2})^2}$. For the positive far-field
states in the corollary, the same choice gives \eqref{small},
hence \eqref{hyp:positive}. The conclusion follows from
Theorem~\ref{th:global}.
\end{proof}

\section{Large-time behavior}\label{sec:decay}
\subsection{Decay without a mass assumption for vacuum at infinity}
\begin{proof}[Proof of Theorem~\ref{th:vacuum} without a mass assumption]
We may assume $E_0>0$. Letting $T\to\infty$ in
Proposition~\ref{vac-final} and using \eqref{eq:Bdef} and
\eqref{eq:V-grad-comparison}, we obtain
\begin{equation}\label{eq:vac-integrals}
\begin{aligned}
 &\int_0^\infty(V+\|\sqrt{\rho}\theta\|_2^2+\|\nabla u\|_2^2)\dt\le\frac{C}{1+A_2(0)},
 \qquad \int_0^\infty\|\nabla\theta\|_2^2\dt\le C(1+A_2(0)),\\
 &\sup_{t\ge0}\|\sqrt{\rho(t)}\theta(t)\|_2^2\le C\eps(E_0+\sqrt\delta),\qquad
 \int_0^\infty\bigl(\|\nabla u\|_2^4+
        \|\sqrt{\rho}\theta\|_2\|\nabla\theta\|_2\bigr)\dt\le C .
\end{aligned}
\end{equation}
The last bound follows from \eqref{finalA} and the
Cauchy--Schwarz inequality.
Let $b_0>0$ be a sufficiently large constant, fixed for the rest of this section.
By \eqref{eq:V-grad-comparison},
\[
 \|\nabla u\|_2^2+\|\sqrt\rho\,\theta\|_2^2
 \leq C\left(V+\frac{b_0R}{2\eps}\|\sqrt\rho\,\theta\|_2^2\right).
\]
From \eqref{eq:gradL6}, interpolation and Young's inequality,
for any $a>0$, one has
\[
\begin{aligned}
\|\nabla u\|_2^2\|\nabla u\|_3^2
 \leq &C\|\nabla u\|_2^3
       (\|\sqrt\rho\,\dot u\|_2+\|\nabla\theta\|_2)\\
\leq &a(\|\sqrt\rho\,\dot u\|_2^2+\|\nabla\theta\|_2^2)
 +C_a\|\nabla u\|_2^4
       \left(V+\frac{b_0R}{2\eps}\|\sqrt\rho\,\theta\|_2^2\right),\\
\|\sqrt\rho\,\theta\|_2\|\nabla u\|_2^2\|\nabla\theta\|_2
 \leq &a\|\nabla\theta\|_2^2+
 C_a\|\nabla u\|_2^4
       \left(V+\frac{b_0R}{2\eps}\|\sqrt\rho\,\theta\|_2^2\right),\\
(\eps E_0\|\sqrt\rho\,\theta\|_2^2)^{\frac{2}{3}}
          \|\sqrt\rho\,\dot u\|_2^2
 \leq &a\|\sqrt\rho\,\dot u\|_2^2+
 C_a\eps^2 E_0\|\sqrt\rho\,\dot u\|_2^2
       \left(V+\frac{b_0R}{2\eps}\|\sqrt\rho\,\theta\|_2^2\right).
\end{aligned}
\]
The last estimate follows from $x^{\frac{2}{3}}\leq a+C_ax$ for
$x\geq0$. Adding $b_0$ times \eqref{eq:thermal} to
\eqref{eq:Vestimate}, first choosing $b_0$ to absorb
$C\eps^2\|\nabla\theta\|_2^2$ and then choosing $a$ small
enough, we obtain
\begin{equation}\label{eq:asymptotic-coupled}
\begin{aligned}
 &\frac{\mathrm d}{\mathrm dt}\left(V+\frac{b_0R}{2\eps}
       \|\sqrt\rho\,\theta\|_2^2\right)
       +c(\|\sqrt\rho\,\dot u\|_2^2+\|\nabla\theta\|_2^2)
\leq C(\|\nabla u\|_2^4+
       \eps^2 E_0\|\sqrt\rho\,\dot u\|_2^2)
       \left(V+\frac{b_0R}{2\eps}\|\sqrt\rho\,\theta\|_2^2\right).
\end{aligned}
\end{equation}

By \eqref{finalA}, \eqref{eq:vac-integrals} and $\eps E_0^2\le c_*$,
\begin{equation}\label{eq:asymptotic-coefficient}
 \int_0^\infty\left(\|\nabla u\|_2^4+
 \eps^2 E_0\|\sqrt\rho\,\dot u\|_2^2+\eps V+\|\sqrt{\rho}\theta\|_2^2\right)\dt\le C .
\end{equation}
By Lemma~\ref{lem:time-continuity} and the thermal identity
in Appendix~\ref{app:analytic-details}, the energy in
\eqref{eq:asymptotic-coupled} is locally absolutely continuous.
For $0\le r\le t$, Gronwall's inequality and
\eqref{eq:asymptotic-coefficient} yield
\[
 \eps V(t)+\|\sqrt\rho\,\theta(t)\|_2^2
 \leq C(\eps V(r)+\|\sqrt\rho\,\theta(r)\|_2^2).
\]
Averaging over $[\frac{t}{2},t]$ and using
\eqref{eq:asymptotic-coefficient}, we obtain
$\eps V(t)+\|\sqrt{\rho(t)}\theta(t)\|_2^2\le C(1+t)^{-1}$ for $t\ge1$.
Multiplying \eqref{eq:asymptotic-coupled} by $\eps$ and integrating
from $t$ to infinity then gives
\[
 \eps\int_t^\infty(\|\sqrt\rho\,\dot u\|_2^2+
 \|\nabla\theta\|_2^2)\ds\le C(1+t)^{-1}.
\]
Consequently, for $r\ge1$, \eqref{eq:vac-integrals} yields
\begin{align*}
 &\int_r^\infty\bigl(\|\sqrt{\rho}\theta\|_2^3\|\nabla\theta\|_2
             +\eps^2\|\nabla\theta\|_2^2\bigr)\ds\\
\le&\sup_{s\ge r}\|\sqrt{\rho(s)}\theta(s)\|_2^2\int_r^\infty \|\sqrt{\rho}\theta\|_2\|\nabla\theta\|_2\ds
      +\eps^2\int_r^\infty\|\nabla\theta\|_2^2\ds
 \le C(1+r)^{-1}.
\end{align*}
For $t\ge2$, choose $r\in[\frac{t}{2},t]$ such that
$V(r)\le 2t^{-1}\int_{\frac{t}{2}}^t V(s)\ds\le \frac{C}{t}$.
By \eqref{eq:massfree-V}, \eqref{eq:vac-integrals} and
Gronwall's inequality,
\[
 \sup_{s\ge t}V(s)+\int_t^\infty\|\sqrt\rho\,\dot u\|_2^2\ds
 \le C(1+t)^{-1}.
\]
For $1\le t\le2$ this follows from \eqref{finalA},
\eqref{eq:V-grad-comparison} and the bound for $\|\sqrt{\rho}\theta\|_2^2$.
Using \eqref{eq:potential-bounds}, \eqref{eq:V-grad-comparison} and
Sobolev's inequality, we obtain
\eqref{eq:large-time-decay}--\eqref{eq:large-time-thermal}.\qedhere
\end{proof}
\subsection{Exponential decay for vacuum at infinity}\label{sec:large-time}
For $E_0>0$, estimates \eqref{eq:Psi}, \eqref{eq:comm-interval},
\eqref{eq:vac-bounds} and \eqref{eq:vac-integrals} give
\[
 \sup_{t\ge0}\|\Psi(t)\|_\infty+
 \int_0^\infty\|\J\|_\infty\dt\le C .
\]
By Lemmas~\ref{lem:flow} and~\ref{lem:log}, $D_t\Psi=F+\J$ and
$\rho_X J_X=\rho_0$. Thus, for a.e.\ $x$ and $0\le s\le t$,
\[
 \left|\int_s^t F_X(r)\dd r\right|\le C,
 \qquad
 \nu\frac{\mathrm d}{\mathrm dt}J_X=F_XJ_X+R\rho_0(x)\theta_X
 \quad\text{for a.e. }t.
\]
Integrating the second identity and using $\theta\ge0$, we obtain
\begin{equation}\label{eq:jac-vac-weak}
 c\le J_X(t;x)\le C\left(1+\rho_0(x)\int_0^t\theta_X(s)\ds\right).
\end{equation}

Next, for $g\ge0$ in $L^{\frac{3}{2},\infty}$ and $f\in D_0^1$, we find
\begin{equation}\label{eq:vac-coercive}
 \int g|f|^2\dx\le C\|g\|_{\frac{3}{2},\infty}\|\nabla f\|_2^2 .
\end{equation}
Indeed, put $\Omega_j=\{|f|>2^j\}$ for $j\in\mathbb Z$.
Applying the Sobolev inequality to
$\min\{(|f|-2^{j-1})_+,2^{j-1}\}$ gives
\[
 2^{2j}|\Omega_j|^{\frac{1}{3}}\le C\int_{\Omega_{j-1}\setminus \Omega_j}|\nabla f|^2\dx .
\]
Summing over $j$ yields \eqref{eq:vac-coercive}, since
\[
 \int g|f|^2\dx
 \le 4\sum_j 2^{2j}\int_{\Omega_j}g\dx
 \le 4\|g\|_{\frac{3}{2},\infty}\sum_j 2^{2j}|\Omega_j|^{\frac{1}{3}}.
\]

\begin{proof}[Proof of Theorem~\ref{th:vacuum} for $\rho_0\in L^{\frac{3}{2},\infty}$]
We may suppose $E_0>0$. For every measurable set $A$ of finite
measure, \eqref{eq:flow} and \eqref{eq:jac-vac-weak} imply
\[
 \int_A\rho(t)\dx=\int_{X(t;\cdot)^{-1}(A)}\rho_0\dx
 \le\|\rho_0\|_{\frac{3}{2},\infty}|X(t;\cdot)^{-1}(A)|^{\frac{1}{3}}
 \le C\|\rho_0\|_{\frac{3}{2},\infty}|A|^{\frac{1}{3}}.
\]
Thus $\|\rho(t)\|_{\frac{3}{2},\infty}\le C\|\rho_0\|_{\frac{3}{2},\infty}$.
Taking $g=\rho(t)$ and $f=u$ in \eqref{eq:vac-coercive}
gives \eqref{eq:finite-uniform} by \eqref{eq:large-time-decay}.
For $\varphi\in C_c^\infty(\R^3;\R^3)$, we also have
\[
 \left|\int\rho\dot u\cdot\varphi\dx\right|
 \le\|\sqrt\rho\,\dot u\|_2\|\sqrt\rho\,\varphi\|_2
 \le C\|\rho_0\|_{\frac{3}{2},\infty}^{\frac{1}{2}}
          \|\sqrt\rho\,\dot u\|_2\|\nabla\varphi\|_2 .
\]
It follows from \eqref{eq:flux-vorticity-elliptic} and
Plancherel's identity that
\[
 \|F\|_2+\|\omega\|_2\le C\|\rho\dot u\|_{\dot H^{-1}}
 \le C\|\rho_0\|_{\frac{3}{2},\infty}^{\frac{1}{2}}\|\sqrt\rho\,\dot u\|_2 .
\]
Hence $V\le C\|\sqrt\rho\,\dot u\|_2^2$ and
$\|\sqrt{\rho}\theta\|_2^2\le C\|\nabla\theta\|_2^2$, where $C$ may also depend on
$\|\rho_0\|_{\frac{3}{2},\infty}$.

Integrating \eqref{eq:kinetic} up to time one and using
\eqref{eq:vac-integrals}, we have
\[
 \int_0^1 V\dt\le C\left(K_0+\int_0^1\|\sqrt{\rho}\theta\|_2^2\dt\right)
 \le C(\delta+\eps\sqrt\delta).
\]
Choose $\tau\in[\frac{1}{4},\frac{1}{2}]$ such that
$V(\tau)\le C(\delta+\eps\sqrt\delta)$. Since
$\delta\le2E_0$, the energy in \eqref{eq:asymptotic-coupled}
at $\tau$ is bounded by $C(E_0+\sqrt\delta)$. Gronwall's
inequality and \eqref{eq:asymptotic-coefficient} therefore give
\[
 V(t)+\frac{b_0R}{2\eps}\|\sqrt{\rho(t)}\theta(t)\|_2^2
 \le C(E_0+\sqrt\delta)e^{-\eta_1\eps(t-\tau)},\qquad t\ge\tau,
\]
for some $\eta_1>0$. This proves \eqref{eq:finite-thermal}.
Integrating \eqref{eq:asymptotic-coupled} from $r\ge\tau$
to infinity gives
\[
 \int_r^\infty(\|\sqrt\rho\,\dot u\|_2^2+
 \|\nabla\theta\|_2^2)\ds
 \le C(E_0+\sqrt\delta)e^{-\eta_1\eps(r-\tau)}.
\]
As in the preceding proof, \eqref{eq:vac-integrals} now yields
\[
 \int_r^\infty (\|\sqrt{\rho}\theta\|_2^3\|\nabla\theta\|_2+
       \eps^2\|\nabla\theta\|_2^2)\ds
 \le C\eps(E_0+\sqrt\delta)e^{-\eta_1\eps(r-\tau)}.
\]
By \eqref{eq:massfree-V} and $V\le C\|\sqrt\rho\,\dot u\|_2^2$,
the differential inequality for $V$ has a damping term $aV$
with $a>0$. The time integral of the coefficient of $V$ on the
right is uniformly bounded by \eqref{eq:vac-integrals}.
The integrating factor therefore gives
\[
 V(t)\le CV(\tau)e^{-a(t-\tau)}+
 C\int_\tau^t e^{-a(t-s)}
 \bigl(\|\sqrt{\rho}\theta\|_2^3\|\nabla\theta\|_2+\eps^2\|\nabla\theta\|_2^2\bigr)(s)\ds .
\]
Splitting the integral at $\frac{t+\tau}{2}$ and applying the preceding
tail estimate with $r=\tau$ and $r=\frac{t+\tau}{2}$, respectively,
we obtain, for $t\ge1$,
\[
 V(t)\le C\delta e^{-\eta t}
       +C\eps(E_0+\sqrt\delta)e^{-\eta\eps t}
\]
with $0<\eta\le\frac{1}{2}\min\{a,\eta_1\}$. This gives
\eqref{eq:finite-velocity} by \eqref{eq:V-grad-comparison},
\eqref{eq:vac-coercive} and Sobolev's inequality.

Finally, for finite mass $\mathfrak m$ as in Lemma~\ref{lem:flow},
$\|\rho_0\|_{\frac{3}{2},\infty}\le\|\rho_0\|_{\frac{3}{2}}\le\br^{\frac{1}{3}}{\mathfrak m}^{\frac{2}{3}}$ and
$\|P(t)\|_1\le R{\mathfrak m}^{\frac{1}{2}}\|\sqrt{\rho(t)}\theta(t)\|_2$ by Lemma~\ref{lem:flow}.
The assertion follows from \eqref{eq:large-time-decay}
and \eqref{eq:finite-thermal}.
\end{proof}

\begin{remark}[The pressure for infinite initial mass]\label{rem:infinite-pressure}
Take $u_0=0$ and
\[
 \rho_0(x)=\frac{\br}{(1+|x|^2)[\log(e+|x|^2)]^\alpha},
 \qquad \frac{2}{3}<\alpha\le1,\qquad
 \theta_0=\frac{\eps\psi}{R\int\rho_0\psi},
\]
where $0\le\psi\in C_c^\infty(B_1)$ is nonzero. Then
$\rho_0\in L^{\frac{3}{2}}\setminus L^1$, $E_0=1$, and
\eqref{eq:data}--\eqref{eq:compatibility} hold for small $\eps$.
Corollary~\ref{cor:explicit-large-energy} applies. For these data,
\[
 \mathcal E_v(t)=E_0\quad(t\ge0),\qquad
 \lim_{t\to\infty}\|P(t)\|_1=\eps E_0 .
\]
Fix $t>0$. On $[0,t]$, both $|X(s;x)-x|$ and $J_X(s;x)$ are
bounded by Lemma~\ref{lem:flow}. Hence \eqref{eq:flow} gives
$\rho(s,x)\ge c_t |x|^{-2}(\log|x|)^{-\alpha}$ for a.e.\
$(s,x)$ with $|x|$ sufficiently large.
Let $\overline{\Theta}$ be the spherical mean of $\int_0^t\theta(s)\ds$ as in
Lemma~\ref{lem:total-energy}. By \eqref{eq:energy},
\[
 \int_{L_0}^\infty\frac{\overline{\Theta}(r)}{(\log r)^\alpha}\dd r
 \le C_t\int_0^t\int\rho\theta\dx\ds<\infty .
\]
If $\mathcal E_v(t)<E_0$, then $\mathcal D(r)\le-c_t<0$ for all large
$r$ in the notation of that lemma with $a=0$. Integrating the
identity for $\overline{\Theta}'$ over $[L,2L]$ and using the same flux estimate
gives
\[
 4\pi\kappa(\overline{\Theta}(2L)-\overline{\Theta}(L))\le-\frac{c_t}{2L}+o(L^{-1}).
\]
Since $\overline{\Theta}(2L)\ge0$, we have $\overline{\Theta}(L)\ge \frac{c}{L}$ for all large $L$,
contrary to the preceding integral bound for $\alpha\le1$.
Thus $\mathcal E_v(t)=E_0$. By \eqref{eq:finite-velocity},
$K(t)\to0$, which gives the asserted limit.
\end{remark}

\begin{Proposition}[Sharpness of the integrability exponent]\label{prop:sharp-vacuum}
There are initial data satisfying the hypotheses of
Theorem~\ref{th:global} with \eqref{hyp:vacuum} and
$\rho_0\in L^p(\R^3)$ for every $p>\frac{3}{2}$ such that,
for all sufficiently large $t$,
\begin{equation}\label{eq:subexp-vac}
 \|\sqrt\rho\,\theta(t)\|_2\ge c e^{-C\sqrt t},
 \qquad
 \sup_{t\le s\le t+1}\|\sqrt\rho\,u(s)\|_2\ge c e^{-C\sqrt t}.
\end{equation}
Here the constants may depend on the data and $\eps$.
\end{Proposition}

\begin{proof}
Take
\[
 \rho_0(x)=a\frac{\log^2(e+|x|^2)}{1+|x|^2},
 \qquad u_0=0,\qquad
 \theta_0=\frac{\eps\psi}{R\int\rho_0\psi},
\]
where $a>0$ is chosen so that $\rho_0\le\br$ and
$0\le\psi\in C_c^\infty(B_1)$ is nonzero. Then
$\rho_0\in H^1\cap W^{1,q}$ and $\rho_0\in L^p$ for every $p>\frac{3}{2}$.
Since $\int_{B_L}\rho_0\dx\asymp L\log^2 L$ for $L\ge2$, we have
$\rho_0\notin L^{\frac{3}{2},\infty}$. Both left-hand sides in
\eqref{eq:compatibility} are supported in $B_1$, where $\rho_0$
is bounded below by a positive constant. We have $K_0=0$, $E_0=1$
and $A_2(0)=O(\eps)$. For sufficiently small $\eps>0$,
\eqref{hyp:vacuum} holds and Theorem~\ref{th:global} applies.

We first localize the energy in a ball of radius $\exp(A\sqrt t)$.
The constants below are independent of $t$ and the cutoff radius $L$.
By \eqref{finalA}, \eqref{eq:gradL6} and \eqref{eq:vac-integrals},
\[
 \int_0^\infty\|u\|_\infty^2\ds
 \le C\int_0^\infty\|\nabla u\|_2\|\nabla u\|_6\ds<\infty,
 \qquad |X(s;x)-x|\le C\sqrt s.
\]
Moreover, averaging the Gronwall estimate following
\eqref{eq:asymptotic-coefficient} over $[\frac{s}{2},s]$ gives
\begin{equation}\label{eq:sharp-grad-small}
 s\|\nabla u(s)\|_2^2\le C\int_{\frac{s}{2}}^s(V+\|\sqrt{\rho}\theta\|_2^2)\dd r\longrightarrow0
\end{equation}
by \eqref{eq:V-grad-comparison} and \eqref{eq:vac-integrals}.

Take $t\ge1$ and $L\ge C_0\sqrt t$, with $C_0$ sufficiently large.
For $0\le s\le2t$, the preimage of $B_{2L}$ lies in $B_{3L}$.
On $B_{3L}$, one has
\[
 \rho_0^{-1}\le C\frac{L^2}{(\log L)^2},\qquad
 \|\rho_0\mathbf1_{B_{3L}}\|_{\frac{3}{2},\infty}\le C(\log L)^2,
\]
where the second bound follows from $|x|^{-2}\in L^{\frac{3}{2},\infty}$.
By the same change of variables as in the proof of
Theorem~\ref{th:vacuum}, \eqref{eq:jac-vac-weak} yields
$\|\rho(s)\mathbf1_{B_{2L}}\|_{\frac{3}{2},\infty}\le C(\log L)^2$.
Hence by \eqref{eq:vac-coercive}, one has
\begin{equation}\label{eq:sharp-local-kinetic}
 \int_{B_{2L}}\rho|u|^2(s)\dx
 \le C(\log L)^2\|\nabla u(s)\|_2^2.
\end{equation}

For the heat flux we use the upper bound in \eqref{eq:jac-vac-weak}.
Writing $\displaystyle B(x)=\int_0^{2t}\theta_X(r)\dd r$, we have
\[
 \int\rho_0 B\dx\le Ct,\qquad
 \int\rho_0 B^2\dx\le 2t\int_0^{2t}\|\sqrt{\rho(r)}\theta(r)\|_2^2\dd r\le Ct
\]
by \eqref{eq:flow}, \eqref{eq:energy} and \eqref{eq:vac-integrals}.
Consequently,
\begin{equation}\label{eq:sharp-local-heat}
 \begin{aligned}
 &\int_0^{2t}\!\int_{B_{2L}}\theta\dx\ds
 \le\int_{B_{3L}}\int_0^{2t}\theta_X(s)J_X(s;x)\ds\dx
 \le C\int_{B_{3L}}(B+\rho_0 B^2)\dx
 \le C t\frac{L^2}{(\log L)^2} .
\end{aligned}
\end{equation}
We will also use the bound
\begin{equation}\label{eq:sharp-inverse}
 \int_{B_{2L}}\frac{\dx}{\rho(s,x)}
 \le\int_{B_{3L}}\frac{J_X(s;x)^2}{\rho_0(x)}\dx
 \le C\int_{B_{3L}}(\rho_0^{-1}+\rho_0 B^2)\dx\le CL^5 .
\end{equation}

Let $0\le\zeta\le1$ be smooth, equal to one on $B_1$ and
supported in $B_2$, and set $\zeta_L(x)=\zeta(\frac{x}{L})$.
Test the local energy balance in the proof of Lemma~\ref{lem:total-energy}
with $\zeta_{\frac{L}{2}}$ and integrate from $0$ to $s\le2t$.
The initial energy is supported in $B_1$. Thus
\begin{align*}
1-\int_{B_L}e_{\mathrm{tot}}(s)\dx
 \le &\frac{C}{L}\int_0^{2t}\!\int
       (e_{\mathrm{tot}}+P)|u|\dx\dd r
  +\frac{C}{L}\int_0^{2t}\!\int_{B_L\setminus B_{\frac{L}{2}}}
      |\nabla u||u|\dx\dd r
  +\frac{C}{L^2}\int_0^{2t}\!\int_{B_L}\theta\dx\dd r\\
\le &C\frac{\sqrt t}{L}
  + C\int_0^\infty\|\nabla u\|_{L^2(\{|x|>\frac{L}{2}\})}\|u\|_6\dd r
  + C\frac{t}{(\log L)^2}.
\end{align*}
Here we used \eqref{eq:energy}, the bound for $\|u\|_{L^2_tL^\infty_x}$
and \eqref{eq:sharp-local-heat}. The middle term tends to zero
as $L\to\infty$ by Sobolev's inequality and \eqref{eq:vac-integrals}.
Given $0<\delta_{\mathrm{loc}}<\frac{1}{4}$, choose $L=\exp(A\sqrt t)$ with $A$ sufficiently
large depending on $\delta_{\mathrm{loc}}$. For all large $t$, uniformly in $t\le s\le2t$,
\[
 \int_{B_L} e_{\mathrm{tot}}(s)\dx\ge1-\delta_{\mathrm{loc}},\qquad
 \int_{\R^3\setminus B_L}e_{\mathrm{tot}}(s)\dx\le \delta_{\mathrm{loc}},\qquad
 \int_{B_{2L}}\rho|u|^2(s)\dx=o(1).
\]
The second bound follows from \eqref{eq:energy}, and the last
from \eqref{eq:sharp-grad-small} and \eqref{eq:sharp-local-kinetic}
with $A$ fixed. In particular,
\[
 \int_{B_L}P(s)\dx\ge\eps(1-2\delta_{\mathrm{loc}}),\qquad
 \int_{\R^3\setminus B_L}P(s)\dx\le\eps \delta_{\mathrm{loc}} .
\]
Cauchy--Schwarz and the uniform upper bound on $\rho$ now give
$\|\sqrt\rho\,\theta(t)\|_2\ge cL^{-\frac{3}{2}}$.

Finally, test the momentum equation with $\varphi_L=x\zeta_L$.
Since $\di\varphi_L=3$ in $B_L$ and
$\|\nabla\varphi_L\|_\infty\le C$, we may fix $\delta_{\mathrm{loc}}$ small enough that
$\int P\di\varphi_L\dx\ge\eps$ throughout $[t,t+1]$ for large $t$.
The convective term is $o(1)$ by the local kinetic energy bound.
Integrating by parts twice in the viscous term yields
\[
 \frac{\mathrm d}{\mathrm ds}\int\rho u\cdot\varphi_L\dx
 =\int\bigl(\rho u\otimes u:\nabla\varphi_L+
 P\di\varphi_L+u\cdot\mathcal L\varphi_L\bigr)\dx .
\]
By \eqref{eq:sharp-inverse} and
$\|\mathcal L\varphi_L\|_\infty\le \frac{C}{L}$,
\[
 \left|\int u\cdot\mathcal L\varphi_L\dx\right|
 \le CL^{\frac{3}{2}}\|\sqrt\rho\,u\|_2,\qquad
 \left|\int\rho u\cdot\varphi_L\dx\right|
 \le CL^{\frac{5}{2}}\|\sqrt\rho\,u\|_2.
\]
Integration on $[t,t+1]$ therefore gives
$\sup_{t\le s\le t+1}\|\sqrt\rho\,u(s)\|_2\ge c L^{-\frac{5}{2}}$.
Substituting $L=\exp(A\sqrt t)$ proves \eqref{eq:subexp-vac},
which rules out exponential decay of either weighted norm.
\end{proof}

\subsection{Convergence to equilibrium at a positive far-field state}\label{sec:positive-large-time}

\begin{proof}[Proof of Theorem~\ref{th:positive}\textup{(a)}]
{In the remainder of Section~\ref{sec:decay}, the constants,
including those implicit in $\asymp$, may depend on the initial data,
$\eps$ and $\rr$.}
By \eqref{finalA}--\eqref{finalB}, the uniform density bound and
the coercivity of $\mathcal E_p$, we have
\begin{equation}\label{lt:basic}
\begin{aligned}
 &\sup_{t\ge0}\left(\|\rho-\rr\|_{L^2\cap L^\infty}
      +\|\sqrt\rho(\theta-\bt)\|_2\right)
+\int_0^\infty
 \left(\|\nabla u\|_2^2+\|\nabla\theta\|_2^2+
 \|\sqrt\rho\,\dot u\|_2^2\right)\dt<\infty,
\end{aligned}
\end{equation}
and by \eqref{flux-def}--\eqref{eq:flux-vorticity-L6}, we also have
\[
 R\bt(\rho-\rr)
 =\nu\di u-F-R\rho(\theta-\bt),
 \qquad \|F\|_6\le C\|\sqrt\rho\,\dot u\|_2 .
\]
Testing the first identity with $(\rho-\rr)^3$ and using
\eqref{lt:basic}, we obtain
\begin{equation}\label{lt:density}
 \|\rho-\rr\|_4^4+\|\rho-\rr\|_6^6
 \le C\left(\|\nabla u\|_2^2+\|\nabla\theta\|_2^2+
                 \|\sqrt\rho\,\dot u\|_2^2\right).
\end{equation}
With $a$ as in \eqref{eq:conservative-U}, \eqref{lt:basic} gives
\[
 \|a^3\|_2\le\|a\|_\infty\|a\|_4^2,\qquad
 \|a^3\|_{\frac{6}{5}}\le\|a\|_3\|a\|_4^2\le C\|a\|_4^2 .
\]
Since $\|\rho(\theta-\bt)\|_6\le C\|\nabla\theta\|_2$,
H\"older's inequality yields
\[
 R\bt\|a\|_4^4
 \le C\bigl(\|\nabla u\|_2+\|\sqrt\rho\,\dot u\|_2+
                    \|\nabla\theta\|_2\bigr)\|a\|_4^2 .
\]
Young's inequality and $\|a\|_6^6\le\|a\|_\infty^2\|a\|_4^4$
give \eqref{lt:density}. By \eqref{elliptic}--\eqref{eq:flux-vorticity-L6},
\[
 \|\nabla u\|_6\le C\left(\|\sqrt\rho\,\dot u\|_2+
          \|\nabla\theta\|_2+\|\rho-\rr\|_6\right).
\]
Consequently, on any time interval where
\begin{equation}\label{lt:small}
 \|\nabla u\|_2^2+\|\nabla\theta\|_2^2+
              \|\sqrt\rho\,\dot u\|_2^2\le1,
\end{equation}
interpolation and \eqref{lt:density} yield
\begin{equation}\label{lt:nonlinear}
\begin{aligned}
 &\|\nabla u\|_6^6+\|\nabla u\|_3^3+
 \|\nabla u\|_4^4+\|\nabla u\|_{\frac{18}{5}}^6
 +\|\sqrt\rho\,\theta\nabla u\|_2^2
 \le C\left(\|\nabla u\|_2^2+\|\nabla\theta\|_2^2+
                 \|\sqrt\rho\,\dot u\|_2^2\right).
\end{aligned}
\end{equation}
By the temperature equation and \eqref{lt:nonlinear}, one has
\begin{equation}\label{lt:elliptic}
\begin{aligned}
\|\nabla^2\theta\|_2^2+\|\nabla\theta\|_6^2
 \le &C\left(\|\sqrt\rho\,\dot\theta\|_2^2+
       \|P\di u\|_2^2+\|Q\|_2^2\right)\\
\le &C\left(\|\sqrt\rho\,\dot\theta\|_2^2+
       \|\nabla u\|_2^2+\|\nabla\theta\|_2^2+
       \|\sqrt\rho\,\dot u\|_2^2\right).
\end{aligned}
\end{equation}
By Lemma~\ref{lem:local}, \eqref{eq:strongclass} and
\eqref{low-density}, $u,\theta-\bt\in C([0,T];H^2)$ and
$u_t,\theta_t\in L^2(0,T;H^1)$. In particular,
\[
 \|\nabla(u\cdot\nabla f)\|_2
 \le C\|\nabla u\|_3\|\nabla f\|_6+
 C\|u\|_\infty\|\nabla^2 f\|_2,\qquad f=u,\theta .
\]
Thus $\dot u,\dot\theta\in L^2(0,T;H^1)$.

The material differentiation of the momentum and temperature
equations gives
\[
 \partial_t(\rho z)+\di(\rho uz)\in L^2(0,T;H^{-1}),
 \qquad z\in\{\dot u_1,\dot u_2,\dot u_3,\dot\theta\}.
\]
Indeed, for a vector field $B$ and with repeated indices summed,
\[
 (\partial_t+\di(u\,\cdot))\di B
 =\partial_i\bigl(D_t B_i+(\di u)B_i-B_j\partial_j u_i\bigr).
\]
Apply this identity to each row of $\mathbb S-P\,\mathrm{Id}$ and to
$\kappa\nabla\theta$, using
$D_t\partial_i f=\partial_i\dot f-\partial_i u_j\,\partial_j f$.
The identities hold in distributions by local mollification.
The differentiated viscous and diffusion terms are divergences
of $L^2(0,T;L^2)$ fields since
\(\displaystyle
 \nabla z,\  |\nabla u|^2,\
 |\nabla u||\nabla\theta|\in L^2(0,T;L^2).
\)

For the pressure terms we use
$\dot P+P\di u=R\rho\dot\theta$. On every finite time interval
$P$ is bounded, $\rho\dot\theta\in L^\infty_tL^2_x$ and
$\nabla u\in L^\infty_t(L^2_x\cap L^6_x)$. Thus
\[
 P\nabla u,\quad P\di\dot u,\quad P|\nabla u|^2\in L^2_tL^2_x.
\]
For the remaining terms, H\"older's inequality gives
\[
\begin{aligned}
 &\|\rho\dot\theta\,\di u\|_{\frac{6}{5}}
 \le C\|\rho\dot\theta\|_2\|\nabla u\|_3,\\
 &\||\nabla u||\nabla\dot u|\|_{\frac{6}{5}}
 \le\|\nabla u\|_3\|\nabla\dot u\|_2,\\
 &\||\nabla u|^3\|_{\frac{6}{5}}
 \le\|\nabla u\|_3^2\|\nabla u\|_6 .
\end{aligned}
\]
All three right-hand sides belong to $L^2(0,T)$, and
$L^{\frac{6}{5}}\hookrightarrow H^{-1}$.
By Lemma~\ref{lem:flow}, pullback by $X$ gives
\[
 z\circ X\in L^2(0,T;H^1),\qquad
 (\rho_0(z\circ X))_t\in L^2(0,T;H^{-1}).
\]
In fact, the pullback of the material conservation equation is
obtained by testing with $\varphi\circ X^{-1}$, initially for
$\varphi\in C_c^\infty(\R^3)$, multiplied by a smooth time cutoff.
The transported test has bounded spatial support, belongs to
$L^2(0,T;H^1)$, and its time derivative belongs to
$L^2(0,T;L^2)$ since $u\in L^\infty(0,T;L^\infty)$.
Mollification in space and time justifies this test, using
$\rho z,\rho uz\in L^2(0,T;L^2)$ and
$\partial_t(\rho z)+\di(\rho uz)\in L^2(0,T;H^{-1})$.
The operator norms of composition with $X$ and $X^{-1}$
on $H^1$ are bounded on $[0,T]$, so the pullback identity
extends by density to $\varphi\in H^1$.

Since $\rho_0\in L^\infty$, the kernel
$\{f\in H^1:\sqrt{\rho_0}f=0\}$ is closed in $H^1$.
The quotient space $H^1/\{f:\sqrt{\rho_0}f=0\}$,
equipped with the quotient norm, embeds continuously into
$L^2(\rho_0\dx)$ with dense image, since $C_c^\infty(\R^3)$
is dense in $L^2(\rho_0\dx)$.
For every $f$ in the kernel,
$\displaystyle \int\rho_0(z\circ X)f\dx=0$ for a.e.\ $t$.
Differentiation in distributions and separability of the kernel
show that $(\rho_0(z\circ X))_t$ annihilates the kernel for a.e.\
$t$ and belongs to the $L^2$-in-time dual of the quotient space.
The Hilbert-space chain rule for this quotient space with pivot
$L^2(\rho_0\dx)$ consequently yields
\[
 \frac{1}{2}\frac{\mathrm d}{\mathrm dt}\int\rho_0|z\circ X|^2\dx
 =\langle(\rho_0(z\circ X))_t,z\circ X\rangle ,
 \qquad \sqrt{\rho_0}(z\circ X)\in C([0,T];L^2).
\]
The equations and the $H^2$ continuity give
$\rho\dot u,\rho\dot\theta\in C([0,T];L^2)$, which identify
the weighted traces. Hence $\|\sqrt\rho\,z\|_2^2\in\mathrm{AC}([0,T])$
by \eqref{eq:flow}.

Applying $\partial_t+\di (u\cdot)$
to the momentum equation, testing by $\dot u$,
and using
$\dot P+P\di u=R\rho\dot\theta$,
we obtain, by integration by parts and Young's inequality,
\[
\frac{1}{2}\frac{\mathrm d}{\mathrm dt}\|\sqrt{\rho}\dot u\|_2^2
+c_u\|\nabla\dot u\|_2^2
\le C_0\|\sqrt{\rho}\dot\theta\|_2^2
+C\left(\|P\nabla u\|_2^2+\|\nabla u\|_4^4\right).
\]

Testing the temperature equation by $\dot{\theta}$ and using
\[
\int Q\dot{\theta}\dx
=\frac{\mathrm d}{\mathrm dt}\int(\theta-\bt)Q\dx
-\int(\theta-\bt)(\dot Q+Q\di u)\dx,
\]
we estimate the diffusion error by
$C\|\nabla u\|_3\|\nabla\theta\|_2\|\nabla\theta\|_6$.
The last integral is bounded in absolute value by
\[
 C\|\nabla\theta\|_2
 \left(\|\nabla u\|_3\|\nabla\dot u\|_2+
       \|\nabla u\|_{\frac{18}{5}}^3\right).
\]
The pressure work is bounded by
$C\|\sqrt\rho\,\theta\nabla u\|_2\|\sqrt\rho\,\dot\theta\|_2$.
Applying \eqref{lt:nonlinear}--\eqref{lt:elliptic} and Young's
inequality, we obtain, for any $\eta>0$,
\[
\begin{aligned}
 &\frac{\mathrm d}{\mathrm dt}\left(
\frac{\kappa}{2}\|\nabla\theta\|_2^2
-\int(\theta-\bt)Q\dx
\right)
+\frac{c_v}{2}\|\sqrt{\rho}\dot{\theta}\|_2^2
\le
\eta\|\nabla\dot u\|_2^2
+C_\eta\left(
\|\nabla u\|_2^2
+\|\nabla\theta\|_2^2
+\|\sqrt{\rho}\dot u\|_2^2
\right).
\end{aligned}
\]

For $M>0$ to be fixed, set
\[
 \mathcal E_+=\|\nabla u\|_2^2+\frac{1}{2}\|\sqrt\rho\,\dot u\|_2^2+
 M\left(\frac{\kappa}{2}\|\nabla\theta\|_2^2
             -\int(\theta-\bt)Q\right).
\]
Choose $M$ so that $\frac{Mc_v}{2}>C_0$, and then choose
$\eta>0$ so that $M\eta<\frac{c_u}{2}$. Adding the two
inequalities with weights $1$ and $M$ and using
\[
 (\|\nabla u\|_2^2)'\le
 2\|\nabla u\|_2\|\nabla\dot u\|_2+C\|\nabla u\|_3^3,
\]
we obtain on any interval satisfying \eqref{lt:small}
\begin{equation}\label{lt:energy}
\begin{aligned}
 &\mathcal E_+'+c\left(\|\nabla\dot u\|_2^2+
                  \|\sqrt\rho\,\dot\theta\|_2^2\right)
 \le C\left(\|\nabla u\|_2^2+\|\nabla\theta\|_2^2+
                    \|\sqrt\rho\,\dot u\|_2^2\right).
\end{aligned}
\end{equation}
Moreover, by \eqref{lt:nonlinear},
\[
\begin{aligned}
 &\left|\int(\theta-\bt)Q\right|
 \le C\|\nabla\theta\|_2\|\nabla u\|_2^{\frac{3}{2}}\|\nabla u\|_6^{\frac{1}{2}}
 \le C\left(\|\nabla u\|_2^2+\|\nabla\theta\|_2^2+
              \|\sqrt\rho\,\dot u\|_2^2\right)^{\frac{4}{3}}.
\end{aligned}
\]
Thus, for some $\zeta_0\in(0,1)$,
\begin{equation}\label{lt:equiv}
\begin{aligned}
 &c_1\left(\|\nabla u\|_2^2+\|\nabla\theta\|_2^2+
              \|\sqrt\rho\,\dot u\|_2^2\right)
 \le\mathcal E_+
 \le c_2\left(\|\nabla u\|_2^2+\|\nabla\theta\|_2^2+
              \|\sqrt\rho\,\dot u\|_2^2\right)
\end{aligned}
\end{equation}
whenever the sum in parentheses is at most $\zeta_0$.

By the weighted chain rule above and \eqref{eq:strongclass},
the sum of the three squared norms is continuous.
Given $\zeta\in(0,\zeta_0)$, by \eqref{lt:basic} we can choose $s$ sufficiently
large such that
\[
\begin{aligned}
 &c_2\left(\|\nabla u\|_2^2+\|\nabla\theta\|_2^2+
          \|\sqrt\rho\,\dot u\|_2^2\right)(s)
+C\int_s^\infty\left(\|\nabla u\|_2^2+\|\nabla\theta\|_2^2+
                     \|\sqrt\rho\,\dot u\|_2^2\right)\dt<c_1\zeta.
\end{aligned}
\]
If the sum of the three squared norms first reaches $\zeta$ at $\tau>s$, then
\eqref{lt:energy}--\eqref{lt:equiv} yield
\[
 c_1\zeta\le\mathcal E_+(\tau)
 \le\mathcal E_+(s)+C\int_s^\tau
 \left(\|\nabla u\|_2^2+\|\nabla\theta\|_2^2+
              \|\sqrt\rho\,\dot u\|_2^2\right)\dt<c_1\zeta.
\]
Therefore,
\begin{equation}\label{lt:limit}
 \lim_{t\to\infty}
 \left(\|\nabla u\|_2+\|\nabla\theta\|_2+
                     \|\sqrt\rho\,\dot u\|_2\right)=0.
\end{equation}
Integrating \eqref{lt:energy} at large times and using
\eqref{lt:basic}, \eqref{lt:equiv} and the local regularity above gives
\begin{equation}\label{lt:higher}
 \int_0^\infty\left(\|\nabla\dot u\|_2^2+
                  \|\sqrt\rho\,\dot\theta\|_2^2\right)\dt<\infty.
\end{equation}

Applying $\partial_t+\di (u\cdot)$
to the temperature equation and testing by $\dot\theta$,
we note that the diffusion commutator is in divergence
form and
\[
|\dot Q+Q\di u|
\le C\left(
|\nabla u||\nabla\dot u|+|\nabla u|^3
\right).
\]
For the differentiated pressure work, we use
\[
\begin{aligned}
 &(\partial_t+\di (u\cdot))
(P\di u)
=R\rho\dot\theta\di u
+P\di \dot u
-P\sum_{i,j}\partial_i u_j\partial_j u_i.
\end{aligned}
\]
Writing $P=R\rho\bt
+R\rho(\theta-\bt)$, we have
\[
\begin{aligned}
 &\left|\int P\di \dot u\,\dot\theta\dx\right|
\le C\|\nabla\dot u\|_2
\left(
\|\sqrt{\rho}\dot\theta\|_2
+\|\rho(\theta-\bt)\|_3
\|\nabla\dot\theta\|_2
\right).
\end{aligned}
\]
By \eqref{lt:basic} and \eqref{lt:small},
$\|\rho(\theta-\bt)\|_3^2\le
\|\rho(\theta-\bt)\|_2\|\rho(\theta-\bt)\|_6\le C$.
The diffusion commutator contributes at most
$C\|\nabla u\|_3\|\nabla\theta\|_6\|\nabla\dot\theta\|_2$.
For the two remaining pressure terms we use
\[
\begin{aligned}
 &\int\rho|\dot\theta|^2|\di u|
 \le C\|\sqrt\rho\,\dot\theta\|_2\|\nabla u\|_3\|\nabla\dot\theta\|_2,\\
 &\int P|\nabla u|^2|\dot\theta|
 \le C\|\sqrt\rho\,\theta\nabla u\|_2\|\nabla u\|_3\|\nabla\dot\theta\|_2 .
\end{aligned}
\]
Estimating the heating terms as above by duality with
$\dot\theta\in L^6$ and applying
\eqref{lt:nonlinear}--\eqref{lt:elliptic} and Young's inequality gives
\begin{equation}\label{lt:heat}
\begin{aligned}
 &\frac{\mathrm d}{\mathrm dt}\|\sqrt\rho\,\dot\theta\|_2^2+
 c\|\nabla\dot\theta\|_2^2
 \le C\left(\|\sqrt\rho\,\dot\theta\|_2^2+
 \|\nabla\dot u\|_2^2+\|\nabla u\|_2^2+
 \|\nabla\theta\|_2^2+\|\sqrt\rho\,\dot u\|_2^2\right).
\end{aligned}
\end{equation}
By \eqref{lt:limit}, the smallness condition \eqref{lt:small} used here holds for all sufficiently large times.
The right-hand side belongs to $L^1(T,\infty)$ for large $T$
by \eqref{lt:basic} and \eqref{lt:higher}. Integrating first from
a fixed sufficiently large time gives the gradient dissipation;
integrating from a sequence $s_j\to\infty$ with
$\|\sqrt\rho\,\dot\theta(s_j)\|_2\to0$ gives the weighted limit.
Together with the local regularity, this yields
\[
 \int_0^\infty\|\nabla\dot\theta\|_2^2\dt<\infty,\qquad
 \lim_{t\to\infty}\|\sqrt\rho\,\dot\theta(t)\|_2=0.
\]
This and the preceding dissipation estimates
give \eqref{eq:positive-higher-dissipation}.
Combining \eqref{lt:density}, \eqref{lt:nonlinear},
\eqref{lt:elliptic} with \eqref{lt:limit} and the convergence
$\|\sqrt\rho\dot\theta(t)\|_2\to0$, we obtain
\[
 \lim_{t\to\infty}\left(
 \|\rho-\rr\|_4+\|\nabla u\|_6+
 \|\nabla\theta\|_6+\|\nabla^2\theta\|_2\right)=0.
\]
By interpolation and Sobolev's inequality,
$\|\rho-\rr\|_p\to0$ for $2<p<\infty$,
$\|\nabla u\|_r+\|\nabla\theta\|_r\to0$ for $2\le r\le6$,
and $\|u\|_6+\|\theta-\bt\|_6\to0$.
Moreover,
\[
\begin{aligned}
 &\|u\|_\infty
 \le C\|u\|_6^{\frac{1}{2}}\|\nabla u\|_6^{\frac{1}{2}}\to0,\\
 &\|\theta-\bt\|_\infty
 \le C\|\nabla\theta\|_2^{\frac{1}{2}}\|\nabla^2\theta\|_2^{\frac{1}{2}}\to0.
\end{aligned}
\]
This proves \eqref{eq:positive-higher-limit}.

\smallskip
\noindent\textit{Convergence in $L^2$.}
The uniform $L^2$ bounds for $u$ and $\theta-\bt$ follow from
\eqref{finalA}--\eqref{finalB}, \eqref{low-density} and the gradient
bounds proved above. Moreover, since
$\Pi=R\bt(\rho-\rr)+R\rho(\theta-\bt)$, interpolation gives
\[
 \|\nabla u\|_3+\|\Pi\|_3+\|\nabla u\|_2\longrightarrow0
 \quad\text{as }t\to\infty.
\]

With $\alpha>0$ fixed as in \eqref{Y-ineq},
the uniform density bound, the boundedness of $\|\sqrt{\rho}(\theta-\bt)\|_2^2$
and the above convergence allow us to absorb
the right-hand side of \eqref{Y-ineq} for all
sufficiently large $t$, yielding
\[
 (\mathcal E_p+\alpha V)'
 +c\left(
 \|\nabla u\|_2^2+\|\nabla\theta\|_2^2
 +\|\sqrt{\rho}\dot u\|_2^2
 \right)\leq0.
\]

For the rest of this proof and the proof of part \textup{(b)}, set
\[
 \mathcal H=\mathcal E_p+\alpha V+\beta\mathcal E_+
           +\sigma\|\sqrt\rho\,\dot\theta\|_2^2.
\]
Choosing first $\beta>0$ sufficiently small and then $\sigma>0$
sufficiently small relative to $\beta$, we combine the preceding
inequality with \eqref{lt:energy} and \eqref{lt:heat} to obtain
\begin{equation}\label{eq:positive-decay-energy}
\begin{aligned}
 \mathcal H'+c\bigl(\|\nabla u\|_2^2+\|\nabla\theta\|_2^2+
 \|\sqrt\rho\,\dot u\|_2^2+\|\sqrt\rho\,\dot\theta\|_2^2\bigr)
+c\bigl(\|\nabla\dot u\|_2^2+\|\nabla\dot\theta\|_2^2\bigr)\le0.
\end{aligned}
\end{equation}

By \eqref{V-compare}, \eqref{lt:equiv}, \eqref{press}, and \eqref{low-density}, we have
\begin{equation}\label{eq:positive-decay-coercivity}
 \begin{aligned}
 &\mathcal H\asymp
 \|\rho-\rr\|_2^2+\|u\|_{H^1}^2+\|\theta-\bt\|_{H^1}^2
+\|\sqrt\rho\,\dot u\|_2^2+\|\sqrt\rho\,\dot\theta\|_2^2
\end{aligned}
\end{equation}
for $t\ge T_1$ with $T_1$ sufficiently large.

We now use $U$ from \eqref{eq:conservative-U}.
Since $\rho_0$ and $u_0$ are bounded and
$(\rho_0-\rr,u_0,\theta_0-\bt)\in L^2$, we have $U(0)\in L^2$.
The continuity, momentum and total energy equations, together with
\[
 \Pi=R\bt a+\eps(\mathfrak e-k),\qquad
 \rr u=m-au,\qquad c_v\rr\vartheta=\mathfrak e-k-c_va\vartheta ,
\]
give
\begin{equation}\label{eq:positive-decay-system}
\left\{
\begin{aligned}
 &a_t+\di m=0,\\
 &m_t-\rr^{-1}\mathcal L m+R\bt\nabla a+\eps\nabla \mathfrak e=N_1,\\
 &\partial_t\mathfrak e-\frac{\kappa}{c_v\rr}\Delta \mathfrak e+R\bt\di m=N_2,
\end{aligned}
\right.
\end{equation}
where
\begin{align*}
 &N_1={}-\di(m\otimes u)+\eps\nabla k-\rr^{-1}\mathcal L(au),\\
 &N_2={}-\di((\mathfrak e+\Pi)u)+\di(\mathbb S u)
       +R\bt\di(au)
       -\frac{\kappa}{\rr}\Delta(a\vartheta)
       -\frac{\kappa}{c_v\rr}\Delta k,
\end{align*}
with $\mathbb S$ the viscous stress tensor. Indeed, subtracting
$c_v\bt$ times the continuity equation from the total energy
equation gives
$\partial_t\mathfrak e+\di((\mathfrak e+P)u)=\kappa\Delta\theta+\di(\mathbb S u)$.
In particular, \eqref{eq:positive-decay-system} involves no division
by the density $\rho$.

For the homogeneous Fourier system associated with
\eqref{eq:positive-decay-system}, the quadratic form
\[
 R\bt|\widehat a|^2+|\widehat m|^2+
            \frac{\eps}{R\bt}|\widehat{\mathfrak e}|^2
\]
is nonincreasing. Hence its solution operator is uniformly bounded
in time and frequency. By \eqref{eq:positive-decay-coercivity},
the uniform density bound and the $L^\infty$ bound for $u$,
\[
 \|m\otimes u\|_1+\|k\|_1+\|au\|_1+\|a\vartheta\|_1
 +\|(\mathfrak e+\Pi)u\|_1+\|\mathbb S u\|_1\le C\mathcal H.
\]
The same products are bounded in $L^1$ on $[0,T_1]$ by
\eqref{eq:strongclass} and \eqref{low-density}. Each term in
$N_1$ and $N_2$ contains at least one spatial derivative.
Applying the variation-of-constants formula in $L^2(\{|\xi|\le1\})$
to \eqref{eq:positive-decay-system}, we obtain, for a.e.\
$|\xi|\le1$ and $t\ge T_1$,
\begin{equation}\label{eq:positive-lowfreq}
\begin{aligned}
 &|\widehat U(t,\xi)|
 \le C|\widehat U(0,\xi)|+C|\xi|
 +C|\xi|\int_{T_1}^t
 \mathcal H(s)\ds.
\end{aligned}
\end{equation}

For the projection $\mathcal P_h$ introduced in Section~\ref{sec:strategy},
$0<h\le1$, we use \eqref{flux-def}, the estimate
$\|\nabla F\|_2\le C\|\sqrt\rho\,\dot u\|_2$ from
\eqref{elliptic} and Plancherel's identity to obtain
\[
\begin{aligned}
 &\|(I-\mathcal P_h)a\|_2
 \le C\bigl(\|\nabla u\|_2+h^{-1}\|\nabla F\|_2
       +h^{-1}\|\nabla\theta\|_2+\|a\vartheta\|_2\bigr).
\end{aligned}
\]
Increasing $T_1$ if necessary, the convergence of $\vartheta$ in
$L^\infty$ allows us to absorb $C\|a\vartheta\|_2$ into $\|a\|_2$.
Hence
\[
 \|a\|_2\le C\|\mathcal P_h a\|_2+
 Ch^{-1}(\|\nabla u\|_2+\|\nabla\theta\|_2+\|\sqrt\rho\,\dot u\|_2).
\]
The relations $\rr u=m-au$ and
$c_v\rr\vartheta=\mathfrak e-k-c_va\vartheta$ similarly yield
\[
\begin{aligned}
 &\|u\|_2\le C(\|\mathcal P_h m\|_2+h^{-1}\|\nabla u\|_2
                      +\|u\|_\infty\|a\|_2),\\
 &\|\vartheta\|_2\le C(\|\mathcal P_h\mathfrak e\|_2+h^{-1}\|\nabla\theta\|_2
        +\|\vartheta\|_\infty\|a\|_2+\|u\|_\infty\|u\|_2).
\end{aligned}
\]
Since $\|u(t)\|_\infty+\|\vartheta(t)\|_\infty\to0$ by
\eqref{eq:positive-higher-limit}, we may increase $T_1$ so that
all terms involving these two $L^\infty$ norms can be absorbed
into the left-hand side of the resulting energy estimate.
Consequently, by \eqref{eq:positive-decay-coercivity},
\begin{equation}\label{eq:positive-frequency-bound}
\begin{aligned}
 &\mathcal H\le
 Ch^{-2}\bigl(\|\nabla u\|_2^2+\|\nabla\theta\|_2^2+
       \|\sqrt\rho\,\dot u\|_2^2+\|\sqrt\rho\,\dot\theta\|_2^2\bigr)
 +C\int_{|\xi|\le h}|\widehat U|^2\,\dd\xi.
\end{aligned}
\end{equation}
For $t\ge2T_1+2$, take $h=t^{-\frac{1}{2}}$. By
\eqref{eq:positive-decay-energy} and \eqref{eq:positive-lowfreq},
\[
 \sup_{\frac{t}{2}\le s\le t}\int_{|\xi|\le h}|\widehat U(s,\xi)|^2\dd\xi
 \le C\int_{|\xi|\le h}|\widehat U(0,\xi)|^2\dd\xi
       +Ct^2h^5\longrightarrow0.
\]
Indeed, $\widehat U(0)\in L^2$ and $t^2h^5=t^{-\frac{1}{2}}$.
Since the energy in \eqref{eq:positive-decay-energy} is nonincreasing,
averaging the preceding energy bound over $[\frac{t}{2},t]$ gives
\begin{align*}
 &\mathcal H(t)\le C\int_{\frac{t}{2}}^t
  \bigl(\|\nabla u\|_2^2+\|\nabla\theta\|_2^2+
     \|\sqrt\rho\,\dot u\|_2^2+\|\sqrt\rho\,\dot\theta\|_2^2\bigr)\ds
     +o(1)\longrightarrow0
\end{align*}
by \eqref{lt:basic} and \eqref{lt:higher}. Now
\eqref{eq:positive-decay-coercivity} gives \eqref{eq:positive-limit}.
\end{proof}

\smallskip
\noindent\textit{A damping estimate for the density.}
The proofs of parts \textup{(b)} and \textup{(c)} both use
the following estimate.
For $6\le p<\infty$,
the continuity equation and \eqref{flux-def} give
\begin{align*}
 &\nu\frac{\mathrm d}{\mathrm dt}\|\rho-\rr\|_p^p
 +R\bt\int\bigl((p-1)\rho+\rr\bigr)|\rho-\rr|^p\\
=&-\int\bigl((p-1)\rho+\rr\bigr)|\rho-\rr|^{p-2}
 (\rho-\rr)\bigl(F+R\rho(\theta-\bt)\bigr).
\end{align*}
Indeed, the boundary term from a cutoff at radius $L$ is bounded
by $C L^{-1}\|u\|_\infty\|\rho-\rr\|_p^p$. Since
$\rr\le(p-1)\rho+\rr\le C_p$, H\"older's inequality yields
\begin{equation}\label{eq:density-damping}
 \frac{\mathrm d}{\mathrm dt}\|\rho-\rr\|_p+
 \frac{\pp}{p\nu}\|\rho-\rr\|_p
 \le C_p\bigl(\|F\|_p+\|\theta-\bt\|_p\bigr).
\end{equation}
Here $\|F\|_\infty\le C(\|F\|_6+\|\nabla\dot u\|_2)$ for a.e.\
$t$ by \eqref{elliptic} and Sobolev's inequality. At zeros of
the norm, \eqref{eq:density-damping} follows by differentiating
$(\|\rho-\rr\|_p^p+\zeta)^{\frac{1}{p}}$ and letting $\zeta\downarrow0$
in the integrated inequality.

\subsection{Algebraic decay of the perturbations}\label{sec:positive-rates}
\begin{proof}[Proof of Theorem~\ref{th:positive}\textup{(b)}]
Under \eqref{eq:positive-L1}, the boundedness of $\rho_0$ and
$K_0<\infty$ give $U(0)\in L^1$, so that
$\|\widehat U(0)\|_\infty\le C$. Combining
\eqref{eq:positive-lowfreq} and \eqref{eq:positive-frequency-bound}
with \eqref{eq:positive-decay-energy}, we obtain
for every $0<h\le1$,
\begin{equation}\label{eq:positive-splitting}
 \mathcal H'+ch^2\mathcal H
 \le Ch^5+Ch^7\left(\int_{T_1}^t \mathcal H(s)\ds\right)^2.
\end{equation}
Choose $h^2=\frac{L}{L+t-T_1}$ with $L\ge1$ fixed and $cL>\frac{3}{2}$.
The boundedness of the energy in \eqref{eq:positive-decay-coercivity}
and integration of \eqref{eq:positive-splitting} with the factor
$(L+t-T_1)^{cL}$ first give a bound of order $(1+t)^{-\frac{1}{2}}$
for this energy. Substituting it into the time integral on the
right-hand side of \eqref{eq:positive-splitting} and integrating again,
we obtain
\[
 \mathcal H\le C(1+t)^{-\frac{3}{2}},\qquad t\ge T_1.
\]
By \eqref{eq:positive-decay-coercivity} and \eqref{lt:elliptic},
this proves \eqref{eq:positive-decay} and the preliminary
$O((1+t)^{-\frac{3}{4}})$ bounds for the higher-order norms.
{On $[1,T_1]$ the bounds follow from local regularity
and the weighted time continuity established in
Section~\ref{sec:positive-large-time}.}

To gain an additional factor of $(1+t)^{-\frac{1}{2}}$ in the decay of the
gradients and weighted material derivatives, we subtract the
quadratic low-frequency parts of $\mathcal E_p$ and $V$ from the energy in
\eqref{eq:positive-decay-coercivity}. We first estimate the
low-frequency part of $U$.

For the homogeneous system \eqref{eq:positive-decay-system}, add
$-\eta\operatorname{Re}(i\xi\cdot\widehat m\,\overline{\widehat a})$
{to the quadratic Fourier energy in
Section~\ref{sec:positive-large-time}.} For sufficiently small
fixed $\eta>0$ and $|\xi|\le1$, this energy is equivalent
to $|\widehat U|^2$ and its derivative is bounded above by
$-c|\xi|^2|\widehat U|^2$. The derivative of the cross term
before multiplication by $-\eta$ is
\[
 R\bt|\xi|^2|\widehat a|^2+
 \eps|\xi|^2\operatorname{Re}(\widehat{\mathfrak e}\,\overline{\widehat a})
 -|\xi\cdot\widehat m|^2
 -\frac{\nu}{\rr}|\xi|^2
       \operatorname{Re}(i\xi\cdot\widehat m\,\overline{\widehat a}).
\]
Young's inequality absorbs the mixed terms into the density
dissipation and the original momentum and thermal dissipation.
Thus the homogeneous solution operator is bounded by
$Ce^{-c|\xi|^2t}$ for $|\xi|\le1$. For each integer $j\ge0$, we have
\[
\begin{aligned}
 &\left(\int_{|\xi|\le1}|\xi|^{2j}e^{-2c|\xi|^2t}\,\dd\xi\right)^{\frac{1}{2}}
\le C_j(1+t)^{-\frac{3}{4}-\frac{j}{2}},\\
 &\int_{|\xi|\le1}|\xi|^je^{-c|\xi|^2t}\,\dd\xi
\le C_j(1+t)^{-\frac{3}{2}-\frac{j}{2}}.
\end{aligned}
\]
Each source term in \eqref{eq:positive-decay-system} is a
first- or second-order spatial derivative of a product whose
$L^1$ norm is bounded by $C(1+t)^{-\frac{3}{2}}$. For example, the
contribution of $\mathcal L(au)$ to the gradient of the low-frequency
solution is bounded in $L^2$ by
\[
 C\int_0^t
 \left(\int_{|\xi|\le1}|\xi|^6e^{-2c|\xi|^2(t-s)}\,\dd\xi\right)^{\frac{1}{2}}
 \|au(s)\|_1\ds
 \le C\int_0^t(1+t-s)^{-\frac{9}{4}}(1+s)^{-\frac{3}{2}}\ds .
\]
The terms $\Delta(a\vartheta)$ and $\Delta k$ have the same
kernel bound, whereas first-order sources give the exponent $\frac{7}{4}$.
Hence the variation-of-constants formula gives
\begin{align}
 &\|\nabla \mathcal P_1 U(t)\|_2
 \le C(1+t)^{-\frac{5}{4}}
 +C\int_0^t(1+t-s)^{-\frac{7}{4}}(1+s)^{-\frac{3}{2}}\ds
 \le C(1+t)^{-\frac{5}{4}},\label{eq:positive-lowgrad}\\
 &\|\mathcal P_1 U(t)\|_{W^{j,\infty}}
 \le C_j(1+t)^{-\frac{3}{2}},\qquad j=0,1,2,\ldots.\label{eq:positive-lowlinfty}
\end{align}
For the second estimate, Fourier inversion applied to each
derivative of order $j$ gives source kernels
bounded by $C_j(1+t-s)^{-2-\frac{j}{2}}$ and
$C_j(1+t-s)^{-\frac{5}{2}-\frac{j}{2}}$ for first- and second-order sources,
respectively. Splitting the time integrals at $\frac{t}{2}$ gives
\eqref{eq:positive-lowgrad}--\eqref{eq:positive-lowlinfty}.

Define the low-frequency perturbations
\[
 a_\ell=\mathcal P_1 a,\qquad v_\ell=\rr^{-1}\mathcal P_1 m,\qquad
 \vartheta_\ell=(c_v\rr)^{-1}\mathcal P_1\mathfrak e,\qquad
 F_\ell=\nu\di v_\ell-R\bt a_\ell-\eps \mathcal P_1\mathfrak e .
\]
The quadratic low-frequency relative energy and effective-flux
energy corresponding to \eqref{energy} and \eqref{V-def} are,
respectively,
\[
\begin{aligned}
 &\mathcal E_{p,\ell}
 =\frac{R\bt}{2\rr}\|a_\ell\|_2^2
 +\frac{\rr}{2}\|v_\ell\|_2^2
 +\frac{c_v\rr}{2\bt}\|\vartheta_\ell\|_2^2,\\
 &V_\ell
 =\frac{\mu}{2}\|\operatorname{curl}v_\ell\|_2^2
 +\frac{1}{2\nu}\|F_\ell\|_2^2
 +\frac{\gamma\pp\rr}{2\nu}\|v_\ell\|_2^2 .
\end{aligned}
\]
For each $D\in\{\mathcal E_p-\mathcal E_{p,\ell},V-V_\ell\}$
and all sufficiently large $t$, we claim that
\begin{equation}\label{eq:positive-low-subtract}
 -C(1+t)^{-3}\le D
 \le C\bigl(\|\nabla u\|_2^2+\|\nabla\theta\|_2^2+
       \|\sqrt\rho\,\dot u\|_2^2\bigr)+C(1+t)^{-3}.
\end{equation}

By the preliminary $H^2$ decay of $\vartheta$ and
\eqref{eq:positive-decay},
\[
 \|a\vartheta\|_2\le C\|a\|_2\|\vartheta\|_{H^2}
 \le C(1+t)^{-\frac{3}{2}} .
\]
The high-frequency estimate in Section~\ref{sec:positive-large-time}
with $h=1$ therefore yields
\begin{equation}\label{eq:positive-highdensity}
 \|(I-\mathcal P_1)a\|_2
 \le C(\|\nabla u\|_2+\|\nabla\theta\|_2+
        \|\sqrt\rho\,\dot u\|_2)+C(1+t)^{-\frac{3}{2}}.
\end{equation}
Since $\|a_\ell\|_\infty\le C\|a\|_2\to0$ by Fourier inversion
on the unit ball, $\frac{\rr}{2}\le\rr+a_\ell\le\frac{3\rr}{2}$
for all sufficiently large $t$.
For $b\in[\frac{\rr}{2},\frac{3}{2}\rr]$ and $0\le h\le2\br$, one has
\[
 G(h)-G(b)-G'(b)(h-b)=h\log(\frac{h}{b})-h+b.
\]
The quotient by $(h-b)^2$ is strictly positive and extends
continuously at $h=0$ and $h=b$, with values $\frac{1}{b}$ and
$\frac{1}{2b}$, respectively. It is therefore bounded above and
below by positive constants on this compact set, with $\rr>0$
fixed. Taking $b=\rr+a_\ell$ and $h=\rho$, we obtain
\[
 c|a-a_\ell|^2\le
 G(\rho)-G(\rr+a_\ell)-G'(\rr+a_\ell)(a-a_\ell)
 \le C|a-a_\ell|^2.
\]
By orthogonality,
\[
 \int_{\mathbb R^3}a_\ell(a-a_\ell)\dx=0.
\]
Since $G(\rr)=G'(\rr)=0$ and $G''(\rr)=\frac{1}{\rr}$,
Taylor's formula on this positive interval gives
\[
\begin{aligned}
 &\left|\int G(\rr+a_\ell)-\frac{\|a_\ell\|_2^2}{2\rr}\right|
 \le C\|a_\ell\|_\infty\|a_\ell\|_2^2,\\
 &\left|\int G'(\rr+a_\ell)(a-a_\ell)\right|
 =\left|\int\left(G'(\rr+a_\ell)-\frac{a_\ell}{\rr}\right)(a-a_\ell)\right|
 \le C\|a_\ell\|_\infty\|a_\ell\|_2\|a-a_\ell\|_2 .
\end{aligned}
\]
Both errors are $O((1+t)^{-3})$ by \eqref{eq:positive-decay}
and \eqref{eq:positive-lowlinfty}. Integrating the pointwise
comparison therefore gives
\[
\begin{aligned}
 &c\|a-a_\ell\|_2^2-C(1+t)^{-3}
 \le \int_{\mathbb R^3}G(\rho)\dx
       -\frac{\|a_\ell\|_2^2}{2\rr}
 \le C\|a-a_\ell\|_2^2+C(1+t)^{-3}.
\end{aligned}
\]
Together with \eqref{eq:positive-highdensity}, this proves
the density part of \eqref{eq:positive-low-subtract}.

For the kinetic term, orthogonality gives
\[
\begin{aligned}
 &2K-\rr\|\mathcal P_1 u\|_2^2
 ={}\|\sqrt\rho\,(I-\mathcal P_1)u\|_2^2
 +2\int a(\mathcal P_1 u)\cdot(I-\mathcal P_1)u+\int a|\mathcal P_1 u|^2 .
\end{aligned}
\]
Since $\rr \mathcal P_1 u=\mathcal P_1 m-\mathcal P_1(au)$, we have
$\|\mathcal P_1 u\|_\infty\le C(1+t)^{-\frac{3}{2}}$ by
\eqref{eq:positive-lowlinfty} and $\|au\|_1\le C(1+t)^{-\frac{3}{2}}$.
In fact,
\[
 \left|2\int a(\mathcal P_1 u)\cdot(I-\mathcal P_1)u+\int a|\mathcal P_1 u|^2\right|
 \le C\|\mathcal P_1 u\|_\infty\|a\|_2\|u\|_2
 \le C(1+t)^{-3}.
\]
By self-adjointness of $\mathcal P_1$,
\[
 \rr\left|\|\mathcal P_1 u\|_2^2-\|v_\ell\|_2^2\right|
 =\left|\int au\cdot(\mathcal P_1 u+v_\ell)\right|
 \le C\|au\|_1\|\mathcal P_1 u+v_\ell\|_\infty
 \le C(1+t)^{-3}.
\]
For the thermal term, use
$c_v\rr(\mathcal P_1\vartheta-\vartheta_\ell)=-\mathcal P_1(k+c_va\vartheta)$
and $\|k\|_1+\|a\vartheta\|_1\le C(1+t)^{-\frac{3}{2}}$.
The same argument applies since
$\|\mathcal P_1\vartheta\|_\infty+\|\vartheta_\ell\|_\infty
\le C(1+t)^{-\frac{3}{2}}$.
The weighted high-frequency squares are nonnegative and bounded
by $C(\|\nabla u\|_2^2+\|\nabla\theta\|_2^2)$ by Plancherel's identity.
This proves \eqref{eq:positive-low-subtract} for $\mathcal E_p$.

For $V$, its high-frequency flux and vorticity contributions
are bounded by $C(\|\nabla F\|_2^2+\|\nabla u\|_2^2)$.
Moreover,
\[
 \mathcal P_1 F-F_\ell=-\nu\rr^{-1}\di \mathcal P_1(au)+\eps \mathcal P_1 k,\qquad
 \mathcal P_1\omega-\operatorname{curl}v_\ell
 =-\rr^{-1}\operatorname{curl}\mathcal P_1(au).
\]
In the difference of the squared low-frequency norms, transfer
the derivatives to the low-frequency factors. Their $W^{1,\infty}$
norms are $O((1+t)^{-\frac{3}{2}})$ by \eqref{eq:positive-lowlinfty}
and the $L^1$ bounds for $au,k$. Hence the errors are
$O((1+t)^{-3})$. Together with the kinetic estimate this proves
\eqref{eq:positive-low-subtract}.

On every finite time interval, the products in $N_1$ and $N_2$
are bounded in $L^1$, and $U$ is bounded in $L^2$. Since the
Fourier transforms of these products are bounded, projecting
\eqref{eq:positive-decay-system} onto the unit frequency ball gives
\[
 \mathcal P_1 U\in W^{1,\infty}(0,T;H^j(\R^3))
 \qquad\text{for every }T>0\text{ and every integer }j\ge0.
\]
Thus $\mathcal E_{p,\ell}$ and $V_\ell$ are locally absolutely continuous.
We claim that, for almost every sufficiently large $t$,
\begin{equation}\label{eq:positive-lowderiv}
 |\mathcal E_{p,\ell}'|+|V_\ell'|\le C(1+t)^{-\frac{5}{2}}.
\end{equation}
Indeed, the homogeneous part of $\mathcal E_{p,\ell}'$ is bounded in absolute
value by $C\|\nabla \mathcal P_1 U\|_2^2$. For $V_\ell$, its derivative along the homogeneous evolution
is given by the linear analogue of the effective-flux identity,
\[
 V_\ell'+\rr\|\partial_t v_\ell\|_2^2+
 \frac{\gamma\mu\pp}{\nu}\|\operatorname{curl}v_\ell\|_2^2
 =\frac{\eps\kappa}{\nu}\int\nabla F_\ell\cdot\nabla\vartheta_\ell ,
\]
where the time derivatives in this identity refer to the homogeneous
evolution. All terms are bounded by $C\|\nabla \mathcal P_1 U\|_2^2$,
since $v_\ell$ evolves by a first- and second-order spatial
operator on the unit frequency ball. The source terms in both
energy derivatives are bounded by $C(1+t)^{-3}$. We transfer their
one or two spatial derivatives, including those in the flux and
vorticity pairings, to the low-frequency factors, and use their
$L^\infty$ bounds and the $L^1$ bounds for the nonlinear products.
For instance, the highest-order contribution from the momentum
source $\mathcal L(au)$ in the flux pairing satisfies
\[
\begin{aligned}
 &\left|\int F_\ell\di \mathcal P_1\mathcal L(au)\dx\right|
 =\left|\int au\cdot\mathcal L\nabla F_\ell\dx\right|
 \le C\|au\|_1\|\nabla^3F_\ell\|_\infty
 \le C(1+t)^{-3}.
\end{aligned}
\]
Likewise,
\[
 \left|\int F_\ell \mathcal P_1\Delta(a\vartheta)\dx\right|
 \le\|\Delta F_\ell\|_\infty\|a\vartheta\|_1
 \le C(1+t)^{-3},
\]
and the term containing $\Delta k$ is treated in the same way.
The remaining pairings involve at most three derivatives of the low-frequency factors.
Now \eqref{eq:positive-lowgrad} proves \eqref{eq:positive-lowderiv}.

By \eqref{lt:equiv} and \eqref{eq:positive-low-subtract}, we have
\[
\begin{aligned}
 &c(\|\nabla u\|_2^2+\|\nabla\theta\|_2^2+
 \|\sqrt\rho\,\dot u\|_2^2+\|\sqrt\rho\,\dot\theta\|_2^2)-C(1+t)^{-3}\\
\le &\mathcal H-\mathcal E_{p,\ell}-\alpha V_\ell\\
\le &C(\|\nabla u\|_2^2+\|\nabla\theta\|_2^2+
 \|\sqrt\rho\,\dot u\|_2^2+\|\sqrt\rho\,\dot\theta\|_2^2)+C(1+t)^{-3}.
\end{aligned}
\]
Subtracting $\mathcal E_{p,\ell}'+\alpha V_\ell'$ from both sides of
\eqref{eq:positive-decay-energy} and using
\eqref{eq:positive-lowderiv} and the preceding upper bound, we obtain
\[
\begin{aligned}
 \frac{\mathrm d}{\mathrm dt}\bigl(\mathcal H-\mathcal E_{p,\ell}-\alpha V_\ell\bigr)
 +c\bigl(\mathcal H-\mathcal E_{p,\ell}-\alpha V_\ell\bigr)
 \le C(1+t)^{-\frac{5}{2}}.
\end{aligned}
\]
Integration and the preceding lower bound yield
\[
 \|\nabla u\|_2^2+\|\nabla\theta\|_2^2+
 \|\sqrt\rho\,\dot u\|_2^2+\|\sqrt\rho\,\dot\theta\|_2^2
 \le C(1+t)^{-\frac{5}{2}}.
\]
Together with \eqref{lt:elliptic}, this proves
\eqref{eq:positive-grad-decay}.

We next apply \eqref{eq:density-damping} with $6\le p<\infty$.
By \eqref{eq:positive-grad-decay}, \eqref{eq:flux-vorticity-L6}
and Sobolev's inequality, for $t\ge1$,
\[
 \|F\|_6+\|\vartheta\|_6+\|\vartheta\|_\infty
 \le C\bigl(\|\sqrt\rho\,\dot u\|_2+
           \|\nabla\theta\|_2+\|\nabla^2\theta\|_2\bigr)
 \le C(1+t)^{-\frac{5}{4}}.
\]
Furthermore, integrating \eqref{lt:energy} over $[t,t+1]$
and using \eqref{lt:equiv} and \eqref{eq:positive-grad-decay},
we have, for all sufficiently large $t$,
\begin{align*}
 &\int_t^{t+1}\|\nabla\dot u\|_2^2\ds
 \le C\mathcal E_+(t)+C\int_t^{t+1}
  \bigl(\|\nabla u\|_2^2+\|\nabla\theta\|_2^2+
                    \|\sqrt\rho\,\dot u\|_2^2\bigr)\ds
 \le C(1+t)^{-\frac{5}{2}}.
\end{align*}
It follows from \eqref{elliptic} that
$\|\nabla F\|_6\le C\|\rho\dot u\|_6\le C\|\nabla\dot u\|_2$.
Hence $W^{1,6}\hookrightarrow L^\infty$ and the Cauchy--Schwarz
inequality give
\[
 \int_t^{t+1}\bigl(\|F\|_p+\|\vartheta\|_p\bigr)\ds
 \le C_p(1+t)^{-\frac{5}{4}}.
\]
Integrating \eqref{eq:density-damping} from $\frac{t}{2}$
to $t$, using \eqref{lt:basic} and splitting the integral into
intervals of length at most one, we obtain
\[
 \|a(t)\|_p\le C_p e^{-\frac{\pp t}{2p\nu}}
   +C_p(1+t)^{-\frac{5}{4}}\sum_{j=0}^\infty e^{-\frac{\pp j}{p\nu}}
 \le C_p(1+t)^{-\frac{5}{4}}.
\]
For $2\le p\le6$, interpolation with \eqref{eq:positive-decay} gives
\[
 \|a\|_p\le\|a\|_2^{\frac{6-p}{2p}}\|a\|_6^{\frac{3(p-2)}{2p}}
 \le C(1+t)^{-\frac{3}{2}(1-\frac{1}{p})}.
\]
Finally, by \eqref{elliptic}--\eqref{eq:flux-vorticity-L6},
\[
 \|\nabla u\|_6+\|\nabla\theta\|_6
 \le C\bigl(\|\sqrt\rho\,\dot u\|_2+\|a\|_6+
         \|\nabla\theta\|_2+\|\nabla^2\theta\|_2\bigr)
 \le C(1+t)^{-\frac{5}{4}}.
\]
Interpolation with \eqref{eq:positive-grad-decay} and the local
regularity on bounded time intervals prove \eqref{eq:positive-Lp-decay}
for all $t\ge1$.

It remains to prove the lower bounds. Assume $\int U(0)\ne0$.
For the homogeneous system associated with
\eqref{eq:positive-decay-system}, we have
\begin{align*}
 &\frac{1}{2}\frac{\mathrm d}{\mathrm dt}
 \left(R\bt|\widehat a|^2+|\widehat m|^2+
           \frac{\eps}{R\bt}|\widehat{\mathfrak e}|^2\right)
 =-\frac{\mu}{\rr}|\xi|^2|\widehat m|^2
 -\frac{\mu+\lambda}{\rr}|\xi\cdot\widehat m|^2
 -\frac{\eps\kappa}{R\bt c_v\rr}|\xi|^2|\widehat{\mathfrak e}|^2.
\end{align*}
The absolute value of the right-hand side is bounded by
$C|\xi|^2$ times the quadratic form on the left. Hence the
modulus of the homogeneous solution with initial value
$\widehat U(0,\xi)$ lies between
$c e^{-C|\xi|^2t}|\widehat U(0,\xi)|$ and $C|\widehat U(0,\xi)|$.
By \eqref{eq:positive-decay}--\eqref{eq:positive-grad-decay}
and the product estimates preceding \eqref{eq:positive-lowfreq},
\[
 \int_0^\infty\bigl(|\widehat N_1(s,\xi)|+
                 |\widehat N_2(s,\xi)|\bigr)\ds
 \le C|\xi|\int_0^\infty(1+s)^{-\frac{3}{2}}\ds,\qquad |\xi|\le1.
\]
The variation-of-constants formula yields
\[
 |\widehat U(t,\xi)|\ge
 c e^{-C|\xi|^2t}|\widehat U(0,\xi)|-C|\xi|.
\]
Since $\widehat U(0,\cdot)$ is continuous and nonzero at the origin,
$|\widehat U(t,\xi)|\ge c$ on $t^{-\frac{1}{2}}\le|\xi|\le2t^{-\frac{1}{2}}$
for all sufficiently large $t$. Thus, by Plancherel's identity,
\[
 \|U(t)\|_2\ge ct^{-\frac{3}{4}},\qquad
 \|\nabla \mathcal P_1 U(t)\|_2\ge ct^{-\frac{5}{4}}.
\]
The first inequality in \eqref{eq:positive-lower} follows from the boundedness of $\rho$ and $u$.
For the second, apply $\nabla \mathcal P_1$ to
\[
 R\bt a=\nu\di u-F-R\rr\vartheta-Ra\vartheta,\qquad
 m=\rr u+au,\qquad \mathfrak e=c_v\rr\vartheta+c_va\vartheta+k.
\]
Using $\|\nabla \mathcal P_1 f\|_2\le C\|f\|_1$,
$\|\nabla \mathcal P_1\di u\|_2\le\|\nabla u\|_2$ and \eqref{elliptic},
we obtain
\begin{align*}
\|\nabla \mathcal P_1 U\|_2
 \le &C\bigl(\|\nabla u\|_2+\|\nabla\theta\|_2+
        \|\nabla F\|_2+\|au\|_1+\|a\vartheta\|_1+\|k\|_1\bigr)\\
\le &C\bigl(\|\nabla u\|_2+\|\nabla\theta\|_2+
        \|\sqrt\rho\,\dot u\|_2\bigr)+C(1+t)^{-\frac{3}{2}}.
\end{align*}
This proves \eqref{eq:positive-lower}.

If $\displaystyle\int\rho_0u_0\ne0$, projecting the Fourier transform
of the momentum equation onto $\xi^\perp$ gives
the multiplier $e^{-\frac{\mu|\xi|^2t}{\rr}}$. On the part of the
above annulus where the projection of $\int\rho_0u_0$ has length at least
$\displaystyle\frac{1}{2}|\int\rho_0u_0|$, the same argument gives
$|\widehat m(t,\xi)|\ge c$. This part occupies a fixed positive
fraction of the annulus. Since $\|\widehat{au}\|_\infty
\le C\|au\|_1\le C(1+t)^{-\frac{3}{2}}$, the assertion follows from
$\rr u=m-au$ and Plancherel's identity.
\end{proof}

\subsection{Asymptotic behavior near vacuum}\label{sec:positive-vacuum}
\begin{proof}[Proof of Theorem~\ref{th:positive}\textup{(c)}]
This part uses only the estimates in Section~\ref{sec:positive-large-time}
and does not require \eqref{eq:positive-L1}.
Taking $p=6$ in \eqref{eq:density-damping}, multiplying by
$\|\rho-\rr\|_6$ and using \eqref{eq:flux-vorticity-L6},
Sobolev's inequality and \eqref{lt:basic}, we obtain
\[
 \int_0^\infty\|\rho-\rr\|_6^2\dt
 \le C\|\rho_0-\rr\|_6^2+
 C\int_0^\infty\bigl(\|\sqrt\rho\,\dot u\|_2^2+
 \|\nabla\theta\|_2^2\bigr)\dt<\infty.
\]
It follows from \eqref{elliptic}--\eqref{eq:flux-vorticity-L6}
and \eqref{common-comm} that
\begin{equation}\label{eq:comm-global}
 \int_0^\infty\bigl(\|\nabla u\|_6^2+\|\J\|_\infty\bigr)\dt<\infty.
\end{equation}

By \eqref{finalB}, \eqref{eq:Psi} and \eqref{lt:limit},
$\|\Psi(t)\|_\infty\to0$. By \eqref{eq:comm-global}, the tail
integral of $\|\J\|_\infty$ tends to zero. Along the paths of
Lemma~\ref{lem:log},
$D_t\Psi=F+\J$ gives
\[
 \left|\int_s^t F_X(r)\dd r\right|
 \le2\sup_{r\ge s}\|\Psi(r)\|_\infty+
 \int_s^\infty\|\J(r)\|_\infty\dd r\longrightarrow0
 \quad\text{as }s\to\infty,
\]
uniformly in $t\ge s$ and in the initial point outside a fixed
null set. For fixed $s,t$, the integral on the left is continuous
in the initial point. Indeed, by \eqref{eq:strongclass} and
Lemma~\ref{lem:local}, $F\in L^2(0,T;W^{1,q})$ for every finite
$T$. Since $q>3$, spatial continuity and dominated convergence
extend the estimate to every initial point. In particular,
$\displaystyle \int_0^t F_X(s)\ds$ converges uniformly in the initial point
as $t\to\infty$.

We first compute the volume of the vacuum set. By
\eqref{eq:flow}, $\rho_X(t)=0$ if and only if $\rho_0(x)=0$
for a.e.\ $x$. On these paths $P_X=0$, so that
$\nu(\di u)_X=F_X-\pp$. Changing variables by the flow gives
\[
 e^{\frac{\pp t}{\nu}}|\{\rho(t)=0\}|
 =\int_{\{\rho_0=0\}}\exp\!\left(\frac{1}{\nu}\int_0^t F_X(s)\ds\right)\dx .
\]
The preceding estimate gives uniform convergence of the time
integral, and 
$$|\{\rho_0=0\}|\le\rr^{-2}\|\rho_0-\rr\|_2^2<\infty.$$
Since $D_t\Psi=F+\J$ and $\|\Psi(t)\|_\infty\to0$,
dominated convergence gives
\[
 \lim_{t\to\infty}e^{\frac{\pp t}{\nu}}|\{\rho(t)=0\}|
 =\int_{\{\rho_0=0\}}\exp\!\left\{
 -\frac{1}{\nu}\left(\Psi(0,x)+\int_0^\infty
 \J(s,X(s;x))\ds\right)\right\}\dx .
\]
If the initial vacuum set has positive measure, the integral on
the right is finite and strictly positive, proving
\eqref{eq:positive-vacuum-volume}. If it has measure zero, the
change of variables above gives $|\{\rho(t)=0\}|=0$ for every $t\ge0$.

We next estimate the transition region.
By \eqref{eq:positive-higher-limit}, for some large $T$, it holds that
\[
 \theta_X(s)\exp\!\left(\frac{1}{\nu}\int_s^t F_X(r)\dd r\right)
 \le\frac{3}{2}\bt,\qquad t\ge s\ge T .
\]
By mass conservation \eqref{eq:flow}, we get
\[
 \nu\frac{\mathrm d}{\mathrm dt}J_X=(F_X-\pp)J_X+R\rho_0(x)\theta_X.
\]
Integrating from $T$ and using the boundedness of $J_X(T;\cdot)$,
we have
\begin{align*}
J_X(t;x)
 = &J_X(T;x)e^{-\frac{\pp(t-T)}{\nu}}
       \exp\!\left(\frac{1}{\nu}\int_T^t F_X(r)\dd r\right)\\
 &{}+\frac{R\rho_0(x)}{\nu}\int_T^t e^{-\frac{\pp(t-s)}{\nu}}\theta_X(s)
       \exp\!\left(\frac{1}{\nu}\int_s^t F_X(r)\dd r\right)\ds\\
 &\le Ce^{-\frac{\pp t}{\nu}}+\frac{3}{2\rr}\rho_0(x).
\end{align*}
On $\{\rho_X(t)\le\frac{\rr}{2}\}$, we have
$\rho_0(x)\le(\frac{\rr}{2})J_X(t;x)$, so that
\[
 J_X(t;x)\le Ce^{-\frac{\pp t}{\nu}}+\frac{3}{4}J_X(t;x),
 \qquad J_X(t;x)\le Ce^{-\frac{\pp t}{\nu}}.
\]
For $\frac{\rr}{4}<\rho_X(t)<\frac{\rr}{2}$, we also have
$0<\rho_0(x)\le Ce^{-\frac{\pp t}{\nu}}$. Changing variables by the flow,
we obtain
\begin{equation}\label{eq:transition-layer}
 e^{\frac{\pp t}{\nu}}|\{\frac{\rr}{4}<\rho(t)<\frac{\rr}{2}\}|
 \le C|\{0<\rho_0\le Ce^{-\frac{\pp t}{\nu}}\}|\longrightarrow0 .
\end{equation}
Indeed, the sets on the right decrease to the empty set and have
finite measure for large $t$ since $\rho_0-\rr\in L^2$.

Suppose now that $\rho_0(x_0)=0$. By \eqref{eq:flow}, for a.e.\
$x$ and all $t\ge0$,
\[
 0\le\rho(t,X(t;x))=\frac{\rho_0(x)}{J_X(t;x)}
 \le\rho_0(x)\exp\!\left(\int_0^t\|\di u(s)\|_\infty\ds\right).
\]
Letting $x\to x_0$ and using the continuity of $\rho_0$,
$\rho(t,\cdot)$ and $X(t;\cdot)$, we obtain
\[
 \rho(t,X(t;x_0))=0,\qquad t\ge0.
\]
Since $P$ vanishes on this path, \eqref{flux-def} and the preceding
bound for the time integral of $F_X$ give
\[
 \nu\int_0^t\di u(s,X(s;x_0))\ds
 =-\pp t+\int_0^t F(s,X(s;x_0))\ds=-\pp t+O(1).
\]
Set $f=\min\{(\frac{\rr}{2}-\rho)_+,\frac{\rr}{4}\}$.
By continuity and persistence of vacuum,
$\|f\|_\infty=\frac{\rr}{4}$. The support of $f$ has finite
measure since $\rho-\rr\in L^2$. The Sobolev chain rule gives
$\nabla f=-\mathbf 1_{\{\frac{\rr}{4}<\rho<\frac{\rr}{2}\}}\nabla\rho$
a.e. Thus $f\in W^{1,\frac{3}{2}}\cap W^{1,q}$, even if the
vacuum set has positive measure. The Gagliardo--Nirenberg,
Sobolev and H\"older inequalities give
\begin{align*}
\frac{\rr}{4}
 \le &C\|\nabla f\|_q^{\frac{q}{2q-3}}
          \|f\|_3^{\frac{q-3}{2q-3}}
 \le C\|\nabla f\|_q^{\frac{q}{2q-3}}
          \|\nabla f\|_{\frac{3}{2}}^{\frac{q-3}{2q-3}}\\
\le &C\|\nabla\rho\|_q\,
             |\{\frac{\rr}{4}<\rho(t)<\frac{\rr}{2}\}|^{\frac{1}{3}-\frac{1}{q}}.
\end{align*}
This proves \eqref{eq:positive-vacuum-growth} by
\eqref{eq:transition-layer}. On bounded time intervals the
measure of the layer is bounded by $4\rr^{-2}\|\rho-\rr\|_2^2$,
so the same inequality also gives
$\|\nabla\rho(t)\|_q\ge c\exp\!\left\{\frac{\pp}{\nu}
(\frac{1}{3}-\frac{1}{q})t\right\}$ for all $t\ge0$.
\end{proof}
\begin{remark}
If $|\{0<\rho_0\le h\}|\le Ch^\beta$ for some $\beta>0$
and all sufficiently small $h>0$, then for an initial vacuum point
the same argument yields
\[
 \|\nabla\rho(t)\|_q\ge c\exp\!\left\{
 (1+\beta)\frac{\pp}{\nu}\left(\frac{1}{3}-\frac{1}{q}\right)t\right\},
 \qquad t\ge0 .
\]
For instance, one may take $\beta=\frac{3}{2}$ if
$\rho_0(x)\ge c|x-x_0|^2$ near its only zero $x_0$ and
$\rho_0$ is bounded away from zero outside this neighborhood.
\end{remark}

\begin{remark}[Volume of low-density regions]\label{rem:low-density-volume}
For every fixed $0<h<\rr$,
\[
 \lim_{t\to\infty} e^{\frac{\pp t}{\nu}}|\{\rho(t)\le h\}|
 =\lim_{t\to\infty} e^{\frac{\pp t}{\nu}}|\{\rho(t)=0\}|.
\]
Choose $1<b<\frac{\rr}{h}$. For $T$ sufficiently large, the argument
leading to \eqref{eq:transition-layer} applies with $b$ in place
of $\frac{3}{2}$. On $\{0<\rho_X(t)\le h\}$ we have
\[
 0<\rho_0(x)\le hJ_X(t;x),\qquad
 (1-\frac{bh}{\rr})J_X(t;x)\le C_h e^{-\frac{\pp t}{\nu}}.
\]
Changing variables gives
\[
 e^{\frac{\pp t}{\nu}}|\{0<\rho(t)\le h\}|
 \le C_h|\{0<\rho_0\le C_h e^{-\frac{\pp t}{\nu}}\}|\longrightarrow0 .
\]
\end{remark}

\appendix

\section{Lagrangian representatives and commutator justifications}
\label{app:density-details}

We justify the Lagrangian identities and commutator arguments used
in Section~\ref{sec:density}. For fixed $T<T^*$, the limiting
arguments may use constants depending on higher-order solution
norms on $[0,T]$. The global smallness threshold is determined
by the uniform a priori estimates.

\subsection{The chain rule for the momentum potential}\label{app:Psi}

\begin{proof}[Justification of the chain rule in Lemma~\ref{lem:log}]
Fix $0<T<T^*$. Since $3<q\leq6$,
\eqref{eq:strongclass}, Sobolev embedding, and interpolation give
$u,\theta\in C([0,T];L^\infty)$ and
$\nabla u,\nabla\theta\in C([0,T];L^q)$. The product rule then gives
\[
m,\ \rho u_i u_j,\ \Pi\in C([0,T];W^{1,q}).
\]
By Calder\'on--Zygmund estimates,
$\partial_j\Psi=\sum_i\mathcal R_{ij}m_i$ belongs to
$C([0,T];W^{1,q})$. Also,
$F\in L^2(0,T;W^{1,q})$ by \eqref{P} and
$\nabla^2u\in L^2(0,T;L^q)$.

The kernel of $\Delta^{-1}\di $ is bounded by
$C|x|^{-2}$. Splitting at radius $r>0$ gives
\begin{equation*}
\|\Delta^{-1}\di g\|_\infty
\leq C_qr^{1-\frac{3}{q}}\|g\|_q+{Cr^{-\frac{1}{2}}\|g\|_2},
\qquad {g\in L^2\cap L^q}.
\end{equation*}
{Since $\rho-\rr\in C([0,T];L^2\cap L^q)$, $\rr u\in C([0,T];L^2\cap L^q)$ by Lemma~\ref{lem:local}, and $u\in C([0,T];L^\infty)$, we have $m\in C([0,T];L^2\cap L^q)$.}
The kernel bound gives continuity of $\Psi$ in $L^\infty$.
Approximation of $m(t)$ by compactly supported smooth fields
in {$L^2\cap L^q$} also shows that $\Psi(t)$ is continuous and
vanishes at spatial infinity.

Taking the divergence of the conservative momentum equation gives
\[
\Delta\bigg(\Psi_t-F+
       \sum_{i,j}\mathcal R_{ij}(\rho u_i u_j)\bigg)=0
\]
in distributions. After testing in time, the expression in
parentheses is a continuous function vanishing at spatial infinity,
since $\Psi(t)$ has this property and $W^{1,q}$ embeds into the
same space. It therefore vanishes by Liouville's theorem. Hence
\[
\Psi_t=F-\sum_{i,j}\mathcal R_{ij}(\rho u_i u_j),
\qquad
\begin{aligned}
 &\nabla\Psi\in L^\infty(0,T;W^{1,q}),\\
 &\Psi_t\in L^1(0,T;W^{1,q}).
\end{aligned}
\]
In particular,
$\displaystyle \Psi(t)=\Psi(0)+\int_0^t\Psi_s(s)\ds$ in $L^\infty$.

Set $\alpha=1-\frac{3}{q}$. By Morrey's inequality
\cite[Section~5.6]{Evans2010},
\begin{equation}\label{eq:Psi-morrey-Holder}
\sup_{t\in[0,T]}[\nabla\Psi(t)]_{C^{0,\alpha}}
+\int_0^T[\Psi_t(t)]_{C^{0,\alpha}}\dt
\leq C_q\left(
\|\nabla\Psi\|_{L^\infty_tW^{1,q}_x}
+\|\Psi_t\|_{L^1_tW^{1,q}_x}\right).
\end{equation}
Let $\Psi_\sigma=\varphi_\sigma*\Psi$ be a spatial mollification.
Using \eqref{eq:Psi-morrey-Holder} and
$(\Psi_\sigma)_t=\varphi_\sigma*\Psi_t$, we obtain
\begin{equation}\label{eq:Psi-mollifier-error}
\begin{aligned}
 &\|\nabla\Psi_\sigma-\nabla\Psi\|_{L^\infty_{t,x}}
\leq C\sigma^\alpha\|\nabla\Psi\|_{L^\infty_tW^{1,q}_x},\\
 &\|(\Psi_\sigma)_t-\Psi_t\|_{L^1_tL^\infty_x}
\leq C\sigma^\alpha\|\Psi_t\|_{L^1_tW^{1,q}_x},\\
 &\|\Psi_\sigma-\Psi\|_{L^\infty_{t,x}}
\leq C\sigma\|\nabla\Psi\|_{L^\infty_{t,x}}.
\end{aligned}
\end{equation}

Along the flow $X$ of Lemma~\ref{lem:flow}, the chain rule gives
\begin{equation*}
\Psi_\sigma(t,X(t;x))-\Psi_\sigma(0,x)
=\int_0^t
\bigl((\Psi_\sigma)_s+u\cdot\nabla\Psi_\sigma\bigr)
(s,X(s;x))\ds.
\end{equation*}
By \eqref{eq:Psi-mollifier-error} and $u\in L^1(0,T;L^\infty)$,
both sides converge uniformly in $x$ and $t$ as $\sigma\downarrow0$.
Thus
\[
\Psi(t,X(t;x))-\Psi(0,x)
=\int_0^t(\Psi_s+u\cdot\nabla\Psi)(s,X(s;x))\ds,
\]
which is the chain rule used in Lemma~\ref{lem:log}.
\end{proof}

\subsection{The commutator along particle paths}\label{app:comm-paths}

\begin{proof}[Justification of the commutator formula along trajectories]
Fix $0<T<T^*$. We use the continuous spatial representatives
of $\rho,u,\theta$ given by \eqref{eq:strongclass} and
Lemma~\ref{lem:flow}. For $n\ge2$, let
\[
\J_n(t,x)
=\sum_{i,j=1}^3\int_{\frac{1}{n}<|x-y|<n}
K_{ij}(x-y)\bigl(u_j(t,x)-u_j(t,y)\bigr)
\rho(t,y)u_i(t,y)\dd y,
\]
where $K_{ij}$ is the kernel in Lemma~\ref{lem:comm-verified}.
The truncated integrals are jointly measurable. By Tonelli's
theorem, so is the set of $(t,x)$ for which each kernel integrand is absolutely integrable in $y$ over $\R^3$. Define
$\widetilde{\J}$ as the limit of the truncations on
this set and as zero elsewhere.

By Lemma~\ref{lem:comm-verified}, $\widetilde{\J}(t,\cdot)$
represents the spatial commutator $\J(t,\cdot)$ for
a.e.\ $t$. In particular,
\[
\|\J(t)\|_\infty
\leq C\|\rho(t)\|_\infty\|\nabla u(t)\|_2\|\nabla u(t)\|_6
\leq C\|\rho(t)\|_\infty\|\nabla u(t)\|_2\|\nabla^2u(t)\|_2.
\]
The essential supremum of $|\widetilde{\J}(t,\cdot)|$
is measurable in $t$ by Tonelli's theorem applied to its spatial
superlevel sets. The last bound is integrable on $(0,T)$ by
\eqref{eq:strongclass}.

The formula for $\Psi_t$ in Appendix~\ref{app:Psi}, together
with $\partial_j\Psi=\sum_i\mathcal R_{ij}(\rho u_i)$, gives
\[
\Psi_t+u\cdot\nabla\Psi
=\nu\di u-\Pi+\widetilde{\J}
\qquad\text{a.e.\ on }(0,T)\times\R^3.
\]
Let $N$ be a Borel null set containing the exceptional sets
for this identity and for
$|\widetilde{\J}(t,y)|\leq\|\J(t)\|_\infty$
and $|\di u(t,y)|\leq\|\di u(t)\|_\infty$.
For a.e.\ $s$, the spatial section of $N$ is null. Since
$X(s;\cdot)^{-1}$ is Lipschitz, Tonelli's theorem gives
\[
\int_0^T\mathbf 1_N(s,X(s;x))\ds=0
\qquad\text{for a.e.\ }x\in\R^3.
\]
Intersecting this set of initial points with the full-measure
sets for the mass formula \eqref{eq:flow} and the chain rule
in Appendix~\ref{app:Psi} gives a common full-measure set $G_T$.

For $x\in G_T$ and every $t\in[0,T]$, the integrated chain rule
gives
\[
\Psi(t,X(t;x))-\Psi(0,x)
=\int_0^t
\bigl(\nu\di u-\Pi+\widetilde{\J}\bigr)
(s,X(s;x))\ds.
\]
All terms are integrable along these paths, by the spatial
bounds above, $\nabla u\in L^1(0,T;L^\infty)$, and boundedness
of $\Pi$. Combining this identity with the mass formula
\eqref{eq:flow} yields
\[
Z(t,X(t;x))
=Z(0,x)\exp\!\left(
\frac{1}{\nu}\int_0^t
(\widetilde{\J}-\Pi)(s,X(s;x))\ds
\right).
\]
This is \eqref{eq:q-integrated}. Its right-hand side is
absolutely continuous in $t$ and satisfies \eqref{eq:log}.
If $\rho_0(x)=0$, the formula gives $Z(t,X(t;x))=0$ for all
$t\in[0,T]$.

Finally, using the same
representatives on a countable exhaustion $T_k\uparrow T^*$,
the intersection $\bigcap_k G_{T_k}$ has full measure and
the integrated formula holds there for every $t<T^*$.
\end{proof}
\section{Technical justifications of the basic identities}
\label{app:analytic-details}

Here $\rr=\bt=0$. We justify the identities used in
Sections~\ref{sec:energy}--\ref{sec:thermal} on each fixed interval
$[0,T]$, $T<T^*$. The bounds used to pass to the limit may depend
on $T$, $\eps^{-1}$, and the strong-solution norms on $[0,T]$.

\begin{Proposition}[Justification of the energy and flux identities]
\label{prop:weak-legitimacy}
Let $(\rho,u,\theta)$ be a strong solution in the class
\eqref{eq:strongclass} on $[0,T]$, with $0<T<T^*$. Then
\begin{enumerate}[label=\textup{(\alph*)},leftmargin=2.7em]
\item {The total-energy inequality \eqref{eq:total-balance-all-times}
holds for every $0\leq s\leq t\leq T$. Moreover,}
$\|\sqrt{\rho(t)}\theta(t)\|_2^2$ is absolutely continuous
on $[0,T]$ and satisfies
\[
\frac{c_v}{2}\frac{\mathrm d}{\mathrm dt}\|\sqrt\rho\,\theta\|_2^2+\kappa\|\nabla\theta\|_2^2
=\intx\theta(Q-P\di u)\dx
\qquad\text{for a.e.\ }t\in(0,T).
\]
\item {The pressure equation can be tested by
$\Phi$ from \eqref{eq:pressure-potential} in $\dot H^{-1}$--$\dot H^1$ duality.
The chain rule \eqref{eq:negative-chain} and the identity
\eqref{eq:Nexact} hold in $L^1(0,T)$.}
\item One has $F,\omega\in H^1(0,T;L^2)$ and
$V\in\mathrm{AC}([0,T])$. The identity \eqref{eq:Vexact} holds
in $L^1(0,T)$, with the momentum test by $u_t$ understood in
$(D_0^1)'$--$D_0^1$ duality.
\item For fixed $a\in[0,T]$, $A_1(a,\cdot)$ is continuous on
$[a,T]$. Both $A_2(t)$ and
$\sup_{0\leq s\leq t}\|\rho(s)\|_\infty$ are continuous on $[0,T]$.
\end{enumerate}
\end{Proposition}

\begin{proof}
For $f=u,\theta$, \eqref{eq:strongclass} gives
$\nabla f\in H^1(0,T;L^2)$ with weak time derivative $\nabla f_t$.
The gradient maps $D_0^1$ isometrically onto a closed subspace
of $L^2$. Since $\nabla f$ takes values in this subspace, its
projection onto the orthogonal complement vanishes. Taking
the weak time derivative shows that the same projection of
$\nabla f_t$ vanishes for a.e.\ $t$. Applying the inverse
isometry gives $f\in H^1(0,T;D_0^1)$, with time derivative
$f_t$ in distributions. In particular, $u_t,\theta_t\in L^2(0,T;L^6)$.

\smallskip
\noindent\textup{(a)}
{The total-energy inequality follows from Lemma~\ref{lem:total-energy}.}
For the thermal identity, take a smooth cutoff $0\leq\zeta_S\leq1$
equal to one on $B_S$, supported in $B_{2S}$, and satisfying
$|\nabla\zeta_S|\leq \frac{C}{S}$.
On the support of $\zeta_S$, the factors $\rho,\theta$ are
bounded and have time derivatives in $L^2_tL^2_x$. The product
rule and the continuity equation give
\[
\frac{\mathrm d}{\mathrm dt}\int\zeta_S\rho\theta^2=2\int\zeta_S\rho\theta\dot\theta
     +\int\rho\theta^2u\cdot\nabla\zeta_S.
\]
Testing the temperature equation by $\zeta_S\theta$ yields
\[
\begin{aligned}
 &\frac{c_v}{2}\frac{\mathrm d}{\mathrm dt}\int\zeta_S\rho\theta^2+\kappa\int\zeta_S|\nabla\theta|^2
={}\int\zeta_S\theta(Q-P\di u)
+\frac{c_v}{2}\int\rho\theta^2u\cdot\nabla\zeta_S
-\kappa\int\theta\nabla\theta\cdot\nabla\zeta_S.
\end{aligned}
\]
{The convection error is bounded by $CS^{-1}\|u\|_\infty \|\sqrt{\rho}\theta\|_2^2$, which is $O_T(S^{-1})$ by Lemma~\ref{lem:local}.} The diffusion error is bounded by
\(\displaystyle
C\|\theta\|_{L^6(B_{2S}\setminus B_S)}
  \|\nabla\theta\|_2\|\nabla\zeta_S\|_3
\)
and tends to zero in $L^1(0,T)$ by dominated convergence.
Also, $\theta(Q-P\di u)\in L^1(0,T;L^1)$
since $\theta$ is bounded, $Q\in L^\infty(0,T;L^1)$, and
$P,\di u\in L^\infty(0,T;L^2)$.
Integrating from $s$ to $t$ and passing to the limit gives
\[
\frac{c_v}{2}\bigl(\|\sqrt{\rho(t)}\theta(t)\|_2^2-\|\sqrt{\rho(s)}\theta(s)\|_2^2\bigr)
+\kappa\int_s^t\|\nabla\theta\|_2^2\,\dd\tau
=\int_s^t\int\theta(Q-P\di u)\dx\,\dd\tau.
\]
{The continuity of $\|\sqrt{\rho}\theta\|_2^2$ follows from Lemma~\ref{lem:local}, and the endpoint values are valid for every $0\leq s\leq t\leq T$.}
The integrated identity gives $\|\sqrt{\rho}\theta\|_2^2\in\mathrm{AC}([0,T])$.

\smallskip
{
\noindent\textup{(b)}
Lemma~\ref{lem:negative-rigorous} justifies testing
\eqref{eq:Pevolution} by $\Phi$ in
$\dot H^{-1}$--$\dot H^1$ duality. Using
\eqref{eq:negative-chain} and
$\langle\Delta\theta,\Phi\rangle=-\int P\theta$ gives
\eqref{eq:Nexact} in $L^1(0,T)$.}

\smallskip
\noindent\textup{(c)}
The local product rule gives
$P_t=R(\rho_t\theta+\rho\theta_t)\in L^\infty(0,T;L^2)$,
since $\theta$ is bounded and
$\|\rho\theta_t\|_2\leq
\|\rho\|_\infty^{\frac{1}{2}}\|\sqrt\rho\,\theta_t\|_2$.
Thus $F,\omega\in H^1(0,T;L^2)$, with
\[
F_t=\nu\di u_t-P_t,\qquad
\omega_t=\operatorname{curl}u_t.
\]
The Hilbert-space chain rule gives $V\in\mathrm{AC}([0,T])$.

Since $\rho,u$ are bounded and
$\nabla u\in L^\infty(0,T;L^2)$, we have
$\sqrt\rho\,(u\cdot\nabla u)\in L^\infty(0,T;L^2)$.
Together with $\sqrt\rho\,u_t\in L^\infty(0,T;L^2)$
from \eqref{eq:strongclass}, this gives
$\sqrt\rho\,\dotu\in L^\infty(0,T;L^2)$.

Testing the momentum equation by $\zeta_Su_t$, with $\zeta_S$ as in
part~\textup{(a)}, gives
\begin{align*}
 &\int\zeta_S\rho\dotu\cdot u_t
={}-\int\zeta_S\mathbb S:\nabla u_t
+\int\zeta_SP\di u_t
+\mathcal E_S,\\
 &\mathcal E_S
={}-\int(\mathbb S u_t)\cdot\nabla\zeta_S
+\int Pu_t\cdot\nabla\zeta_S.\nonumber
\end{align*}
By H\"older's and Sobolev's inequalities,
\[
|\mathcal E_S|
\leq C\left(
\|\nabla u\|_{L^2(\{|x|>S\})}
+\|P\|_{L^2(\{|x|>S\})}
\right)\|\nabla u_t\|_2.
\]
The tail factor tends to zero in $L^2(0,T)$, so
$\mathcal E_S\to0$ in $L^1(0,T)$. The main terms converge
in $L^1(0,T)$ by dominated convergence, using
$\sqrt\rho\,\dotu,\sqrt\rho\,u_t\in L^\infty(0,T;L^2)$,
$\mathbb S,P\in L^\infty(0,T;L^2)$, and
$\nabla u_t\in L^2(0,T;L^2)$. Hence
\begin{equation}\label{eq:weak-ut-limit}
\int\rho\dotu\cdot u_t
=-\int\mathbb S:\nabla u_t+\int P\di u_t
\qquad\text{in }L^1(0,T).
\end{equation}
By the polarized div--curl identity and the chain rule for $V$,
\[
\begin{aligned}
 &\int\mathbb S:\nabla u_t-\int P\di u_t
=\mu\int\omega\cdot\omega_t+\int F\di u_t
=V'+\frac{1}{\nu}\int FP_t.
\end{aligned}
\]
The convective pairing is integrable by
\[
\left|\int\rho\dotu\cdot(u\cdot\nabla u)\right|
\leq C\|\sqrt\rho\,\dotu\|_2\|u\|_6\|\nabla u\|_3.
\]
Adding it to \eqref{eq:weak-ut-limit} gives \eqref{eq:Vexact}.

\smallskip
\noindent\textup{(d)}
The functions $\|\rho(t)\|_\infty$ and $\|\nabla u(t)\|_2^2$
are continuous by \eqref{eq:strongclass} and
$W^{1,q}\hookrightarrow L^\infty$, while $\|\sqrt{\rho}\theta\|_2^2$ is continuous
by part~\textup{(a)}. Their running suprema are therefore
continuous. The integral terms in \eqref{eq:ABdef} and
\eqref{eq:Bdef} are absolutely continuous.
\end{proof}

\section*{Acknowledgments}
The research was supported by the Guangxi Natural Science Foundation (Nos.~2026GXNSFAA00641036, 2026GXNSFFA00640002, 2026GXNSFBA00640192), the National Natural Science Foundation of China (Nos.~12661043, 12271114, 12501306), the Center for Applied Mathematics of Guangxi (Guangxi Normal University), and the Key Laboratory of Mathematical Model and Application (Guangxi Normal University), Education Department of Guangxi Zhuang Autonomous Region.

\vspace{6mm}

{\bf Data Availability:} No datasets were generated or analyzed during the current study.

\vspace{4mm}

{\bf Conflict of Interest:} The authors declare that they have no conflict of interest.

\bigskip

\raggedbottom

\end{document}